\documentclass[11pt,a4paper]{amsart}

\usepackage{amsfonts,amssymb,amsmath,amsthm}
\usepackage{mathtools,esint}
\usepackage{lmodern}
\usepackage{array,booktabs}
\usepackage[noadjust]{cite}
\usepackage{enumitem}
\usepackage{xcolor}
\usepackage[plainpages=false,pdfpagelabels,backref=page]{hyperref}
\renewcommand*{\backrefalt}[4]{%
  \ifcase#1\relax
  \or (Cited on page~#2.)%
  \else (Cited on pages~#2.)%
  \fi
}
\hypersetup{
 colorlinks=true,
 linkcolor={blue!45!black},
 citecolor={teal!70!black},
 urlcolor={teal!66!black},
 pdftitle={Uniform interior estimates for p-harmonic gradients},
 pdfauthor={Kaj Nystr\"om},
 pdfsubject={Uniform gradient estimates for p-harmonic functions}
}

\newtheorem{thm}{Theorem}[section]
\newtheorem{lem}[thm]{Lemma}
\newtheorem{prop}[thm]{Proposition}
\newtheorem{cor}[thm]{Corollary}

\theoremstyle{definition}
\newtheorem{defn}[thm]{Definition}
\newtheorem{rem}[thm]{Remark}
\numberwithin{equation}{section}

\usepackage{tikz}
\usetikzlibrary{arrows.meta,calc,positioning,backgrounds}

\newcommand{\R}{\mathbb R}

\newcommand{\dd}{\,\mathrm d}
\DeclareMathOperator{\osc}{osc}

\DeclareMathOperator{\dist}{dist}
\DeclareMathOperator{\tr}{tr}
\DeclareMathOperator{\diver}{div}

\title[Uniform estimates for $p$-harmonic gradients]
{Uniform interior estimates for $p$-harmonic gradients}
\author{Kaj Nystr\"om}
\address{Department of Mathematics, Uppsala University, Box 480\\
SE-751 06 Uppsala, Sweden}
\email{kaj.nystrom@math.uu.se}
\makeatletter
\@namedef{subjclassname@2020}{\textup{2020} Mathematics Subject Classification}
\makeatother
\date{}

\begin{document}

\begin{abstract}
We prove that for every $n\ge2$ there exist $C=C(n)$ and
$\alpha=\alpha(n)\in(0,1/3)$ such that every bounded $p$-harmonic
function $u$ in $B_{2r}\subset\R^n$, $2\le p<\infty$, satisfies
\[
 r\|Du\|_{\mathrm L^\infty(B_r)}
 +r^{1+\alpha}[Du]_{C^{0,\alpha}(B_r)}
 \le C\osc_{B_{2r}}u .
\]
The proof uses an anisotropic rescaling introduced by Evans and
Savin. Depending on the limiting behaviour of the rescaled
diffusion coefficient, three regimes arise. If this coefficient
tends to zero, we use the sheared Liouville theorem of OpenAI.
If it tends to a finite positive limit, we prove an analogous
Liouville theorem for the limiting equation. Finally, if the
coefficient tends to infinity, we use an elliptic estimate
for the second derivatives at a larger scale to obtain the
required affine approximation at the original scale.  We also obtain a uniform $C^{0,2\alpha}$ estimate for $|Du|^2$ and we quantify the rate at which an infinity-harmonic
function can be approximated locally in $C^{1,\beta}$,
$0<\beta<\alpha$, by $p$-harmonic functions with the same
boundary values as $p\to\infty$.
\end{abstract}

\maketitle

\section{Introduction and statement of the main results}
\label{sec:introduction}

In a recent preprint, OpenAI \cite[Theorem~1.1]{InfinityInput}
proved that for every $n\ge3$ there exist constants
$C_n<\infty$ and $\alpha_n\in(0,1/3]$, depending only on $n$,
such that every bounded infinity-harmonic function $v$ in
$B_2\subset\R^n$ satisfies
\begin{equation}\label{eq:infinity-opening}
 \|Dv\|_{\mathrm L^\infty(B_1)}
 +[Dv]_{C^{0,\alpha_n}(B_1)}
 \le C_n\osc_{B_2}v.
\end{equation}

Suppose instead that $u$ is a $p$-harmonic function in
$B_2\subset\R^n$, where $2\le p<\infty$ and
$\osc_{B_2}u\le1$. In light of \eqref{eq:infinity-opening},
a natural question is whether $Du$ admits a modulus of
continuity in $B_1$ depending only on the dimension and,
in particular, independent of $p$ as $p\to\infty$.
The purpose of this paper is to answer this question in the
affirmative. More precisely, we prove that for every $n\ge2$
there exist constants $C<\infty$ and $\alpha\in(0,1/3)$,
depending only on $n$, such that an estimate of the form
\eqref{eq:infinity-opening} holds for every bounded
$p$-harmonic function $u$ in $B_2$, uniformly over the
entire range $2\le p<\infty$.

For $1<p<\infty$, we say that a function $u$ is
$p$-harmonic in an open set $\Omega\subset\R^n$ if
$u\in W^{1,p}_{\mathrm{loc}}(\Omega)$ and
\begin{equation}\label{eq:p-laplacian}
 \Delta_pu=\diver\bigl(|Du|^{p-2}Du\bigr)=0
\end{equation}
in the weak sense. We always use the continuous representative
of $u$. For each fixed $p$, local H\"older continuity of $Du$
follows from the classical regularity theory
\cite{DiBenedetto,Tolksdorf}. Furthermore, as we show in
Lemma~\ref{lem:compact-p}, both the H\"older exponent and the
constant in the interior gradient estimate can be chosen
uniformly on any bounded interval $2\le p\le\widehat p<\infty$.
The essential difficulty is therefore to obtain estimates
which remain uniform as $p\to\infty$.

The connection with the infinity Laplacian becomes apparent
upon expanding the divergence in \eqref{eq:p-laplacian}.
Indeed, for $p>2$ and at points where $Du\ne0$, we obtain
\begin{equation}\label{eq:p-expanded-intro}
 \Delta_\infty u+\frac{|Du|^2}{p-2}\Delta u=0,
\end{equation}
where
\[
 \Delta_\infty u=D^2u[Du,Du]
 =\sum_{i,j=1}^n u_{x_ix_j}u_{x_i}u_{x_j}.
\]
Letting $p\to\infty$ formally in \eqref{eq:p-expanded-intro}
leads to the equation $\Delta_\infty u=0$. Continuous
viscosity solutions of this equation are called
infinity-harmonic functions.

The regularity of infinity-harmonic functions has been the
subject of considerable interest. In the plane, Savin
\cite{Savin2005} established local $C^1$ regularity, and
Evans and Savin \cite{EvansSavin2008} subsequently proved
local $C^{1,\alpha}$ regularity for some $\alpha>0$.
More recently, Xu \cite{Xu2026} proved the qualitative
result that every planar infinity-harmonic function is
locally of class $C^{1,1/3}$, with the sharp exponent $1/3$.
In arbitrary dimensions, Evans and Smart
\cite{EvansSmart2011} proved that infinity-harmonic functions
are differentiable at every point. Whether the gradient
is continuous, or even H\"older continuous, in dimensions
$n\ge3$ remained open until the recent work of OpenAI
\cite{InfinityInput}, which established the quantitative
estimate \eqref{eq:infinity-opening}.

In view of the classical regularity theory for finite $p$
and the recent resolution of the corresponding regularity
problem for the infinity Laplacian, it is natural to expect
that the interior $C^{1,\alpha}$ estimates for $p$-harmonic
functions can be made uniform over the entire range
$2\le p<\infty$. Indeed, as discussed above, such estimates
are available uniformly on every compact interval of finite
exponents and also for the limiting equation.

There is, however, a difficulty inherent in attempting to
deduce such uniform estimates from the regularity of the
limiting equation. In passing to the limit as $p\to\infty$,
we are concerned with the behaviour of a family of solutions,
whereas in studying the regularity of the gradient we must
also understand the behaviour of each solution on arbitrarily
small scales. In the problem under consideration, these two
limiting processes cannot be treated independently, since
the scale at which we compare the gradients may itself tend
to zero as $p\to\infty$.

To illustrate this point, suppose that a family of
$p$-harmonic functions $u_p$ converges uniformly in $B_1$
to an infinity-harmonic function $u_\infty$ as $p\to\infty$.
Put
\[
 \delta_p=\|u_p-u_\infty\|_{\mathrm L^\infty(B_1)},
 \qquad
 \ell(x)=u_\infty(0)+Du_\infty(0)\cdot x,
\]
so that $\ell$ is the first-order Taylor polynomial of
$u_\infty$ at the origin. For some $\sigma>0$ we have
$Du_\infty\in C^{0,\sigma}(\overline{B}_{1/2})$. This follows
in the plane from Evans and Savin \cite{EvansSavin2008} and
for $n\ge3$ from \eqref{eq:infinity-opening} applied on
interior balls. Integrating along line segments from the
origin gives
\[
 \sup_{B_r}|u_\infty-\ell|
 \le
 \frac{[Du_\infty]_{C^{0,\sigma}(B_{1/2})}}{1+\sigma}
 r^{1+\sigma},
 \qquad 0<r<1/2.
\]
Consequently,
\begin{equation}\label{eq:infinityapp}
 \frac1r\sup_{B_r}|u_p-\ell|
 \le \frac1r\sup_{B_r}|u_\infty-\ell|
       +\frac{\delta_p}{r}
 \le Cr^\sigma+\frac{\delta_p}{r}.
\end{equation}
The normalization by $r$ is natural when studying the
gradient. Indeed, a change of size $\varepsilon$ in the
slope of an affine function, keeping its value at the
origin fixed, produces a change of size $\varepsilon r$
in the supremum norm on $B_r$.

By first choosing $r$ sufficiently small and then taking
$p$ sufficiently large, we can make both terms on the
right-hand side of \eqref{eq:infinityapp} arbitrarily small.
Thus $\ell$ provides a good affine approximation to $u_p$
at a fixed small scale. More quantitatively, as long as
\[
 \delta_p^{1/(1+\sigma)}\le r<1/2,
\]
the right-hand side of \eqref{eq:infinityapp} is bounded
by $(C+1)r^\sigma$. At smaller scales, however, the second
term becomes increasingly significant. In particular,
if $0<\delta_p<1/2$, this term equals one at $r=\delta_p$
and increases as $r$ decreases further. Thus, however
rapidly $\delta_p$ tends to zero, uniform convergence alone
does not provide a uniform rate of affine approximation
at all scales.

To proceed to smaller scales, we must therefore make
further use of the equation satisfied by $u_p$. The essential
issue is to understand how a sufficiently accurate affine
approximation at one scale can be used to obtain successively
better affine approximations at smaller scales, with a rate
of improvement independent of $p$. In doing so, we must
allow the slopes of the approximating affine functions to
vary from one scale to the next and control the accumulated
effect of these changes. As we shall see, an important
feature of the argument is that the geometry of the regions
on which the affine approximations are constructed is itself
adapted to the direction of the fitted slope. This leads
naturally to the use of thin cylinders and anisotropic
rescaling.

\subsection{The uniform gradient estimate} The following theorem is our main result.

\begin{thm}\label{thm:main}
For every $n\ge2$ there exist constants $C=C(n)<\infty$ and
$\alpha=\alpha(n)\in(0,1/3)$ with the following property.
Let $2\le p<\infty$ and let $u$ be $p$-harmonic in
$B_{2r}(z)\subset\R^n$. If $u$ is bounded, then
\begin{equation}\label{eq:oscillation-holder}
 r\|Du\|_{\mathrm L^\infty(B_r(z))}
 +r^{1+\alpha}[Du]_{C^{0,\alpha}(B_r(z))}
 \le C\osc_{B_{2r}(z)}u .
\end{equation}
In terms of the gradient, the estimate reads
\begin{equation}\label{eq:scaled-estimate}
 r^\alpha[Du]_{C^{0,\alpha}(B_r(z))}
 \le C\|Du\|_{\mathrm L^\infty(B_{2r}(z))}
\end{equation}
whenever the right-hand side is finite.
\end{thm}

\begin{rem}
The proof of Theorem~\ref{thm:main} gives no explicit lower
bound for $\alpha$. On the other hand, by considering
$p$-harmonic approximations of Aronsson's example
$|x_1|^{4/3}-|x_2|^{4/3}$ and letting $p\to\infty$, one sees
that no exponent larger than $1/3$ is possible. We give the
argument in Section~\ref{sec:consequences}. Whether
Theorem~\ref{thm:main} holds with $\alpha=1/3$ remains open.
In the plane, this question was raised explicitly by Xu
\cite[Remark~1.5(iii)]{Xu2026}.
\end{rem}

A related question concerns the rate at which the gradient
of a $p$-harmonic function vanishes at a critical point.
In this context, the distinction between regularity of the
limiting equation and estimates uniform in $p$ was recently
emphasized by Behn, Diening and Nowak
\cite[Section~1.4, p.~9]{BDN2026}. In particular, they point
out that, in dimensions $n\ge3$, neither the regularity
theorem of OpenAI \cite{InfinityInput} nor the recent
estimates of Ma, Wang and Zhu \cite{MaWangZhu2026} establish
that the optimal critical-point decay exponents for scalar
$p$-harmonic functions remain bounded away from zero as
$p\to\infty$. However, Theorem~\ref{thm:main} shows that these exponents
do remain bounded away from zero. More precisely,
Corollary~\ref{cor:critical-decay} bounds their lower limit
from below by the corresponding critical-point decay exponent
for infinity-harmonic functions. In dimensions $n\ge3$ this
leaves open whether the limit exists and equals $1/3$.

\subsection{Approximation of infinity-harmonic functions} Consider  the approximation of infinity-harmonic
functions by $p$-harmonic functions discussed above.
Theorem~\ref{thm:main} allows us to quantify the extent to
which this approximation holds also at the level of the
gradients. To this end, let $u_\infty$ be infinity-harmonic
in $\Omega$ and let $B\Subset\Omega$ be a ball. For
$2\le p<\infty$, let $u_p$ solve
\begin{equation}\label{eq:dirichlet-data}
 \Delta_pu_p=0\quad\text{in }B,\qquad
 u_p=u_\infty\quad\text{on }\partial B.
\end{equation}
It is well known that $u_p\to u_\infty$ uniformly on
$\overline B$ as $p\to\infty$. We recall the argument in
Section~\ref{sec:completion}. By the maximum principle and Theorem~\ref{thm:main}, the
gradients $Du_p$ are uniformly bounded and uniformly H\"older
continuous on compact subsets of $B$. A compactness argument
then gives convergence of the gradients. Furthermore, combining
these estimates with Bungert's estimate \cite{Bungert} for
$\|u_p-u_\infty\|_{\mathrm L^\infty(B)}$, we obtain a rate
of convergence that we formulate in the following corollary.

\begin{cor}\label{cor:dirichlet-approximation}
Let $n\ge2$ and let $\alpha$ be as in Theorem~\ref{thm:main}.
For the solutions of \eqref{eq:dirichlet-data} and every
$0<\beta<\alpha$,
\[
 u_p\longrightarrow u_\infty
 \quad\text{in }C^{1,\beta}_{\mathrm{loc}}(B)
 \qquad\text{as }p\to\infty.
\]
More precisely, for every ball $B'\Subset B$,
\begin{equation}\label{eq:rate}
 \|u_p-u_\infty\|_{C^{1,\beta}(\overline{B'})}
 =O\bigl(p^{-\frac{\alpha-\beta}{4(1+\alpha)}}\bigr)
 \qquad\text{as }p\to\infty.
\end{equation}
The implicit constant may depend on $n$, $\beta$, $B'$, $B$
and $\|u_\infty\|_{C^{0,1}(\overline B)}$.
\end{cor}

\begin{rem}
We establish the convergence in Section~\ref{sec:completion}
and derive the rate in \eqref{eq:rate} in
Section~\ref{sec:consequences}. The dependence of the
implicit constant in \eqref{eq:rate} can be made more
precise. Indeed, writing $B=B_R(z)$ and setting $L=[u_\infty]_{C^{0,1}(\overline B)}$, $d=\dist(B',\partial B)$, we have
\[
 \|u_p-u_\infty\|_{C^{1,\beta}(\overline{B'})}
 \le CL\,p^{-\frac{\alpha-\beta}{4(1+\alpha)}}
\]
for all sufficiently large $p$, where $C$ depends only on
$n$, $\beta$, $R$ and $d$. The linear dependence on $L$ follows from the homogeneity
of the equations and their invariance under addition of
constants. Indeed, assuming $L>0$, we may apply
Corollary~\ref{cor:dirichlet-approximation} to the normalized
functions
\[
 \widetilde u_p={(u_p-u_\infty(z))}/{L},
 \qquad
 \widetilde u_\infty={(u_\infty-u_\infty(z))}/{L}.
\]
The Lipschitz seminorm of $\widetilde u_\infty$ is one and
its supremum norm on $B$ is bounded by $R$. Furthermore,
since $\overline{B'}\subset B_{R-d/2}(z)\Subset B$, the
interior estimates may be applied on a concentric ball
whose radius depends only on $R$ and $d$. The asserted
dependence of the constant then follows from the uniform
convergence estimate of Bungert \cite{Bungert}, the interior
gradient estimates of Theorem~\ref{thm:main} and the
interpolation argument in Section~\ref{sec:consequences}.
Returning to the original functions gives the stated
estimate. If $L=0$, both functions are equal to the same
constant and the conclusion is immediate.
\end{rem}

\subsection{Normalization and the gradient bound}

The main step in the proof of Theorem~\ref{thm:main} is to
establish a uniform H\"older estimate for the gradient under
a suitable normalization. More precisely, we prove that if
$u$ is $p$-harmonic in $B_4$, $2\le p<\infty$, and
\begin{equation}\label{eq:main-normalization}
 \|Du\|_{\mathrm L^\infty(B_2)}\le1,
\end{equation}
then
\begin{equation}\label{eq:main-estimate}
 |Du(x)-Du(y)|\le C|x-y|^\alpha\qquad (x,y\in B_1),
\end{equation}
where $C$ and $\alpha$ depend only on $n$. We concentrate
on the range $3\le p<\infty$, for which the coefficient
$(p-2)^{-1}$ in \eqref{eq:p-expanded-intro} is bounded by
one. The remaining range $2\le p\le3$ is covered by the
classical regularity theory.

To pass from the normalized estimate \eqref{eq:main-estimate}
to the estimate in terms of the oscillation of $u$ in
Theorem~\ref{thm:main}, we also need an interior gradient
bound which is uniform in $p$. The following theorem provides
such a bound. For nonnegative solutions, we also obtain a
pointwise bound for $|Du|$ in terms of $u$ itself.

\begin{thm}\label{thm:uniform-gradient-bounds}
Let $n\ge1$, $2\le p<\infty$, and let $u$ be $p$-harmonic
in $B_{2r}(z)\subset\R^n$. Then there is $C_n<\infty$, depending only
on the dimension, such that, if $u$ is bounded, then
\begin{equation}\label{eq:intro-uniform-gradient}
 \|Du\|_{\mathrm L^\infty(B_r(z))}
 \le C_nr^{-1}\osc_{B_{2r}(z)}u .
\end{equation}
If $u\ge0$, then
\begin{equation}\label{eq:intro-relative-gradient}
 |Du(x)|\le C_nr^{-1}u(x)
 \qquad(x\in B_r(z)).
\end{equation}
\end{thm}

\begin{rem}
For positive $p$-harmonic functions in dimension $n\ge2$,
estimate \eqref{eq:intro-relative-gradient} follows from
a result of Kotschwar and Ni
\cite[Theorem~1.1]{KotschwarNi2009} specialized to the
Euclidean setting. In Section~\ref{sec:inputs}, we give a
direct proof based on Bernstein's method which makes the
uniformity of the estimate in $p$ transparent. Estimate \eqref{eq:intro-uniform-gradient} follows by applying
\eqref{eq:intro-relative-gradient} to
$u-\inf_{B_{2r}(z)}u$. Furthermore, for positive solutions,
\eqref{eq:intro-relative-gradient} gives a bound for
$|D\log u|$, from which a Harnack inequality with a constant
depending only on the dimension follows by integration along
line segments. All of these estimates are independent of the
Liouville theorems used later in the paper.
\end{rem}

\subsection{Outline of the proof of Theorem~\ref{thm:main}}
\label{subproof}

The main step in the proof of Theorem~\ref{thm:main} is to
establish a uniform power rate of improvement of affine
approximation as the scale decreases. The proof proceeds by
contradiction and is based on a suitable selection of scales,
anisotropic rescaling, compactness and rigidity. The principal
difficulty is that, although the coefficient $(p-2)^{-1}$ in
\eqref{eq:p-expanded-intro} tends to zero as $p\to\infty$,
the anisotropic rescaling may magnify the corresponding
diffusion term. As a result, we must distinguish between
three limiting regimes, according to whether the rescaled
diffusion tends to zero, converges to a positive finite value
or tends to infinity.

The anisotropic rescaling used in the proof and the limiting
zero-diffusion equation originate in the work of Evans and
Savin \cite[Sections~2.3--2.4]{EvansSavin2008}. Their approach
reduces gradient H\"older regularity to quantitative estimates
for solutions admitting sufficiently accurate affine
approximations in thin cylinders. They established the
required estimates in dimension two. In
\cite[Sections~2--4]{InfinityInput}, OpenAI combines this
rescaling with a linear lift, a selection of scales and a
compactness argument based on the comparison of affine
approximations in intersecting cylinders. A central feature of
their argument is that a failure of uniform power decay
produces a nonaffine entire solution of the limiting equation
admitting affine approximations in sheared boxes at every
center and every scale. The contradiction is obtained through
a Liouville theorem for this class of solutions, proved in
\cite[Sections~4--8]{InfinityInput} using quadratic and
barycentric envelopes.

We make use of the geometric and compactness arguments of
\cite{InfinityInput} and we use its sheared Liouville theorem,
stated below as Theorem~\ref{thm:zero-liouville}, at two
stages of the proof. We first use it to establish uniform
qualitative affine approximation at small scales and then
to exclude the zero-diffusion regime in the argument
establishing a uniform power rate of approximation.%
\footnote{Manfredi \cite{ManfrediLean2026} formalized
Theorems~1.1 and~3.1 of \cite{InfinityInput}, including the
requirement of a common fitting constant at all centers and
radii in Theorem~3.1. Kitamura \cite{Kitamura2026} formalized
the infinity-harmonic regularity theorem and its extension to
bounded right-hand sides. Neither formalization covers the
finite-$p$ arguments developed here.}

The two remaining regimes require additional arguments.
When the rescaled diffusion converges to a positive finite
value, we establish a Liouville theorem for the resulting
transition equation under the same hypothesis on sheared
affine approximations. The proof exploits the convex
variational structure of the equation. When the rescaled
diffusion tends to infinity, a different difficulty arises.
The limiting equation retains only the Laplacian in the
transverse variables and hence provides no control over
the dependence of the solution on the axial variable.
In particular, the corresponding Liouville statement is
false, even under the same hypothesis on affine
approximations.

In this last regime we obtain the contradiction directly
for the approximating functions, before passing to the
limit. The key is to apply an elliptic regularity estimate
at a suitably chosen larger scale and to use the resulting
second derivative bounds to improve the affine approximation
at the original scale. Carrying out this argument requires
us to compare affine approximations with different error
tolerances and to control the variation of their slopes
over a number of scales that may tend to infinity.

We now describe the main steps of the proof in more detail.

\medskip
\noindent\textbf{The lift and its affine approximations.}
For $p\ge3$, take $u$ as in \eqref{eq:main-normalization} and,
following \cite[Lemma~2.1]{InfinityInput}, put
\begin{equation}\label{DEfV}
 V(y)=\frac{u(2y)-u(0)}{2},\qquad U(y,b)=V(y)+b,
 \qquad (y,b)\in B_2^n\times\R.
\end{equation}
Then $V$ is $p$-harmonic in $B_2^n$, satisfies $V(0)=0$
and obeys $|DV|\le1$ in $B_1^n$. Since $U_b=1$, we have
\[
 DU(y,b)=(DV(y),1),\qquad |DU(y,b)|\ge1.
\]
In particular, the gradient of the lifted function never
vanishes, even at points where $DV=0$. Moreover, the identity
$U_b=1$ ensures that sufficiently accurate affine approximations
of $U$ have slopes whose lengths are bounded away from zero.
The direction of the fitted slope will serve as the axial
direction in the anisotropic rescaling introduced below. Since $|DU|^2-1=|DV|^2$, the
lifted equation is
\begin{equation}\label{eq:lift-intro}
 \Delta_\infty U+\varepsilon(|DU|^2-1)_+\Delta U=0,
 \qquad \varepsilon=(p-2)^{-1}.
\end{equation}
Here and below $s_+=\max\{s,0\}$. In
Section~\ref{sec:small-flatness} we prove that the lifted equation
holds in the viscosity sense, including at the critical points of $V$.

At a center $z$ and an axial radius $r$, a slope $P\ne0$ determines
both the affine function $U(z)+P\cdot h$ and the cylinder on which we
test it. The cylinder $Z_\lambda(z,r;P)$ extends a distance $r$ in
each direction along $P$ and has radius $r\sqrt\lambda$ in the
orthogonal directions. We say that the fit succeeds with parameter
$\lambda\in(0,1)$ if
\begin{equation}\label{fit}
 \sup_{z+h\in Z_\lambda(z,r;P)}
 |U(z+h)-U(z)-P\cdot h|\le\lambda r.
\end{equation}
The two roles of $\lambda$ are linked. Over a distance $r$, a tilt of
order $\sqrt\lambda$ displaces the axis transversely by order
$r\sqrt\lambda$ but changes its axial projection by only order
$r\lambda$. This geometry allows us to compare the directions and
the lengths of fitted slopes with different degrees of precision.

\medskip
\noindent\textbf{Selecting a failure of approximation.}
Let $\omega(s)$ measure the worst flatness in the lifted family on cylinders
whose axial radius is at most $s$ times the distance to the boundary
of the working region. Its precise definition in
\eqref{eq:family-modulus} accounts for the fact that increasing
$\lambda$ enlarges both the error tolerance and the cylinder.

We first prove in Lemma~\ref{lem:qualitative-flatness} that
$\omega(s)\to0$ as $s\to0$. We argue by contradiction.
If this were false, we could find a sequence of lifted
functions $U_i$, centers $z_i$ and radii $r_i\to0$ at which
the affine approximation fails for parameters $\lambda_i$
bounded away from zero. By the classical interior gradient
estimates, this cannot occur along a sequence of bounded
exponents. We may therefore assume that $p_i\to\infty$. An isotropic rescaling about $z_i$ at scale $r_i$ then
produces, after passage to a subsequence, an entire Lipschitz
infinity-harmonic function of the form $W(y,b)=w(y)+b$.
The affine dependence on $b$ forces every touching test
function to have $b$-derivative one. Consequently, the
infinity Laplace equation for $W$ reduces to the zero-diffusion
transition equation. Furthermore, the Lipschitz bound gives
sheared affine fits at every center and radius. We may thus
apply the Liouville theorem of \cite{InfinityInput}, stated
as Theorem~\ref{thm:zero-liouville} below, to conclude that
$W$ is affine. Since the rescaled functions converge locally uniformly to
$W$ and the parameters $\lambda_i$ are bounded away from
zero, the affine function $W$ provides, upon rescaling back,
a successful fit at $(z_i,r_i)$ for all sufficiently large
$i$. This contradicts our choice of the sequence and proves
that $\omega(s)\to0$. The argument, however, provides no
information about the rate of decay.

To refine this estimate we next suppose that $\omega(s)\le Bs^\gamma$ fails near zero for every
$B<\infty$ and $\gamma>0$. Lemma~\ref{lem:power-selection} selects
lifts $U_i$, centers $z_i$, radii $r_i\to0$, and parameters
$\lambda_i\to0$ such that, for every slope $P\ne0$,
\begin{equation}\label{nonfit}
 \sup_{z_i+h\in Z_{\lambda_i}(z_i,r_i;P)}
 |U_i(z_i+h)-U_i(z_i)-P\cdot h|>\lambda_i r_i.
\end{equation}
Yet a fit with parameter $32\lambda_i$ succeeds at the same center
and radius. Such fits also succeed at nearby centers and at radii up
to any fixed multiple of $r_i$ once $i$ is sufficiently large.
The selection additionally controls how much the flatness deteriorates
at larger radii, a fact we will need in the last case below. Again the
exponents of the selected solutions must satisfy $p_i\to\infty$,
since the classical gradient estimates provide a common power rate
on every bounded interval of exponents.

\medskip
\noindent\textbf{Rescaling the error and identifying the diffusion.}
Choose a slope $P_i$ for the successful fit at $(z_i,r_i)$ with parameter $32\lambda_i$, put
$c_i=|P_i|$, and choose an orthogonal map $R_i$ taking the last
coordinate vector to $P_i/c_i$. Write $x\in\R^n$ for the transverse
coordinates and $t\in\R$ for the axial coordinate. At the point
$z_i+r_iR_i(\sqrt{\lambda_i}\,x,t)$ the fitted affine function has
value $U_i(z_i)+c_ir_it$. We therefore rescale its error by setting
\begin{equation}\label{rescalef}
 v_i(x,t)=
 \frac{U_i\bigl(z_i+r_iR_i(\sqrt{\lambda_i}\,x,t)\bigr)
       -U_i(z_i)-c_ir_it}{c_ir_i\lambda_i}.
\end{equation}
The change of variables divides axial distances by $r_i$, transverse
distances by $r_i\sqrt{\lambda_i}$, and the error by $c_ir_i\lambda_i$.
The coordinate $t$ is spatial and need not coincide with $b$. The factor $c_i$ in the denominator normalizes the
length of the fitted slope to one. Indeed, we have
\[
 \frac{U_i\bigl(z_i+r_iR_i(\sqrt{\lambda_i}\,x,t)\bigr)
       -U_i(z_i)}{c_ir_i}
 =t+\lambda_i v_i(x,t),
\]
so the reference affine function in the rescaled
coordinates is simply $t$, independently of $i$.
Differentiating this identity gives
\[
 \frac1{c_i}R_i^TDU_i
 =\bigl(\sqrt{\lambda_i}D_xv_i,\,
        1+\lambda_i(v_i)_t\bigr),
\]
where $DU_i$ is evaluated at
$z_i+r_iR_i(\sqrt{\lambda_i}\,x,t)$.
This normalization simplifies the rescaled equation
but does not provide a uniform bound for $Dv_i$.

To understand the effect of this rescaling on the equation,
we first freeze the gradient in \eqref{eq:lift-intro} at
$P_i$ and divide the resulting operator by $c_i^2$.
Writing $(y,s)$ for the transverse and axial coordinates,
respectively, in the orthonormal frame determined by $R_i$,
we obtain the linear operator
\begin{equation}\label{skala}
 (1+\sigma_i)\partial_{ss}+\sigma_i\Delta_y,
 \qquad
 \sigma_i=\varepsilon_i(1-c_i^{-2})_+,
 \qquad
 \varepsilon_i=(p_i-2)^{-1}.
\end{equation}
Thus $\sigma_i$ measures the strength of the diffusion
in the directions orthogonal to the fitted slope $P_i$. Under the change of variables $y=r_i\sqrt{\lambda_i}\,x$, $s=r_it$, we deduce, after removing the common factor $r_i^{-2}$,
the rescaled frozen operator
\[
 (1+\sigma_i)\partial_{tt}+\tau_i\Delta_x,
 \qquad
 \tau_i={\sigma_i}/{\lambda_i}.
\]
The anisotropic rescaling therefore magnifies the transverse
diffusion in $x$ by a factor $1/\lambda_i$, while leaving the axial
diffusion unchanged.   Since $p_i\to\infty$ and $0\le(1-c_i^{-2})_+\le1$,
we have $0\le\sigma_i\le\varepsilon_i\longrightarrow0$.  However, since $\lambda_i\to0$ as well, the rescaled
coefficient $\tau_i=\sigma_i/\lambda_i$ may tend to zero,
converge to a positive finite value or tend to infinity,
depending on the relative rates at which $\sigma_i$ and
$\lambda_i$ tend to zero.

The preceding calculation concerns the operator obtained
by freezing the gradient. In the exact rescaled nonlinear
equation, the coefficient of $\Delta_xv_i$ also depends on
the gradient of $v_i$. In Section~\ref{sec:scale-selection}
we derive the exact rescaled operator in
\eqref{eq:exact-rescaled-operator} and show that the
difference between this coefficient and $\tau_i$ tends
to zero uniformly on bounded sets of test gradients.
This observation uses $\varepsilon_i\to0$ and requires
no a priori bound on $Dv_i$.

\medskip
\noindent\textbf{The three diffusion regimes.}
Passing to a subsequence, we may assume that
$\tau_i\to\tau$ for some $\tau\in[0,\infty]$. Before
discussing the three possible regimes separately, we
summarize the limiting equations and the corresponding
strategies for obtaining a contradiction in
Table~\ref{tab:diffusion-regimes}. For convenience, we write
\[
 F_0[v]=D^2v[(D_xv,1),(D_xv,1)].
\]

\begin{table}[htbp]
\centering
\small
\renewcommand{\arraystretch}{1.4}
\begin{tabular}{@{}ll
>{\raggedright\arraybackslash}p{0.42\textwidth}@{}}
\toprule
Regime & Limiting equation & Method of obtaining the contradiction \\
\midrule
$\tau_i\to0$
& $F_0[v]=0$
& Sheared Liouville theorem of
\cite{InfinityInput}, stated in
Theorem~\ref{thm:zero-liouville}. \\[4pt]
$\tau_i\to\tau\in(0,\infty)$
& $F_0[v]+\tau\Delta_xv=0$
& Positive-diffusion Liouville theorem proved in
Theorem~\ref{thm:transition-liouville}. \\[4pt]
$\tau_i\to\infty$
& $\Delta_xv=0$
& Elliptic stopping estimate of
Proposition~\ref{prop:uniform-stopping}
applied at a larger scale. \\
\bottomrule
\end{tabular}
\medskip
\caption{The three limiting regimes for the rescaled
diffusion and the corresponding strategies of proof.
In the last regime the limiting equation is obtained
after division by $\tau_i$.}
\label{tab:diffusion-regimes}
\end{table}
\noindent
The essential distinction between the first two regimes
and the third is that, when $\tau_i$ remains bounded,
the contradiction is obtained by establishing rigidity
of an entire limiting solution. When $\tau_i$ tends to
infinity, the limiting equation no longer provides
sufficient information to establish rigidity. In this
case we must obtain the contradiction directly for the
approximating functions, before passing to the limit.

\medskip
\noindent\textbf{Bounded rescaled diffusion.}
Suppose first that $\tau_i\to\tau<\infty$. The successful fits at
nearby centers give compactness of $v_i$ on each fixed box. A small
tilt of a fitted axis becomes a shear under the change of variables
in \eqref{rescalef}. Proposition~\ref{prop:cylinder-compactness}
shows that a subsequence converges locally uniformly to an entire
function $v$ which admits affine approximations on the resulting
sheared boxes. If $v$ were affine, its slope would pull back to a
successful fit in \eqref{nonfit}. Thus $v$ is nonaffine.
Viscosity stability gives
\begin{equation}\label{eq:transition-intro}
 F_\tau[v]=D^2v[(D_xv,1),(D_xv,1)]+\tau\Delta_xv=0.
\end{equation}
For $\tau=0$, Theorem~\ref{thm:zero-liouville} forces $v$ to be
affine, in contradiction to \eqref{nonfit}. For $0<\tau<\infty$,
we prove the corresponding rigidity statement in
Theorem~\ref{thm:transition-liouville} for all entire solutions of
\eqref{eq:transition-intro} with these sheared fits. A useful way to
recognize the structure of the equation is to write
$H(\xi,q)=q+|\xi|^2/2$. For smooth $v$, direct differentiation gives
\[
 \diver\!\bigl(e^{H(Dv)/\tau}(D_xv,1)\bigr)
 =\tau^{-1}e^{H(Dv)/\tau}F_\tau[v].
\]
The associated ellipticity bounds depend on the gradient. We first
obtain a local Lipschitz estimate and then use the freedom to change
the frame of a fit to obtain a global bound for $Dv$. This allows
us to use the divergence structure. Each finite difference
$v(\,\cdot+h)-v$ is a bounded entire solution of a linear uniformly
elliptic equation. Such differences are constant, so $v$ is again
affine. All constants here may depend on the fixed positive value
of $\tau$.

\medskip
\noindent\textbf{Divergent rescaled diffusion.}
Suppose finally that $\tau_i\to\infty$.  Dividing the rescaled
equation by $\tau_i$, we obtain in the limit the Laplace
equation in the transverse variables only, $\Delta_xv=0$. The difficulty is that the limiting equation provides no
control over the dependence of $v$ on the axial variable $t$.
Even the additional information provided by the sheared affine
fits is insufficient to recover rigidity. Indeed, the function
$v(x,t)=\sin t$ satisfies this equation and admits such fits
at every center and radius, with $\xi=a=0$ and $C_0=1$, yet
is clearly nonaffine. To proceed, we instead return to the lifted equation
\eqref{eq:lift-intro}. The change of variables $Y=y/\sqrt{\sigma_i}$, $S=s$, transforms the frozen operator in \eqref{skala} into
\[
 (1+\sigma_i)\partial_{SS}+\Delta_Y.
\]
This operator is uniformly elliptic, with ellipticity
constants independent of $i$, and approaches the Laplacian
in all $n+1$ variables as $\sigma_i\to0$.

There is, however, a geometric difficulty inherent in this
approach. Recall that the successful affine approximation
with flatness parameter $32\lambda_i$ is available on the
cylinder
\[
 |s|\le r_i,\qquad |y|\le r_i\sqrt{32\lambda_i}.
\]
In the new coordinates this cylinder becomes
\[
 |S|\le r_i,\qquad
 |Y|\le r_i\sqrt{{32\lambda_i}/{\sigma_i}}
       =r_i\sqrt{{32}/{\tau_i}}.
\]
Since $\tau_i\to\infty$, the transverse radius of the
transformed cylinder is $o(r_i)$, whereas its axial
half-length remains $r_i$. Thus the change of variables
which balances the ellipticity of the frozen operator does
not simultaneously balance the geometry of the cylinder.
In particular, the largest Euclidean ball centered at the
origin and contained in the transformed cylinder has radius
$o(r_i)$. Interior elliptic estimates applied on this ball
therefore do not provide derivative bounds over the full
axial range needed to improve the affine approximation at
radius $r_i$.

There is also a quantitative difficulty. In the transformed
coordinates the affine approximation error is bounded by
$32\lambda_i r_i$ on the ball of radius
\[
 \rho_i=r_i\sqrt{32\lambda_i/\sigma_i}.
\]
Moreover, since $32\lambda_i/\sigma_i=32/\tau_i\to0$, the flatness parameter is sufficiently small relative
to the effective diffusion for us to apply
Proposition~\ref{prop:uniform-stopping} at the original
radius $r_i$, for all sufficiently large $i$. As in classical interior estimates for uniformly elliptic
equations, the resulting bound for the second derivatives
in the transformed coordinates is proportional to the
size of the affine approximation error divided by the
square of the radius of the ball. Thus, on the concentric
ball of radius $\rho_i/4$, we obtain a Hessian bound of
order
\[
 \frac{32\lambda_i r_i}{\rho_i^2}
 =\frac{32\lambda_i r_i}
        {r_i^2(32\lambda_i/\sigma_i)}
 =\frac{\sigma_i}{r_i}.
\]
Since the axial coordinate is unchanged by the
transformation, the same bound holds for the axial
second derivative in the original coordinates. To appreciate the quantitative difficulty, suppose for
the moment that this estimate were available throughout
the original cylinder, thereby disregarding the geometric
difficulty described above. Applying Taylor's formula
along the axis of the cylinder over a distance $r_i$
would then give an error bound of order
\[
 \frac{\sigma_i}{r_i}r_i^2
 =\sigma_i r_i
 =\tau_i\lambda_i r_i.
\]
Our objective, however, is to construct an affine
approximation with error at most $\lambda_i r_i$.
The bound obtained in this way is therefore too large
by a factor of order $\tau_i$, which tends to infinity.

To overcome both difficulties, we apply the elliptic
estimate at a larger axial radius $H_i$ and use the resulting
derivative bounds to improve the affine approximation at
the original radius $r_i$. To understand how large $H_i$
should be, consider first the contribution of the axial
second derivative to the Taylor error. Suppose for the moment
that the effective diffusion associated with the fitted slope
at radius $H_i$ remains comparable to $\sigma_i$ and that
the region on which the derivative estimates hold contains
the cylinder on which we wish to improve the approximation. Proposition~\ref{prop:uniform-stopping} then gives an axial
second derivative bound of order $\sigma_i/H_i$. Since we
evaluate the Taylor approximation over distances of order
$r_i$, the contribution of the axial second derivative to
the approximation error is of order
\[
 \frac{\sigma_i r_i^2}{H_i}
 =\sigma_i r_i\frac{r_i}{H_i}
 =\left(\tau_i\frac{r_i}{H_i}\right)\lambda_i r_i.
\]
Thus, by applying the elliptic estimate at the larger
radius, we gain a factor $r_i/H_i$ in the Taylor error.
To compensate for the factor $\tau_i$ and obtain an error
which is small compared with the prescribed tolerance
$\lambda_i r_i$, we are led to choose $H_i$ so that
\[
 \tau_i{r_i}/{H_i}\longrightarrow0.
\]
On the other hand, the larger we choose $H_i/r_i$, the
greater the number of intermediate scales over which we
must control the variation of the fitted slopes. In the
proof we choose
\[
 {H_i}/{r_i}\asymp\tau_i^2.
\]
This choice provides a gain of order $1/\tau_i$ relative
to the prescribed tolerance, while still allowing us to
control the accumulated variation of the fitted slopes
between the two radii.

A central observation in this argument is that the
effective diffusion depends only on the length of the
fitted slope and that the variation of this length can
be estimated more accurately than the variation of the
slope itself. Exploiting this distinction, we show that
the effective diffusion at radius $H_i$ remains comparable
to $\sigma_i$ and that the flatness parameter at this
radius is small relative to the diffusion. We may therefore apply
Proposition~\ref{prop:uniform-stopping} at radius $H_i$.
We also show that the ellipsoid on which the resulting
derivative estimates hold contains the cylinder of axial
radius $r_i$ and transverse radius $\sqrt{\lambda_i}r_i$
whose axis is parallel to $DU_i(z_i)$. Using the full
anisotropic Hessian estimate and applying Taylor's formula
at $z_i$, we obtain an affine approximation with slope
$DU_i(z_i)$ and error bounded by
\[
 C\frac{\sigma_i r_i^2}{H_i}
 \le\frac{C}{\tau_i}\lambda_i r_i
 =o(\lambda_i r_i).
\]
In particular, for all sufficiently large $i$, we obtain
precisely the affine approximation excluded by
\eqref{nonfit}.

\begin{figure}[tbp]
\centering
\begin{tikzpicture}[
  x=1cm,y=1cm,font=\small,
  box/.style={draw=black!70,rounded corners=2pt,align=center,
    inner xsep=7pt,inner ysep=7pt},
  arrow/.style={-{Stealth[length=2mm]},line width=.55pt}]
\node[box,text width=8cm] (failure) at (0,0)
  {Assume that uniform power decay fails\\
   Select a bad parameter $\lambda_i$ at radius $r_i$};
\node[align=center] (ratio) at (0,-1.25)
  {Compare diffusion with flatness\\[2pt] $\tau_i=\sigma_i/\lambda_i$};
\draw[arrow] (failure) -- (ratio);
\node[box,text width=4.2cm,minimum height=2cm] (zero) at (-5,-3.15)
  {$\tau_i\to0$\\[4pt]
   Entire nonaffine limit\\
   Zero-diffusion rigidity\\
   Theorem~\ref{thm:zero-liouville}};
\node[box,text width=4.2cm,minimum height=2cm] (finite) at (0,-3.15)
  {$\tau_i\to\tau\in(0,\infty)$\\[4pt]
   Entire nonaffine limit\\
   Positive-diffusion rigidity\\
   Theorem~\ref{thm:transition-liouville}};
\node[box,text width=4.2cm,minimum height=2cm] (large) at (5,-3.15)
  {$\tau_i\to\infty$\\[4pt]
   Enlarge to $H_i\asymp \tau_i^2 r_i$\\
   Elliptic stopping estimate\\
   Proposition~\ref{prop:uniform-stopping}};
\draw[arrow] (ratio.south) -- (0,-1.85) -| (zero.north);
\draw[arrow] (ratio.south) -- (finite.north);
\draw[arrow] (ratio.south) -- (0,-1.85) -| (large.north);
\node[box,text width=7cm] (contradiction) at (0,-5.1)
  {Contradiction to the selected failure};
\draw[arrow] (zero.south) -- (-5,-4.55) -| (contradiction.north);
\draw[arrow] (finite.south) -- (contradiction.north);
\draw[arrow] (large.south) -- (5,-4.55) -| (contradiction.north);
\node[box,text width=7cm] (power) at (0,-6.25)
  {Uniform power decay $\omega(s)\le Bs^\gamma$};
\draw[arrow] (contradiction) -- (power);
\node[align=center] (gradient) at (0,-7.35)
  {Convergence of fitted slopes\\
   and a uniform H\"older estimate for $Du$};
\draw[arrow] (power) -- (gradient);
\end{tikzpicture}
\caption{The structure of the power-decay argument. For a finite limit
of $\tau_i$, compactness preserves the failed fit in the form of a
nonaffine entire solution, contradicting the corresponding rigidity
theorem. When $\tau_i$ diverges, the argument uses estimates at a larger
radius to construct a successful fit at the original radius. This
third branch does not require an entire transition limit.}
\label{fig:proof-roadmap}
\end{figure}
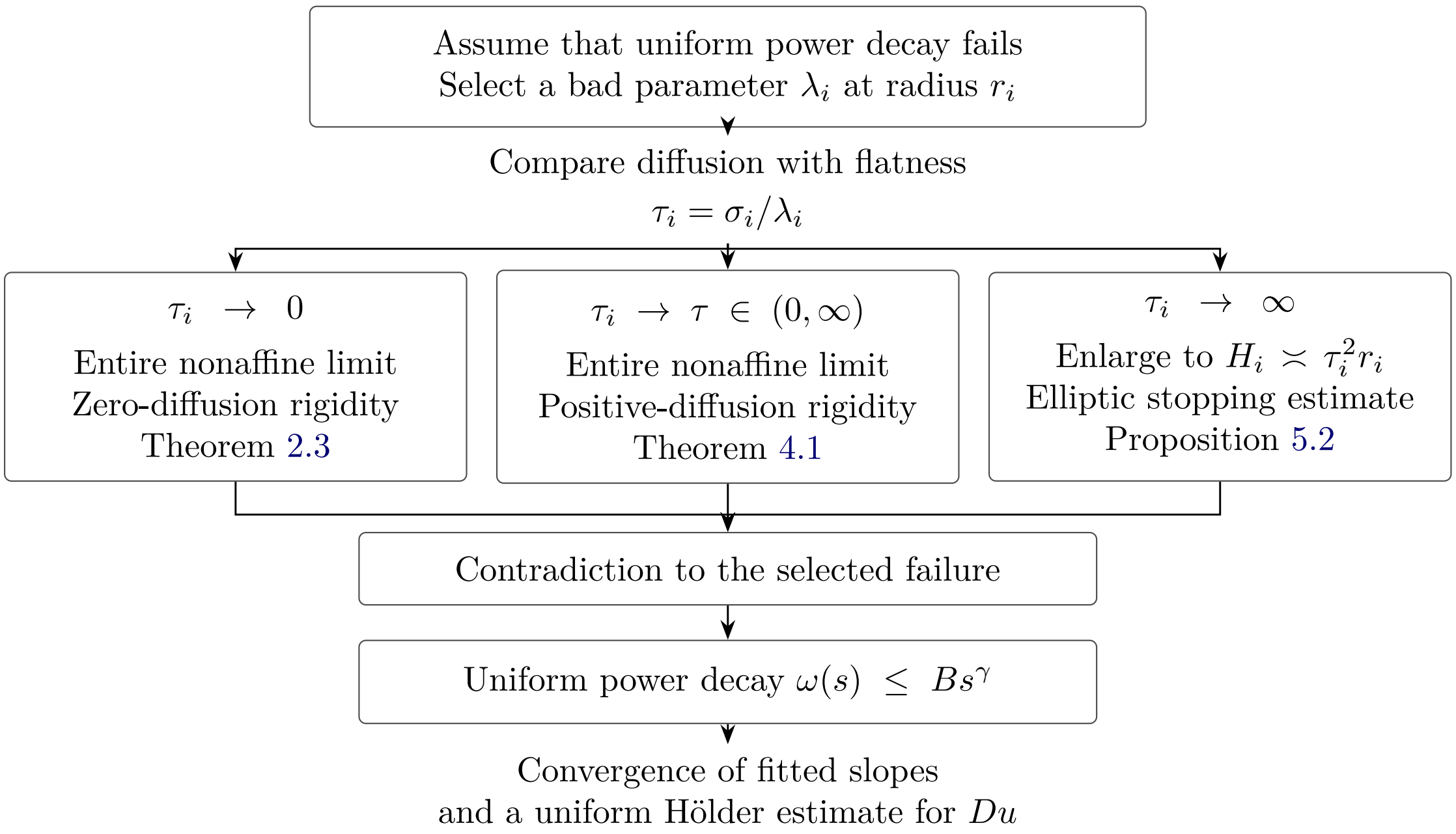

\medskip
\noindent\textbf{Conclusion.}
The three cases $\tau_i\to0$, $\tau_i\to\tau\in(0,\infty)$
and $\tau_i\to\infty$ exhaust the possible subsequential
limits of $\tau_i$. Proposition~\ref{prop:power-decay} thus gives a power
bound $\omega(s)\le Bs^\gamma$. Section~\ref{sec:completion} uses it to
compare fitted slopes at successive radii and at nearby centers.
Their limits give the gradients and a common H\"older modulus for
$p\ge3$. The compact range $2\le p\le3$ is covered by
Lemma~\ref{lem:compact-p}. Figure~\ref{fig:proof-roadmap} shows where
the two finite-$p$ arguments enter the proof.

\subsection{Organization of the paper}
Section~\ref{sec:inputs} introduces the sheared fits, states the
Liouville theorem used from \cite{InfinityInput} and establishes
the preliminary estimates. Section~\ref{sec:geometry} develops the
geometry of affine approximations. The arguments in that section
apply before the limiting equation has been identified.
Sections ~\ref{sec:transition}  and ~\ref{sec:small-flatness} contain
the two finite-$p$ arguments, the positive-diffusion Liouville theorem and the elliptic stopping estimate. We combine them in
Section~\ref{sec:scale-selection} to prove the power decay of the
fitting error and complete the proof of Theorem~\ref{thm:main}
in Section~\ref{sec:completion}. In Section~\ref{sec:consequences} we return to the comparison of
slopes and show that $|Du|^2$ is locally H\"older continuous
with exponent $2\alpha$, where $\alpha$ is the exponent in
Theorem~\ref{thm:main}. We also prove the rate of convergence
in \eqref{eq:rate}, establish a growth theorem and discuss
the upper bound on the exponent in Theorem~\ref{thm:main}.
Section~\ref{sec:recent-developments} compares the conclusions
with related results. For the convenience of the reader, we include on the
last page of the paper a diagram illustrating the
logical dependencies between the principal lemmas,
propositions, theorems and corollaries.

\section{Preliminaries and uniform interior estimates}\label{sec:inputs}

We will use two kinds of estimates for the original solutions.
On a bounded interval of exponents we can appeal to classical
gradient regularity, provided we keep track of the dependence
of the constants. For the full range $2\le p<\infty$ we will
first obtain a bound for the size of the gradient. This bound
allows us to work with a single normalized family throughout
the proof. We also state the rigidity theorem that will be
used at two different stages of the argument.

We write $B_r(z)$ for the open Euclidean ball with center $z$ and radius $r$, and $B_r=B_r(0)$. We indicate their dimension
by a superscript when needed. For a symmetric matrix $X$, we
write $X[\xi,\eta]=\xi^TX\eta$ and $X[\xi]=X[\xi,\xi]$.
For matrices of the same size, $A:B=\tr(A^TB)$ denotes the
Frobenius inner product. We write $\|A\|_{\mathrm F}=(A:A)^{1/2}$
and $\|A\|_{\mathrm{op}}=\sup_{|e|=1}|Ae|$.
For a nonempty set $E$ and functions $g:E\to\R^k$ and $f:E\to\R$ we set
\[
 [g]_{C^{0,\alpha}(E)}
 =\sup_{\substack{x,y\in E\\x\ne y}}
 \frac{|g(x)-g(y)|}{|x-y|^\alpha},
 \qquad
 \osc_E f=\sup_E f-\inf_E f.
\]

\subsection{Weak and viscosity solutions}
\label{subsec:solution-concepts}

Let $\Omega\subset\R^n$ be open. For $2\le p<\infty$, a
continuous function $u$ is weakly $p$-harmonic in $\Omega$ if
$u\in W^{1,p}_{\mathrm{loc}}(\Omega)$ and
\begin{equation}\label{eq:weak-p}
 \int_\Omega |Du|^{p-2}Du\cdot D\phi\dd x=0
 \qquad
 \bigl(\phi\in C_0^\infty(\Omega)\bigr).
\end{equation}
Classical interior regularity implies that such a function
belongs to $C^{1,\alpha}_{\mathrm{loc}}(\Omega)$ for some
$\alpha>0$ depending on $n$ and $p$, see
\cite{DiBenedetto,Tolksdorf}. We use the pointwise gradient of
this representative. On the open set where $Du\ne0$, the equation
is locally uniformly elliptic with smooth dependence on the gradient,
so $u$ is smooth there by interior regularity.

For the lifted and limiting equations, we use viscosity
solutions. We write the gradient argument of an operator first and
the Hessian argument second. Thus $F[w]$ denotes $F(Dw,D^2w)$,
with the same convention for the operators defined below.
Consider an equation
\[
 F(Dw,D^2w)=0,
\]
where $F(q,X)$ is continuous and degenerate elliptic in the
convention
\[
 X\le Y
 \quad\Longrightarrow\quad
 F(q,X)\le F(q,Y).
\]
Here $X$ and $Y$ are symmetric matrices, and $X\le Y$ means
that $Y-X$ is positive semidefinite. A continuous function $w$ is a viscosity subsolution if,
whenever $\phi\in C^2$ touches $w$ from above at an interior
point $z$, one has
\[
 F(D\phi(z),D^2\phi(z))\ge0.
\]
Touching from above means that $w-\phi$ has a local maximum
equal to zero at $z$. Similarly, $w$ is a viscosity
supersolution if every $\phi\in C^2$ touching $w$ from below
at an interior point $z$ satisfies
\[
 F(D\phi(z),D^2\phi(z))\le0.
\]
A viscosity solution is both a subsolution and a
supersolution. These conditions also apply when
$D\phi(z)=0$. For example, the infinity-Laplace equation corresponds to
\[
 F(q,X)=\langle Xq,q\rangle,
\]
while the lifted equation \eqref{eq:lift-intro} corresponds to
\[
 \mathcal G_\varepsilon(q,X)
 =
 \langle Xq,q\rangle
 +\varepsilon(|q|^2-1)_+\tr X.
\]
Both operators are continuous and nondecreasing in the matrix
argument, so the preceding definition applies directly. We use the theorem of sums and the stability properties of
viscosity solutions from \cite[Theorem~3.2 and Section~6]{CIL}, with signs adjusted to
the convention above. In particular, locally uniform
convergence of solutions, together with locally uniform
convergence of their operators, allows us to pass to the
limiting equation. This principle does not require
convergence of the gradients.

For the original equation the equivalence of weak and viscosity
solutions is established in \cite{JLM}. In particular, for $p>2$
a weak $p$-harmonic function satisfies \eqref{eq:p-expanded-intro}
in the viscosity sense. At a contact point with nonzero test
gradient the two operators differ by a positive factor. When the test
gradient vanishes, both terms in \eqref{eq:p-expanded-intro} vanish.
This form of the equation is convenient when $p\to\infty$.

\subsection{Sheared affine fits and rigidity} By \eqref{eq:infinity-opening}, every globally Lipschitz entire
infinity-harmonic function in dimension $n\ge3$ is affine. Indeed,
if $L$ is its Lipschitz constant, then the H\"older seminorm of
its gradient on $B_{R/2}$ is at most $C_n L R^{-\alpha_n}$, and
we can let $R\to\infty$. In our anisotropic rescaling we have
no such global Lipschitz bound for the limit. What survives the
rescaling is information about affine approximations on a family
of boxes. We describe these boxes and the rigidity result adapted
to them.

We use $n$ for the original dimension and $N=n+1$ for the dimension
of the lift. The following definitions make sense in any transverse
dimension $m\ge1$. In our application $m=n$.

Write $z=(x,t)\in\R^m\times\R$, where $x$ is the transverse
variable and $t$ is the axial variable. We denote the unit vector
in the $t$ direction by $e_t=(0,\ldots,0,1)$. Given $R>0$ and
a vector $\xi\in\R^m$, define the sheared box
\begin{equation}\label{eq:sheared-box}
 Q_R(z;\xi)
 =
 \bigl\{(x+h,t+\ell)\mid |\ell|\le R,\ |h-\xi\ell|\le R\bigr\}.
\end{equation}
Here $(h,\ell)\in\R^m\times\R$ is the displacement from $z$.
At height $t+\ell$, the transverse section is the closed ball
of radius $R$ centered at $x+\xi\ell$. Thus the centers of the
sections lie on the line $\ell\mapsto(x+\xi\ell,t+\ell)$.
For $m=1$, the box is the parallelogram shown in the right panel
of Figure~\ref{fig:cylinder-shear}.

\begin{defn}\label{shearedaffine}
A continuous function $v$ on $\R^m\times\R$ has
\emph{sheared affine fits with constant $C_0$} if, for every
$z=(x,t)$ and every $R>0$, there exist a vector $\xi\in\R^m$
and a scalar $a\in\R$ such that
\begin{equation}\label{eq:sheared-fit}
 \bigl|v(x+h,t+\ell)-v(x,t)-\xi\cdot h
       -\bigl(a-{|\xi|^2}/{2}\bigr)\ell\bigr|
 \le C_0R
 \quad\text{for all }(x+h,t+\ell)\in Q_R(z;\xi).
\end{equation}
The fit parameters $(\xi,a)$ may depend on $z$ and $R$.
The constant $C_0$ is the same for all centers and radii.
\end{defn}

\begin{rem}
To see the role of the two parameters, start with an ordinary
affine increment $\xi\cdot h+q\ell$. The transverse slope $\xi$
determines the shear of the box. In place of the axial slope $q$
we record the value
\[
 a=H(\xi,q)=q+\tfrac12|\xi|^2 .
\]
Thus the same affine function has gradient $(\xi,q)$ and fit
parameters $(\xi,a)$, with $q=a-|\xi|^2/2$. This choice is useful
when passing to the frame of a second fit $(\xi_0,a_0)$. Under
the shear and subtraction of that fit, the new parameters are simply
$(\xi-\xi_0,a-a_0)$, as we verify in Lemma~\ref{lem:fit-frame}.
The Hamiltonian $H$ will reappear in the variational formulation of
the transition equation in Section~\ref{sec:transition}.
\end{rem}

The following is the sheared Liouville theorem of
\cite[Theorem~3.1]{InfinityInput}. Here $D_x$ denotes differentiation
in the transverse variables, and $D^2$ is the full Hessian in $(x,t)$.
All the variables are spatial. In particular, $t$ is the axial
coordinate.

\begin{thm}
\label{thm:zero-liouville}
Let $m\ge1$ and let $v\in C(\R^m\times\R)$ be a viscosity
solution of
\[
 F_0[v]
 =D^2v[(D_xv,1),(D_xv,1)]
 =\sum_{i,j=1}^{m}v_{x_i}v_{x_j}v_{x_ix_j}
   +2\sum_{i=1}^{m}v_{x_i}v_{x_it}+v_{tt}
 =0
 \quad\text{in }\R^m\times\R.
\]
Assume that $v$ has sheared affine fits
\eqref{eq:sheared-fit} at every center and every positive radius,
with one finite constant $C_0$. Then $v$ is affine.
\end{thm}

\subsection{Gradient estimates on bounded intervals of exponents}

In a compactness argument involving a sequence of exponents,
it is useful to separate the case in which they remain bounded
from the case in which they tend to infinity. In the first case
the classical estimate suffices. We give the details needed to
choose both the exponent and the constant uniformly.

\begin{lem}\label{lem:compact-p}
Given $n\ge2$ and $2\le\widehat p<\infty$, there are
$\eta=\eta(n,\widehat p)\in(0,1)$ and $C<\infty$, depending only on $n,\widehat p$,
such that
\[
 [Dw]_{C^{0,\eta}(B_{7/8})}
 \le C\|Dw\|_{\mathrm L^\infty(B_1)}
\]
whenever $w$ is $p$-harmonic in $B_2$ and $2\le p\le\widehat p$. As a consequence, we have the following Liouville property.
For every fixed $2\le p<\infty$, every globally Lipschitz
$p$-harmonic function in $\R^n$ is affine.
\end{lem}

\begin{proof}
We give a compactness argument which avoids having to track
the dependence on $p$ of the constants in the classical
interior gradient estimates. The argument is related to the
improvement of flatness method used in
\cite[Section~3.1]{APR2017}. The main observation is that
qualitative differentiability of all possible limiting
functions suffices to obtain a uniform quantitative estimate
on a compact interval of exponents.

\medskip
\noindent\textbf{Step 1. A compact family of normalized functions.}
Let $\mathcal K$ denote the family of continuous functions
$v$ in $B_1$ satisfying
\[
 \|v\|_{\mathrm L^\infty(B_1)}\le1
\]
and such that, for some $p\in[2,\widehat p]$ and some
$b\in\R^n$, the function
\[
 x\longmapsto v(x)+b\cdot x
\]
is $p$-harmonic in $B_1$. Both $p$ and $b$ may vary from
one member of $\mathcal K$ to another. We allow arbitrary
vectors $b$ because the iteration below involves subtracting
affine functions, an operation which does not in general
preserve $p$-harmonicity.

By the viscosity characterization of $p$-harmonic functions,
see \cite{JLM} and \cite[Section~2]{APR2017}, each
$v\in\mathcal K$ satisfies
\begin{equation}\label{eq:compact-shifted-equation}
 \Delta v+(p-2)
 D^2v\left[
 \frac{Dv+b}{|Dv+b|},
 \frac{Dv+b}{|Dv+b|}
 \right]=0
 \quad\text{in }B_1.
\end{equation}
At a contact point where $D\phi+b=0$, the viscosity
inequality for an upper touching test function $\phi$ is
\[
 \Delta\phi+(p-2)\lambda_{\max}(D^2\phi)\ge0,
\]
while for a lower touching test function it is
\[
 \Delta\phi+(p-2)\lambda_{\min}(D^2\phi)\le0.
\]
Here $\lambda_{\max}$ and $\lambda_{\min}$ denote the
largest and smallest eigenvalues, respectively.

For clarity we justify the upper inequality when $D\phi+b=0$
at the contact point $x_0$. If it failed, we could replace
$\phi$ by $\phi+|x-x_0|^4$ to make the contact strict. For
this modified test, still denoted by $\phi$, we would have
\[
 \Delta\phi+(p-2)\lambda_{\max}(D^2\phi)<0
\]
on a sufficiently small ball centered at $x_0$. Thus
$\phi+b\cdot x$ would be a weak $p$-supersolution there.
Indeed, for $p>2$ the classical $p$-Laplacian is nonpositive
where $D\phi+b\ne0$ and vanishes where $D\phi+b=0$.
For $p=2$ the assertion follows directly from the displayed
inequality. Subtracting a sufficiently small positive constant
from $\phi+b\cdot x$ preserves the boundary ordering but
contradicts comparison with $v+b\cdot x$ at $x_0$. The lower
inequality follows by changing signs.

For every unit vector $e\in\R^n$ we have
\[
 I\le I+(p-2)e\otimes e\le(\widehat p-1)I.
\]
Consequently, all members of $\mathcal K$ satisfy the
Pucci inequalities with the common ellipticity constants
$1$ and $\widehat p-1$, independently of $b$. The Krylov--Safonov interior H\"older estimate
\cite{KS1981}, in its viscosity formulation
\cite[Proposition~4.10]{CaffarelliCabre1995}, therefore yields
local equicontinuity, with a modulus depending only on
$n$, $\widehat p$ and the distance to $\partial B_1$.
See also the proof of \cite[Lemma~3.1]{APR2017}. By the Arzel\`a--Ascoli theorem,
the closure $\overline{\mathcal K}$ of $\mathcal K$ in the
topology of locally uniform convergence in $B_1$ is compact.

\medskip
\noindent\textbf{Step 2. Differentiability of the limiting functions.}
We claim that every $v\in\overline{\mathcal K}$ is
differentiable at the origin. To see this, let
$v_j\in\mathcal K$ converge locally uniformly to $v$ and
let $p_j$ and $b_j$ be the corresponding exponents and
vectors. Passing to a subsequence, we may assume that
\[
 p_j\longrightarrow p_*\in[2,\widehat p].
\]
There are two cases.

Suppose first that $\{b_j\}$ is bounded. After passing to a
further subsequence, we have $b_j\to b_*$ for some
$b_*\in\R^n$. Viscosity stability in
\eqref{eq:compact-shifted-equation} shows that $v$ satisfies
the same equation with $p=p_*$ and $b=b_*$. Indeed, at
contact points where the limiting test gradient satisfies
$D\phi+b_*\ne0$, the coefficients converge directly.
When $D\phi+b_*=0$, the upper and lower inequalities follow
by bounding the directional second derivative by the largest
and smallest eigenvalues of the test Hessian, respectively.
This argument also covers $p_*=2$, in which case the
directional term disappears. Thus
\[
 x\longmapsto v(x)+b_*\cdot x
\]
solves the ordinary $p_*$-Laplace equation in the viscosity
sense. Indeed, for $p_*>2$ the ordinary $p_*$-Laplacian of
a test function vanishes at points where its gradient is
zero, while for $p_*=2$ the equation is simply Laplace's
equation. By \cite{JLM} the function is therefore weakly
$p_*$-harmonic in $B_1$. Classical interior regularity
for this fixed exponent, see \cite{DiBenedetto,Tolksdorf},
implies that $v$ is differentiable at the origin.

Suppose next that $\{b_j\}$ is unbounded. Passing to a
subsequence, we may assume that
\[
 |b_j|\longrightarrow\infty,
 \qquad
 {b_j}/{|b_j|}\longrightarrow e
\]
for some unit vector $e\in\R^n$. For every bounded set of
test gradients $\zeta$, we have
\[
 {(\zeta+b_j)}/{|\zeta+b_j|}
 \longrightarrow e
\]
uniformly on that set. Viscosity stability now gives
\[
 \Delta v+(p_*-2)D^2v[e,e]=0
 \quad\text{in }B_1.
\]
This is a linear uniformly elliptic equation with constant
coefficients. In particular, $v$ is smooth in $B_1$.
This proves the claim.

\medskip
\noindent\textbf{Step 3. A uniform improvement of affine approximation.}
For a continuous function $v$ in $B_1$ and $0<r<1$, set
\[
 E(v,r)=\frac1r\inf_{\ell\ \mathrm{affine}}
       \|v-\ell\|_{\mathrm L^\infty(B_r)}.
\]
By Step~2, for every $v\in\overline{\mathcal K}$,
\[
 \lim_{r\downarrow0}E(v,r)=0.
\]
Thus, for each such $v$, there exists a radius
$r_v\in(0,1/2)$ such that
\[
 E(v,r_v)<1/2.
\]
For every fixed $r\in(0,1)$, the inequality
\[
 |E(v,r)-E(w,r)|
 \le\frac1r\|v-w\|_{\mathrm L^\infty(B_r)}
\]
shows that $E(\cdot,r)$ is continuous with respect to
locally uniform convergence. Consequently, the inequality
$E(w,r_v)<1/2$ persists in an open neighborhood of $v$
in $\overline{\mathcal K}$.

By compactness, finitely many of these neighborhoods cover
$\overline{\mathcal K}$. We conclude that there are radii
\[
 \rho_1,\ldots,\rho_J\in(0,1/2),
\]
depending only on $n$ and $\widehat p$, with the following
property. For every $v\in\mathcal K$ there exist
$\rho\in\{\rho_1,\ldots,\rho_J\}$ and an affine function
$\ell$ such that
\begin{equation}\label{eq:compact-improvement}
 \|v-\ell\|_{\mathrm L^\infty(B_\rho)}
 \le{\rho}/{2}.
\end{equation}
We emphasize that the radius $\rho$ may depend on $v$.
What matters for the iteration is that it belongs to a
fixed finite collection of radii.

\medskip
\noindent\textbf{Step 4. Iteration and uniform power decay.}
Let $v\in\mathcal K$ and choose $\rho$ and $\ell$ as in
\eqref{eq:compact-improvement}. Define
\[
 \widetilde v(x)
 =\frac{2}{\rho}\bigl(v(\rho x)-\ell(\rho x)\bigr),
 \qquad x\in B_1.
\]
Then $\|\widetilde v\|_{\mathrm L^\infty(B_1)}\le1$.
Moreover, if $v(x)+b\cdot x$ is $p$-harmonic, then
\[
 \widetilde v(x)+2(b+D\ell)\cdot x
 =\frac{2}{\rho}
 \bigl(v(\rho x)+b\cdot(\rho x)-\ell(0)\bigr)
\]
is $p$-harmonic in $B_1$. Hence
$\widetilde v\in\mathcal K$, and we may apply
\eqref{eq:compact-improvement} again.

Iterating this construction gives a sequence of radii
\[
 R_0=1,\qquad
 R_k=\rho_{j_1}\cdots\rho_{j_k},
 \qquad j_k\in\{1,\ldots,J\},
\]
and affine functions $\ell_k$ such that
\begin{equation}\label{eq:compact-iterated-fit}
 \|v-\ell_k\|_{\mathrm L^\infty(B_{R_k})}
 \le 2^{-k}R_k.
\end{equation}
Set
\[
 \rho_*=\min_{1\le j\le J}\rho_j,
 \qquad
 \eta=\frac{\log 2}{\log(1/\rho_*)}\in(0,1).
\]
Since $R_k\ge\rho_*^k$, we have
\[
 2^{-k}=\rho_*^{k\eta}\le R_k^\eta.
\]
It follows from \eqref{eq:compact-iterated-fit} that
\[
 \|v-\ell_k\|_{\mathrm L^\infty(B_{R_k})}
 \le R_k^{1+\eta}.
\]
Given $0<r<1$, choose $k$ so that
$R_{k+1}<r\le R_k$. Since $R_{k+1}\ge\rho_*R_k$,
we obtain
\begin{equation}\label{eq:compact-power-decay}
 \inf_{\ell\ \mathrm{affine}}
 \|v-\ell\|_{\mathrm L^\infty(B_r)}
 \le \rho_*^{-(1+\eta)}r^{1+\eta}.
\end{equation}
Both the exponent and the constant depend only on $n$
and $\widehat p$.

\medskip
\noindent\textbf{Step 5. The gradient estimate.}
Let $w$ be as in the statement of the lemma and put
\[
 M=\|Dw\|_{\mathrm L^\infty(B_1)}.
\]
We may assume that $M>0$. Fix $z\in B_{7/8}$ and set
$R=1/8$. The function
\[
 v(x)=\frac{w(z+Rx)-w(z)}{RM},
 \qquad x\in B_1,
\]
belongs to $\mathcal K$ with $b=0$. Applying
\eqref{eq:compact-power-decay} and returning to the
original variables gives
\[
 \inf_{\ell\ \mathrm{affine}}
 \|w-\ell\|_{\mathrm L^\infty(B_r(z))}
 \le CM r^{1+\eta},
 \qquad 0<r<R,
\]
uniformly for $z\in B_{7/8}$.

For completeness, choose an affine function $\ell_{z,r}$
realizing the preceding bound, increasing $C$ if necessary.
Comparison of $\ell_{z,r}$ and $\ell_{z,r/2}$ on $B_{r/2}(z)$
gives
\[
 |D\ell_{z,r}-D\ell_{z,r/2}|\le CM r^\eta.
\]
Summing over successive dyadic radii and using the
differentiability of $w$ at $z$, we obtain
\[
 |Dw(z)-D\ell_{z,r}|\le CM r^\eta.
\]
If $z,z'\in B_{7/8}$ and $r=2|z-z'|<R$, the balls
$B_r(z)$ and $B_r(z')$ contain a common ball of radius
$r/2$. Comparing the two affine approximations on this
ball gives
\[
 |D\ell_{z,r}-D\ell_{z',r}|\le CM r^\eta.
\]
Combining these estimates yields
\[
 |Dw(z)-Dw(z')|\le CM|z-z'|^\eta.
\]
For larger distances the same conclusion follows from
the bound $|Dw|\le M$. This proves the asserted gradient
estimate.

\medskip
\noindent\textbf{The Liouville property}. Finally, suppose that $w$ is globally Lipschitz and
$p$-harmonic in $\R^n$ for some fixed $p\ge2$. Set
$\widehat p=p$ and apply the estimate just proved to
$w_R(x)=w(Rx)/R$. For any two fixed points $x,y\in\R^n$
and all sufficiently large $R$, we obtain
\[
 |Dw(x)-Dw(y)|
 \le C\operatorname{Lip}(w)
       \bigl({|x-y|}/{R}\bigr)^\eta.
\]
Letting $R\to\infty$ shows that $Dw$ is constant.
Hence $w$ is affine.
\end{proof}
\begin{rem}
Lemma~\ref{lem:compact-p} can also be deduced directly
from the classical interior gradient estimates by keeping
track of their structural constants. In particular, consider
Lieberman's gradient oscillation estimate
\cite[Theorem~3.1]{Lieberman1992}. For
\[
 A_p(\xi)=|\xi|^{p-2}\xi,
 \qquad F_p(t)=t^{p-2},
 \qquad g_p(t)=tF_p(t)=t^{p-1},
\]
we have, for $t>0$ and $\xi\ne0$,
\[
 \frac{F_p(t)}{F_p(4t)}
 =4^{2-p}\ge4^{2-\widehat p},
 \qquad
 F_p(|\xi|)I\le DA_p(\xi)
 \le(\widehat p-1)F_p(|\xi|)I.
\]
Moreover, $g_p$ is increasing and
$|A_p(\xi)|=|\xi|F_p(|\xi|)$. Thus the structural
constants in \cite[(3.1)--(3.2)]{Lieberman1992} can be
chosen independently of $p\in[2,\widehat p]$. The
Campanato estimate \cite[(3.6)]{Lieberman1992} then gives
the conclusion of Lemma~\ref{lem:compact-p}, with both
the exponent and the constant depending only on $n$
and $\widehat p$. We have included the compactness proof because it illustrates
how qualitative differentiability of the limiting functions
can be converted into a uniform power rate of affine
approximation. This principle also underlies the argument
for unbounded exponents developed in the subsequent sections.
An essential difference is that the ellipticity ratio in
\eqref{eq:compact-shifted-equation} is $p-1$ and therefore
becomes unbounded as $p\to\infty$. The uniform compactness
used in Step~1 is consequently no longer supplied by the
classical uniformly elliptic theory. Obtaining the appropriate
compactness after anisotropic rescaling is one of the main
issues addressed below.
\end{rem}

\subsection{Logarithmic estimates and Harnack's inequality}
\label{subsec:uniform-harnack}

To obtain a bound for the size of the gradient over the full range
of exponents, we start with a positive solution. Its logarithm has
a useful feature. The equation for $\log u$ contains a term
$(p-1)|D\log u|^2$, and the factor $p-1$ is precisely of the size
needed to control the errors introduced by a cutoff.

For $n\ge2$ the pointwise estimate below follows from
Kotschwar and Ni \cite[Theorem~1.1, (1.5)]{KotschwarNi2009}.
In the Euclidean case, setting the curvature bound to zero and
fixing their auxiliary parameter at $1/2$ gives
\[
 \sup_{B_{R/2}}|D(-(p-1)\log u)|^2
 \le C_n(p-1)^2/R^2
\]
for a positive $p$-harmonic function in $B_R$ and $2\le p<\infty$.
We include a direct Bernstein argument to exhibit the cancellation
and to compare the pointwise estimate with the familiar logarithmic
energy estimate.

\begin{prop}
\label{prop:uniform-harnack}
Let $n\ge1$, $2\le p<\infty$, and let $u>0$ be weakly $p$-harmonic in
$B_{2r}(z)\subset\R^n$. Then, for every nonnegative
$\eta\in C_0^\infty(B_{2r}(z))$,
\begin{equation}\label{eq:uniform-log-energy}
 \left(\int_{B_{2r}(z)}\eta^p|D\log u|^p\dd x\right)^{1/p}
 \le\frac p{p-1}
       \left(\int_{B_{2r}(z)}|D\eta|^p\dd x\right)^{1/p}.
\end{equation}
Furthermore, there is $C_n<\infty$, depending only on $n$, such that
\begin{equation}\label{eq:uniform-log-gradient}
 \|D\log u\|_{\mathrm L^\infty(B_r(z))}\le {C_n}{r}^{-1}.
\end{equation}
Consequently,
\begin{equation}\label{eq:uniform-log-continuity}
 |\log u(x)-\log u(y)|\le C_nr^{-1}{|x-y|}
 \qquad (x,y\in B_r(z)),
\end{equation}
and
\begin{equation}\label{eq:uniform-harnack}
 \sup_{B_r(z)}u\le H_n\inf_{B_r(z)}u,
 \qquad H_n=e^{2C_n}.
\end{equation}
The Harnack inequality \eqref{eq:uniform-harnack} also holds
for nonnegative solutions.
\end{prop}

\begin{proof}
For \eqref{eq:uniform-log-energy}, use $\eta^pu^{1-p}$ as a test
function in \eqref{eq:weak-p}. This is permissible by Sobolev
approximation, since $u$ has a positive lower bound on the support
of $\eta$. Writing all integrals over $B_{2r}(z)$, we obtain
\[
 (p-1)\int\eta^p\frac{|Du|^p}{u^p}\dd x
 =p\int\eta^{p-1}u^{1-p}|Du|^{p-2}Du\cdot D\eta\dd x.
\]
H\"older's inequality gives
\[
 (p-1)\int\eta^p|D\log u|^p\dd x
 \le p\left(\int\eta^p|D\log u|^p\dd x\right)^{(p-1)/p}
       \left(\int|D\eta|^p\dd x\right)^{1/p},
\]
which proves \eqref{eq:uniform-log-energy}.

To prove \eqref{eq:uniform-log-gradient}, translation and scaling
reduce matters to $B_1\subset B_2$. Put $f=\log u$. On the set
where $Df\ne0$, the function $f$ is smooth. Write
\[
 s=|Df|,\qquad e=Df/s,\qquad H=D^2f,\qquad
 A=I+(p-2)e\otimes e.
\]
Since $D^2u=u(H+Df\otimes Df)$ and $A:D^2u=0$, we have
\begin{equation}\label{eq:log-equation}
 A:H=-(p-1)s^2.
\end{equation}
To differentiate this equation, observe that
$\partial_k e=(I-e\otimes e)Df_k/s$, where $f_k=\partial_k f$.
Thus $(\partial_k A):H=b\cdot Df_k$, with $b$ as below, and
$\mathcal M f_k=0$ for the linearized operator
\begin{equation}\label{eq:log-linearization}
 \mathcal M g=A:D^2g+
       \bigl(b+2(p-1)Df\bigr)\cdot Dg,
 \qquad
 b=\frac{2(p-2)}s\bigl(He-(e^THe)e\bigr).
\end{equation}
The product rule now gives
\begin{equation}\label{eq:log-coercivity}
 \mathcal M(s^2)=2E,\qquad
 E=\|H\|_{\mathrm F}^2+(p-2)|He|^2
 \ge\frac{(A:H)^2}{\tr A}
 =\frac{(p-1)^2s^4}{n+p-2}
 \ge\frac{p-1}{n}s^4 .
\end{equation}
Indeed, $E=\|A^{1/2}H\|_{\mathrm F}^2$, so the first inequality
is Cauchy--Schwarz applied to $A^{1/2}$ and $A^{1/2}H$.
This is the positive term that will control the cutoff errors.

Choose $\eta\in C_0^\infty(B_2)$ with $0\le\eta\le1$ and
$\eta=1$ on $B_1$, and set $\Phi=\eta^2s^2$. Its support is compact
in $B_2$. If its maximum is zero there is nothing to prove.
Otherwise let $z_*$ be a point where $\Phi$ attains a positive maximum.
At $z_*$ both $\eta$ and $s$ are positive, so all differentiations
below are justified by smoothness near that point. Since $D\Phi=0$,
\begin{equation}\label{eq:log-maximum-gradient}
 D(s^2)=-\frac{2s^2}{\eta}D\eta,
 \qquad He=-\frac{s}{\eta}D\eta.
\end{equation}
The product rule, \eqref{eq:log-linearization} and
\eqref{eq:log-maximum-gradient} give, at $z_*$,
\begin{equation}\label{eq:log-maximum-identity}
 \begin{split}
 0\ge\mathcal M\Phi={}&2\eta^2E+2\eta s^2A:D^2\eta
                  -6s^2D\eta^TAD\eta\\
 &-4(p-2)s^2|(I-e\otimes e)D\eta|^2
                  +4(p-1)\eta s^3e\cdot D\eta.
 \end{split}
\end{equation}
Here the inequality follows from $D\Phi(z_*)=0$, $D^2\Phi(z_*)\le0$
and the positive definiteness of $A$.
In the identity, the coefficient $-6$ is the sum of the contribution
$2$ from $s^2A:D^2(\eta^2)$ and $-8$ from the cross term
$2A D(\eta^2)\cdot D(s^2)$, after factoring out $s^2D\eta^TAD\eta$.
The term involving the orthogonal projection comes from $s^2b\cdot D(\eta^2)$.

Put $K_1=\|D\eta\|_\infty$, $K_2=\|D^2\eta\|_\infty$, using
the operator norm for the Hessian, and let $X=\eta(z_*)s(z_*)$.
Using $\|A\|_{\mathrm{op}}=p-1$, $\operatorname{tr}A\le n(p-1)$ and
\eqref{eq:log-coercivity} in \eqref{eq:log-maximum-identity}, we find
\[
 0\ge(p-1)s^2
       \biggl(\frac{2X^2}{n}-4K_1X-10K_1^2-2nK_2\biggr).
\]
We can now divide by $(p-1)s^2$. The remaining inequality has
coefficients depending only on the dimension and the cutoff.
Since $4K_1X\le X^2/n+4nK_1^2$, it follows that
\begin{equation}\label{eq:log-cutoff-bound}
 \max \Phi=X^2\le n(4n+10)K_1^2+2n^2K_2.
\end{equation}
The cutoff is fixed, independently of $p$ and $u$. As $\eta=1$
on $B_1$, this proves \eqref{eq:uniform-log-gradient} on the unit
scale. The argument never differentiates at a critical point.

Rescaling gives \eqref{eq:uniform-log-gradient} for general $r$.
Integration along segments in $B_r(z)$ proves
\eqref{eq:uniform-log-continuity}. Since the diameter of $B_r(z)$
is $2r$, exponentiation gives \eqref{eq:uniform-harnack}.
For $u\ge0$, apply \eqref{eq:uniform-harnack} to $u+\delta$
and let $\delta\downarrow0$.
\end{proof}

\begin{rem}
The logarithmic energy inequality \eqref{eq:uniform-log-energy}
appears in \cite[(3)]{LindqvistManfredi1995} before taking the
$p$th root. Lindqvist and Manfredi pass to the limit to obtain
$\|D\log u\|_{\mathrm L^\infty(B_r(z))}\le1/r$ for positive
infinity-harmonic functions in $B_{2r}(z)$. For finite
$p\ge\widehat p>n$ with $\widehat p$ fixed, the energy inequality
and H\"older's inequality give a uniform $\mathrm L^{\widehat p}$
bound for $D\log u$ on the unit scale. Morrey's embedding then
controls the oscillation of $\log u$. Lewis and the author used this
argument in the plane in \cite[Lemma~2.2]{LN08}. The pointwise
estimate avoids the restriction $\widehat p>n$ in this argument.
\end{rem}

\subsection{From positive solutions to arbitrary solutions}
\label{subsec:interior-continuity}

The logarithmic estimate is particularly convenient because we
can apply it twice to a bounded solution, measuring its distance
first from its infimum and then from its supremum.

\begin{prop}\label{prop:uniform-bernstein}
Let $n\ge1$, $2\le p<\infty$ and let $u$ be bounded and
$p$-harmonic in $B_{2r}(z)$. Then
\begin{equation}\label{eq:bernstein-oscillation}
 \|Du\|_{\mathrm L^\infty(B_r(z))}
 \le \frac{C_n}{r}\inf_{a\in\R}\|u-a\|_{\mathrm L^\infty(B_{2r}(z))}
 =\frac{C_n}{2r}\osc_{B_{2r}(z)}u,
\end{equation}
where $C_n$ is the constant in \eqref{eq:uniform-log-gradient}.
\end{prop}
\begin{proof}
Put $m=\inf_{B_{2r}(z)}u$ and $M=\sup_{B_{2r}(z)}u$.
For each $\delta>0$, the functions $u-m+\delta$ and $M-u+\delta$
are positive and $p$-harmonic on the same ball. By
\eqref{eq:uniform-log-gradient}, for $x\in B_r(z)$,
\[
 |Du(x)|\le \frac{C_n}{r}
 \min\{u(x)-m+\delta,M-u(x)+\delta\}
 \le \frac{C_n}{r}\left(\frac{M-m}{2}+\delta\right).
\]
Letting $\delta\downarrow0$ gives the assertion, since the
infimum in \eqref{eq:bernstein-oscillation} is attained at
$a=(M+m)/2$.
\end{proof}

\begin{proof}[Proof of Theorem~\ref{thm:uniform-gradient-bounds}]
The oscillation estimate follows from
Proposition~\ref{prop:uniform-bernstein}. If $u\ge0$, applying
\eqref{eq:uniform-log-gradient} to $u+\delta$ gives
$|Du(x)|\le C_n(u(x)+\delta)/r$ on $B_r(z)$. Letting
$\delta\downarrow0$ proves \eqref{eq:intro-relative-gradient}.
\end{proof}

\begin{cor}\label{cor:uniform-interior-continuity}
Under the assumptions of Proposition~\ref{prop:uniform-bernstein},
for every $0<\beta\le1$,
\begin{equation}\label{eq:uniform-interior-energy}
 \left(r^{p-n}\int_{B_r(z)}|Du|^p\dd x\right)^{1/p}
 +r^\beta[u]_{C^{0,\beta}(B_r(z))}
 \le C_n\osc_{B_{2r}(z)}u .
\end{equation}
\end{cor}
\begin{proof}
Integrate the $p$th power of the gradient bound and take the
$p$th root. This last step keeps the bound uniform in $p$, since
$|B_1|^{1/p}\le\max\{1,|B_1|^{1/2}\}$ for all $p\ge2$.
For the second term, integrate the gradient along the segment
from $x$ to $y$ in $B_r(z)$ and use
$|x-y|^{1-\beta}\le(2r)^{1-\beta}$.
\end{proof}

\subsection{The normalized lifted family}

We can now describe the family to which we will apply the
compactness argument. Since Lemma~\ref{lem:compact-p} covers
$2\le p\le3$, we fix $p_0=3$ and consider $p_0\le p<\infty$,
so that $(p-2)^{-1}\le1$. Suppose that $u$ is $p$-harmonic in
$B_4^n$ and satisfies \eqref{eq:main-normalization}. Then
$V(y)=(u(2y)-u(0))/2$ is defined in $B_2^n$, with $V(0)=0$
and $|DV|\le1$ in $B_1^n$. The linear lift $U(y,b)=V(y)+b$
adds a coordinate in which the derivative is identically one.
Its equation was stated in \eqref{eq:lift-intro} and is proved
in Section~\ref{sec:small-flatness}.

\begin{defn}\label{def:normalized-family}
The \emph{normalized lifted family} $\mathcal U$ consists of
the functions
\begin{equation}\label{eq:normalized-family}
 U(y,b)=V(y)+b,
 \qquad (y,b)\in B_2^n\times\R,
\end{equation}
where $V$ is $p$-harmonic in $B_2^n$ for some $p_0\le p<\infty$ and
satisfies
\[
 V(0)=0,
 \qquad |DV|\le1 \quad\text{in } B_1^n.
\]
The exponent $p$ may vary with $V$.
\end{defn}

In the original coordinates $(y,b)$, let $e_b=(0,\ldots,0,1)\in\R^N$, $N=n+1$,  denote the unit vector in the added direction. Since $DU=(DV,1)$,
every $U\in\mathcal U$ satisfies
\[
 U_b=DU\cdot e_b=1
 \qquad\text{and}\qquad
 1\le |DU|\le\sqrt{2}
 \quad\text{in }B_1^N.
\]
In particular, every member of $\mathcal U$ is $\sqrt{2}$-Lipschitz
on $B_1^N$. We take the centers of the affine approximations in the fixed
interior ball
\begin{equation}\label{eq:G-domain}
 G=B_{3/4}^N,
 \qquad D(z)=\dist(z,\partial G)
 \quad (z\in G).
\end{equation}
The distance $D(z)$ provides the reference length against which
we measure a fitting radius at $z$. Estimates for $\mathcal U$
will be uniform over all $p_0\le p<\infty$. Estimates for a fixed
transition equation may also depend on its diffusion parameter
and on the constant in its sheared affine fits.

Table~\ref{tab:notation-guide} collects the notation used below
for the affine fits, the anisotropic rescaling, and the resulting
transition equations.

\begin{table}[htbp]
\centering
\small
\renewcommand{\arraystretch}{1.16}
\begin{tabular}{@{}>{\raggedright\arraybackslash}p{0.25\textwidth}
                  >{\raggedright\arraybackslash}p{0.69\textwidth}@{}}
\toprule
Notation & Role in the argument \\
\midrule
$n$, $N=n+1$ & Original dimension and dimension after the linear lift. \\
$m$ & Transverse dimension in the sheared fits and transition
equations ($m=n$). In Proposition~\ref{prop:uniform-stopping}
it denotes the full ambient dimension ($m=N$). \\
$p$ & Exponent in the $p$-Laplace equation. In the lifted family $p\ge3$. \\
$V(y)$, $U(y,b)$ & Normalized $p$-harmonic function and its lift
$U(y,b)=V(y)+b$. \\
$v(x,t)$ & Rescaled error after an affine function has been subtracted.
The coordinate $t$ is axial and $x$ is transverse. \\
$P$, $c=|P|$, $N_P=P/c$ & Slope of a cylinder fit, its length and its unit direction. \\
$\xi\in\R^m$, $a\in\R$ & Parameters of a sheared affine fit. The transverse
slope $\xi$ also determines the shear of the box. \\
$q=a-|\xi|^2/2$ & Axial slope of the fit. The gradient of the affine
function is $(\xi,q)$. \\
$\lambda$, $\mu$ & Flatness parameters. At radius $r$, the associated
cylinder has transverse radius $\sqrt\lambda r$ and error tolerance
$\lambda r$. \\
$\theta$, $\mu_{i,k}$ & In Section~\ref{sec:geometry}, $\theta$ measures
the square root of the larger of the two flatness parameters. In
Section~\ref{sec:scale-selection}, $\mu_{i,k}$ is the flatness
parameter after $k$ doublings of the selected radius. \\
$\varepsilon=(p-2)^{-1}$ & Coefficient measuring the finite-$p$
contribution before anisotropic rescaling. \\
$\sigma$, $\tau$ & Effective diffusion associated with a fitted slope
and its ratio to flatness. The ratio $\tau=\sigma/\lambda$ determines
the three regimes of the proof. \\
$\mathcal G_\varepsilon$, $\mathcal G_{\varepsilon,\sigma}$ &
Lifted operator and its rescaled form in the elliptic stopping estimate. \\
$F_\tau$ & Transition operator for a finite limiting diffusion $\tau\ge0$. \\
$\beta_U(z,r)$, $\omega(s)$ & Supremum of the bad parameters at one center
and scale, and the corresponding modulus for the entire family. \\
\bottomrule
\end{tabular}
\medskip
\caption{Notation for the affine approximations and blow-ups.
The precise diffusion coefficients, including the signed coefficient
in the exact rescaled equation, are defined when they are used.}
\label{tab:notation-guide}
\end{table}

\section{Geometry of cylinder fits and their limits}
\label{sec:geometry}

The rescaling in the proof of Theorem~\ref{thm:main} magnifies
small changes of direction. To see the effect of this, imagine two
long thin cylinders whose axes make a small angle with one another.
If we expand the transverse directions until the transverse radius of the first
cylinder equals its axial half-length, the tilt of the second cylinder
may become quite pronounced. In the limit it is precisely this tilt
that produces the shear in \eqref{eq:sheared-box}.

We develop this observation following \cite[Sections~3--4]{InfinityInput}.
First we compare affine approximations on overlapping cylinders.
We then show how a failed approximation at one center and scale,
together with control of the approximations nearby, gives rise to a
nonaffine entire function with sheared affine fits. Finally we study
how these fits change under a change of frame and deduce a local
modulus of continuity. All the arguments in this section are
geometric. In particular, they apply before we know which equation
the limiting function satisfies.

\subsection{Cylinders and comparison of fitted slopes}

We work in $\R^{m+1}$, $m\ge1$. A nonzero slope determines one
axial direction and its orthogonal complement has dimension $m$.
In the application to the lifted family $\mathcal U$ we take
$m=n$, so that $m+1=N=n+1$.

\begin{defn}\label{cylfit}
Let $U$ be defined in an open set $\Omega\subset\R^{m+1}$.
Given $z\in\Omega$, $H>0$, $0<\mu<1$ and
$P\in\R^{m+1}\setminus\{0\}$, put $N_P=P/|P|$. Relative to
the direction $\nu=N_P$, write $h=h_\parallel\nu+h_\perp$,
where $h_\parallel=h\cdot\nu$ and $h_\perp=h-h_\parallel\nu$.
We define the closed cylinder
\begin{equation}\label{eq:cylinder-definition}
 Z_\mu(z,H;P)=\{z+h:|h_\parallel|\le H,\ |h_\perp|\le\sqrt\mu H\}.
\end{equation}
We say that $U$ admits a \emph{cylinder fit} at $(z,H)$ with
parameter $\mu$ and slope $P$ if the closed cylinder
$Z_\mu(z,H;P)$ is contained in $\Omega$ and
\begin{equation}\label{eq:cylinder-fit}
 |U(z+h)-U(z)-P\cdot h|\le\mu H
 \qquad(z+h\in Z_\mu(z,H;P)).
\end{equation}
We call $\mu$ \emph{good} at $(z,H)$ if such a slope exists,
and \emph{bad} otherwise.
\end{defn}

\begin{rem}\label{scalesq-}
The same parameter controls the shape of the cylinder and the
allowed error. Dividing the error $\mu H$ by the transverse
radius $\sqrt\mu H$ gives $\sqrt\mu$, the natural size of a
transverse slope error. Along the axis we divide by $H$ and
obtain $\mu$. Notice also that increasing $\mu$ increases both
the allowed error and the set on which we must control it.
We will make no assumption about the ordering of good
and bad parameters.
\end{rem}

\begin{figure}[!hbp]
\centering
\begin{tikzpicture}[x=1cm,y=1cm,font=\small,
  axis/.style={-{Stealth[length=2mm]},thin},
  dimension/.style={{Stealth[length=1.5mm]}-{Stealth[length=1.5mm]},thin}]
\begin{scope}[shift={(-4.2,0)}]
\node at (0,3.25) {A cylinder fit};
\fill[black!4] (-.78,-2) rectangle (.78,2);
\draw[line width=.75pt] (-.78,-2) rectangle (.78,2);
\draw[black!65,dashed] (0,0) circle[radius=.78];
\draw[axis] (0,-2.4) -- (0,2.55) node[above] {$N_P$};
\draw[axis] (-1.6,0) -- (2.1,0) node[right] {$N_P^\perp$};
\fill (0,0) circle[radius=1.3pt];
\node[below left=2pt] at (0,0) {$z$};
\draw[dimension] (-1.13,0) -- (-1.13,2)
  node[midway,left] {$H$};
\draw[thin] (-1.2,2) -- (-.83,2);
\draw[dimension] (0,-2.28) -- (.78,-2.28);
\node[below] at (.39,-2.33) {$\sqrt\mu H$};
\draw[thin] (.78,-2.08) -- (.78,-2.36);
\draw[thin,black!65] (-.55,-.55) -- (-1.4,-1.05);
\node[anchor=east,align=right] at (-1.43,-1.05)
  {$B_{\sqrt\mu H}(z)$};
\node[align=center] at (0,-3.3)
  {$|U(z+h)-U(z)-P\cdot h|\le\mu H$};
\node[align=center] at (0,-4.0)
  {$h_\perp=\sqrt\mu H\,x,\quad h_\parallel=Ht$};
\end{scope}
\begin{scope}[shift={(4.15,0)}]
\node at (0,3.25) {A sheared box};
\fill[black!4] (-2.2,-1.5) -- (.8,-1.5) -- (2.2,1.5)
  -- (-.8,1.5) -- cycle;
\draw[line width=.75pt] (-2.2,-1.5) -- (.8,-1.5) -- (2.2,1.5)
  -- (-.8,1.5) -- cycle;
\draw[axis] (-2.65,0) -- (2.85,0) node[right] {$h$};
\draw[axis] (0,-2.4) -- (0,2.55) node[above] {$\ell$};
\draw[dashed,black!65] (-1.12,-2.4) -- (1.12,2.4);
\node[anchor=west,fill=white,inner sep=2pt] at (1.35,2.15) {$h=\xi\ell$};
\fill (0,0) circle[radius=1.3pt];
\node[below left=2pt] at (0,0) {$0$};
\draw[dimension] (.7,1.5) -- (2.2,1.5)
  node[midway,above] {$R$};
\draw[dimension] (-2.47,0) -- (-2.47,1.5)
  node[midway,left] {$R$};
\draw[thin] (-2.53,1.5) -- (-.86,1.5);
\node[align=center] at (0,-3.3)
  {$|\ell|\le R,\qquad |h-\xi\ell|\le R$};
\node[align=center] at (0,-4.0)
  {The transverse center moves with $\ell$};
\end{scope}
\end{tikzpicture}
\caption{Two-dimensional sections of the fitting regions. The cylinder
on the left has axial half-length $H$, transverse radius
$\sqrt\mu H$, and affine-approximation error $\mu H$.
Its inscribed ball allows comparison of fitted slopes. After
anisotropic normalization, small changes of the fitted direction
produce sheared boxes of the form shown on the right. The dashed
line $h=\xi\ell$ joins the centers of the transverse sections.
The panels show the geometry before rescaling and that of a
neighboring fit in the limit.}
\label{fig:cylinder-shear}
\end{figure}
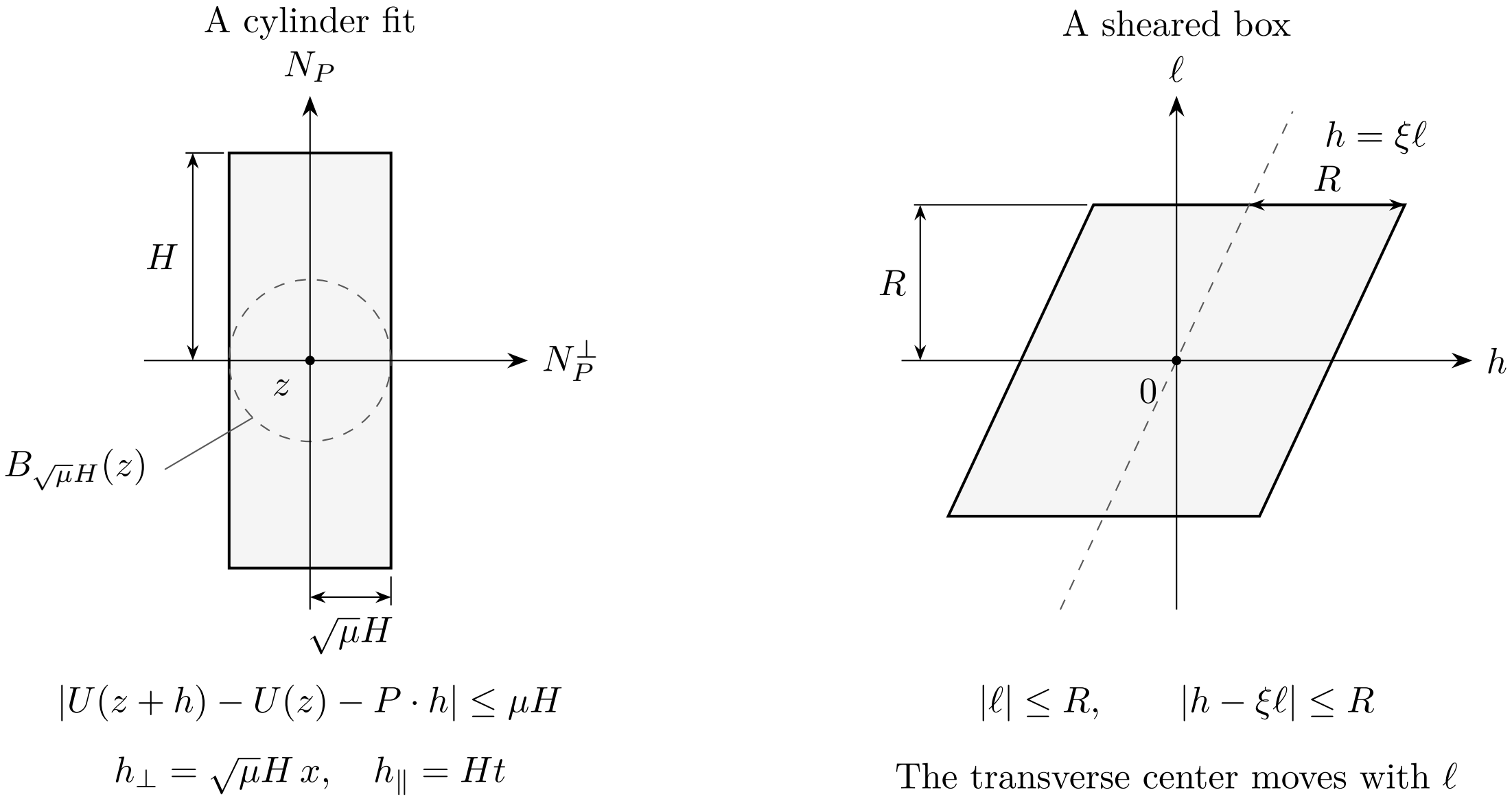

\begin{rem}\label{scalesq}
The square root also has a simple geometric interpretation. At
distance $H$ from the center, tilting the axis through an angle
$\theta$ produces a transverse displacement $H\sin\theta$, while
the axial projection changes by only $H(1-\cos\theta)$. For small
$\theta$ these quantities are of order $H\theta$ and $H\theta^2$,
respectively. Taking $\theta=\sqrt{\mu}$ therefore pairs the
transverse radius $H\sqrt{\mu}$ with the fitting error $\mu H$.
Figure~\ref{fig:cylinder-shear} illustrates the two geometries.
\end{rem}

\begin{rem}
The slope $P$ of a cylinder fit is not required to
coincide with $DU(z)$, even when $U$ is differentiable
at $z$. Indeed, the fitted slope describes the behaviour
of $U$ at a prescribed finite scale, whereas $DU(z)$
describes its infinitesimal behaviour at $z$. Furthermore,
changing the slope also changes the orientation of the
cylinder on which the approximation is required. For every fixed $\lambda>0$, differentiability at $z$,
provided that $DU(z)\ne0$, ensures that the choice
$P=DU(z)$ gives a successful fit at all sufficiently
small radii. The difficulty is to obtain quantitative
control of these radii uniformly over the family
$\mathcal U$. In particular, we cannot assume such
control at the outset of the argument.
\end{rem}

The next lemma is a version of \cite[Lemma~3.5]{InfinityInput}.
At a common center we allow the two parameters to differ by a factor
of at most two. We will need this freedom in Section~\ref{sec:scale-selection}
when we follow the fitted slopes through a growing number of scales.
The two conclusions have distinct roles. Control of the direction
tells us how the cylinders overlap. The sharper bound for the change
in the length of the slope controls the change in the diffusion
coefficient.

\begin{lem}\label{lem:cylinder-comparison}
Let $0<c_*\le C_*<\infty$. Suppose that the same function $U$
admits cylinder fits at $(z,H)$ and $(z',H')$ with parameters
$\mu,\mu'\in(0,1)$ and slopes $P,P'$ satisfying
$c_*\le |P|,|P'|\le C_*$. The following estimates hold with
constants depending only on $c_*,C_*$.
\begin{enumerate}
\item If $z=z'$, $H\le H'\le2H$ and $\tfrac12\le\mu'/\mu\le2$,
then, with $\theta=\sqrt{\max\{\mu,\mu'\}}$,
\begin{equation}\label{eq:cylinder-comparison}
 |P-P'|+|N_P-N_{P'}|\le C\theta,
 \qquad \big||P|-|P'|\big|\le C\theta^2.
\end{equation}
\item The same conclusions hold for equal radii $H$ and equal parameters
$\mu=\mu'=\theta^2$, if the centers $z,z'$ satisfy
\[
 |(z'-z)\cdot N_P|\le H/4,
 \qquad
 |z'-z-((z'-z)\cdot N_P)N_P|\le\theta H/4.
\]
\end{enumerate}
\end{lem}
\begin{proof}\leavevmode\par
\smallskip
\noindent\textbf{Step 1. Fits with the same center.}
The common inner ball first controls the full difference of the
slopes. An additional comparison along a longer axial segment then
gives the sharper estimate for their norms.
In the first case, both cylinders contain the ball
$B_{\theta H/\sqrt2}(z)$. Subtracting the two fitted affine functions
there gives
\[
 |(P-P')\cdot h|\le\mu H+\mu'H'\le3\theta^2H.
\]
Taking the supremum over this ball proves $|P-P'|\le C\theta$.
The normalization map $P\mapsto P/|P|$ is Lipschitz on the prescribed
range of slopes, and hence $|N_P-N_{P'}|\le C\theta$.
Choose a positive constant $c$, depending only on this comparison
constant, so small that $z+cHN_P$ lies in both cylinders. Indeed, its
transverse component relative to the second axis is at most
$cH|N_P-N_{P'}|\le Cc\theta H$, while its axial component has length
at most $cH$. Since the second transverse radius is at least
$\theta H/\sqrt2$, the asserted inclusion follows. Evaluation
at this point yields
\[
 |(P-P')\cdot N_P|\le C\theta^2.
\]
Since
\[
 (P-P')\cdot N_P=|P|-|P'|
       +|P'|(1-N_{P'}\cdot N_P),
 \qquad
 1-N_{P'}\cdot N_P=\tfrac12|N_P-N_{P'}|^2,
\]
the norm estimate follows.

\medskip
\noindent\textbf{Step 2. Fits with nearby centers.}
We first rewrite both approximations using increments from $z'$.
In the second case a ball $B_{c\theta H}(z')$, for a fixed sufficiently
small $c>0$, lies in both cylinders. Subtract the first fit at $z'$
from that fit at $z'+h$. It then approximates increments from $z'$
with error at most $2\theta^2H$. Comparison with the second fit on
the common ball proves the vector and direction estimates. The
segment $z'+sN_{P'}$, $|s|\le c'H$, lies in both cylinders if $c'>0$
is sufficiently small. The initial offsets use at most one quarter
of the first cylinder's radii, and the additional transverse offset
is at most $c'H|N_{P'}-N_P|$. Evaluation on this segment gives
$|(P-P')\cdot N_{P'}|\le C\theta^2$. The preceding identity with the
roles of the two slopes reversed proves the remaining assertion.
\end{proof}

\subsection{From cylinder fits to an entire limit}

We now isolate the geometric part of
\cite[Proposition~3.6]{InfinityInput}. In that proposition,
the infinity-Laplace equation determines the equation
satisfied by the limiting function. Here we impose no
differential equation on the approximating functions and
assume only continuity and the fitting properties stated
below. In Section~\ref{sec:scale-selection} we will identify
the equation satisfied by the limit when the rescaled
diffusion remains bounded.

Recall that in the argument by contradiction outlined in
Subsection~\ref{subproof}, the failure of a uniform power
rate of affine approximation leads to the selection of a
sequence of functions $U_i$, centers $z_i$, radii $r_i$
and flatness parameters $\lambda_i\to0$. At the selected
center $z_i$ and radius $r_i$, the parameter $\lambda_i$
is bad for $U_i$. At the same time, the selection ensures
that affine approximations with a larger parameter
$\Lambda\lambda_i$, for some fixed $\Lambda\ge4$, are
available both at $(z_i,r_i)$ and at nearby centers and
scales.

We subtract from $U_i$ an affine approximation corresponding
to the parameter $\Lambda\lambda_i$ at $(z_i,r_i)$ and
denote its slope by $P_i$. Writing $c_i=|P_i|$, we choose
coordinates in which the last unit vector is $P_i/c_i$.
After translating the center to the origin and normalizing
the axial radius to one, we magnify transverse distances
by a factor $1/\sqrt{\lambda_i}$ and divide the remaining
approximation error by $c_i\lambda_i$. Under this rescaling,
small changes in the directions of the fitted slopes give
rise to the sheared boxes introduced in
Section~\ref{sec:inputs}.

The following proposition shows that the rescaled errors
admit a subsequence converging locally uniformly to a
nonaffine entire function with sheared affine fits at every
center and every positive radius. The successful fits
provide the compactness needed to pass to the limit and
determine its fitting properties. The failed fit at
$(z_i,r_i)$ ensures that the limit cannot be affine.
Indeed, if the limit were affine, its slope could be used
to construct an affine approximation of $U_i$ with the
original parameter $\lambda_i$ at $(z_i,r_i)$ for all
sufficiently large $i$, contradicting the choice of the
sequence.

\begin{prop}
\label{prop:cylinder-compactness}
Let $0<\lambda_i<1$, $\lambda_i\to0$, $z_i\in\R^{m+1}$ and $r_i>0$.
Let $U_i$ be continuous on open sets $\Omega_i\subset\R^{m+1}$.
Suppose that there are constants $\Lambda\ge4$ and
$0<c_*\le C_*<\infty$ such that, for each fixed $M\ge2$ and all
sufficiently large $i$, we have $B_{3Mr_i}(z_i)\subset\Omega_i$
and the following properties hold.
\begin{enumerate}
\item The parameter $\lambda_i$ is bad at $(z_i,r_i)$.
\item The parameter $\Lambda\lambda_i$ is good at every $(z,r)$
with $|z-z_i|\le Mr_i$ and $0<r\le Mr_i$.
\item The slopes $P$ of the fits in (ii) satisfy
$c_*\le |P|\le C_*$.
\end{enumerate}
After discarding finitely many indices, choose a slope $P_i$ for a
fit with parameter $\Lambda\lambda_i$ at $(z_i,r_i)$. Put
$c_i=|P_i|$ and take orthonormal coordinates
with last unit vector $N_{P_i}$. In these coordinates define
\begin{equation}\label{eq:cylinder-normalization}
 v_i(x,t)=
 \frac{U_i\bigl(z_i+r_i(\sqrt{\lambda_i}x,t)\bigr)-U_i(z_i)-r_ic_it}
      {r_ic_i\lambda_i}.
\end{equation}
Then a subsequence of $\{v_i\}$ converges locally uniformly on $\R^m\times\R$ to a
continuous nonaffine function $v$. Furthermore, for every $z=(x,t)$ and $R>0$,
there are $\xi\in\R^m$ and $a\in\R$ such that
\begin{equation}\label{eq:geometric-sheared-fit}
 \bigl|v(x+h,t+\ell)-v(x,t)-\xi\cdot h
       -\bigl(a-{|\xi|^2}/{2}\bigr)\ell\bigr|\le C_0R
\end{equation}
whenever $|\ell|\le R$ and $|h-\xi\ell|\le R$. One may take
$C_0=4\Lambda/c_*$.
\end{prop}
\begin{proof} \leavevmode\par
\smallskip
\noindent\textbf{Step 1. Bounds for the rescaled slopes and functions.}
Write
\[
 \Phi_i(x,t)=z_i+r_i(\sqrt{\lambda_i}x,t),\qquad
 \theta_i=\sqrt{\Lambda\lambda_i}.
\]
All cylinder fits in this step have parameter $\theta_i^2$.
For any fixed $M$ and large $i$, even the cylinders at the
extremes of the ranges in (ii) lie inside $\Omega_i$, since
$1+\sqrt{1+\theta_i^2}<3$.

We begin with fits at $z_i$. Fix $R\ge2$ and let $P_{i,R}$ be a
slope at radius $Rr_i$. Starting at radius $r_i$ we double the
radius until a last step of ratio at most two brings us to $Rr_i$.
Summing the two estimates in Lemma~\ref{lem:cylinder-comparison}(i)
along this sequence gives
\begin{equation}\label{eq:coarse-axis-comparison}
 |N_{P_{i,R}}-N_{P_i}|\le C\theta_i(1+\log R),
 \qquad
 \big||P_{i,R}|-c_i\big|\le C\theta_i^2(1+\log R).
\end{equation}
Each comparison costs order $\theta_i$ in direction but only
order $\theta_i^2$ in length.

Fix $K\ge1$. We claim that $R=R(K)$ can be chosen so large that
the images $\Phi_i(x,t)$ of all points with $|x|,|t|\le K$ lie
within one quarter of both radii of the cylinder with slope
$P_{i,R}$, for all large $i$. Indeed, the axial offset from $z_i$
is at most $2Kr_i$. The transverse offset is at most
\[
 r_i\bigl(K\sqrt{\lambda_i}
       +CK\theta_i(1+\log R)\bigr)
\]
by \eqref{eq:coarse-axis-comparison}. The two bounds are smaller
than $Rr_i/4$ and $\theta_iRr_i/4$, respectively, once $R$ is large
enough, since $R/(1+\log R)\to\infty$.

Now fix $S>0$. At each $z=\Phi_i(x,t)$ in this region compare a
fit of radius $Rr_i$ with the enclosing fit at $z_i$ by
Lemma~\ref{lem:cylinder-comparison}(ii). Keeping $z$ fixed, we
can reach radius $Sr_i$ by a finite number of changes of radius
by factors between $1/2$ and $2$. The hypotheses supply all these
fits by taking $M\ge\max\{2K,R,S\}$. By part (i) of the lemma,
any resulting slope $P=(P_x,P_t)$ satisfies
\[
 |N_P-N_{P_i}|\le C_{K,S}\theta_i,\qquad
 \big||P|-c_i\big|\le C_{K,S}\theta_i^2.
\]
In particular $|P_x|\le C_{K,S}\sqrt{\lambda_i}$. To control
the axial component we use the identity
\[
 P_t-c_i=(|P|-c_i)-\tfrac12|P|\,|N_P-N_{P_i}|^2.
\]
Both terms on the right are of order $\lambda_i$. This is where
the sharper bound on the length of the slope enters. It follows
that the rescaled affine coefficients
\begin{equation}\label{eq:normalized-slope-bounds}
 \xi_i'=\frac{P_x}{c_i\sqrt{\lambda_i}},
 \qquad q_i'=\frac{P_t/c_i-1}{\lambda_i}
 \quad\hbox{satisfy}\quad |\xi_i'|+|q_i'|\le C_{K,S}.
\end{equation}
For the enclosing fit $P_{i,R}$ denote these coefficients by
$\xi_{i,R}'$ and $q_{i,R}'$. On $|x|,|t|\le K$ its fitting
inequality, divided by $r_ic_i\lambda_i$, yields
\[
 |v_i(x,t)|\le \frac{\Lambda R}{c_*}
             +K\bigl(|\xi_{i,R}'|+|q_{i,R}'|\bigr)\le C_K,
\]
as $R$ is already fixed in terms of $K$.

\medskip
\noindent\textbf{Step 2. The sheared domains of the rescaled fits.}
We next examine the fit at $z=\Phi_i(x,t)$ of radius $Sr_i$.
Its physical slope can have a transverse component of order
$\sqrt{\lambda_i}$, precisely the scale that we magnify in
\eqref{eq:cylinder-normalization}. Hence we must keep track of
the change of direction when describing the domain of the fit.
Abbreviate $\lambda=\lambda_i$ and put
\[
 \mathcal A=1+\lambda q_i',\qquad
 \mathcal N=(\mathcal A^2+\lambda|\xi_i'|^2)^{1/2},\qquad
 N_P=(\sqrt\lambda\,\xi_i',\mathcal A)/\mathcal N.
\]
By \eqref{eq:normalized-slope-bounds}, $\mathcal A$ and
$\mathcal N$ tend to one uniformly over the centers under
consideration. The exact decomposition
\begin{equation}\label{eq:mapped-cylinder-decomposition}
 (\sqrt\lambda h,\ell)
 =\frac{\ell \mathcal N}{\mathcal A}N_P
   +\biggl(\sqrt\lambda\biggl(h-\frac{\xi_i'}{\mathcal A}\ell\biggr),0\biggr)
\end{equation}
shows that $z+r_i(\sqrt{\lambda_i}h,\ell)$ belongs to
$Z_{\Lambda\lambda_i}(z,Sr_i;P)$ whenever
\begin{equation}\label{eq:contained-sheared-box}
 |\ell|\le S/2,
 \qquad \biggl|h-\frac{\xi_i'}{1+\lambda_iq_i'}\ell\biggr|\le S,
\end{equation}
for all sufficiently large $i$. To verify this, the first term in
\eqref{eq:mapped-cylinder-decomposition} has axial length at most
$(1+O_{K,S}(\lambda_i))S/2$. The residual has transverse projection
at most $\sqrt{\lambda_i}S$, which is less than $\theta_iS$, and
axial projection $O_{K,S}(\lambda_i S)$. The strict axial margin
therefore suffices. Dividing the fit by $r_ic_i\lambda_i$ gives,
for all increments in \eqref{eq:contained-sheared-box},
\begin{equation}\label{eq:normalized-increment-fit}
 |v_i(x+h,t+\ell)-v_i(x,t)-\xi_i'\cdot h-q_i'\ell|
       \le\frac\Lambda{c_i}S.
\end{equation}

\medskip
\noindent\textbf{Step 3. Local compactness.}
Fix a compact box $|x|,|t|\le K$. By hypothesis the box lies
in the domains of $v_i$ for all sufficiently large $i$. To see why
the sequence is equicontinuous there, it is important to choose
the fitting radius before estimating the affine increment. Given
$\eta>0$, take $S>0$ so small that $\Lambda S/c_*<\eta/3$.
For this fixed $S$, the coefficients in
\eqref{eq:normalized-slope-bounds} and the shear in
\eqref{eq:contained-sheared-box} are uniformly bounded. We can
therefore choose $\delta>0$ so that whenever $|(h,\ell)|<\delta$,
the increment satisfies \eqref{eq:contained-sheared-box} and
$|\xi_i'\cdot h+q_i'\ell|<\eta/3$. By
\eqref{eq:normalized-increment-fit} the oscillation over such
increments is less than $\eta$ for all sufficiently large $i$.
The remaining finitely many functions in the tail defined on the
box are uniformly continuous there. In view of the bound in Step~1,
a diagonal Arzel\`a--Ascoli argument on increasing boxes gives a
locally uniformly convergent subsequence, with continuous limit
$v$ satisfying $v(0,0)=0$.

\medskip
\noindent\textbf{Step 4. Passage of the fitting condition to the limit.}
Fix a center $(x,t)$ and radius $R>0$. We use a larger box before
passing to the limit so that the whole desired closed box remains
inside the approximating domains. In
\eqref{eq:normalized-increment-fit} take $S=4R$. Along a further
subsequence, the bounded coefficients satisfy
$(\xi_i',q_i')\to(\xi,q)$. The corresponding
shears $\xi_i'/(1+\lambda_iq_i')$ converge to $\xi$. Every increment
with $|\ell|\le R$ and $|h-\xi\ell|\le R$ consequently satisfies
\eqref{eq:contained-sheared-box} for large $i$. Passing to the limit
yields \eqref{eq:geometric-sheared-fit}, with $a=q+|\xi|^2/2$ and the stated
$C_0$. A further subsequence may be chosen separately for each
center and radius, since the limit function remains fixed and the
assertion is the existence of a fit at each such pair.

\medskip
\noindent\textbf{Step 5. Preservation of the failed fit.}
It remains to show that the limit is nonaffine. If it were affine,
its slope would give a successful fit for $U_i$ with the original
parameter $\lambda_i$, contradicting the selected failure.
Indeed, if $v(x,t)=\xi\cdot x+qt$, define in the physical coordinates
\[
 \widetilde P_i=c_i(\sqrt{\lambda_i}\xi,1+\lambda_iq).
\]
For large $i$ these slopes are nonzero. The cylinders
$Z_{\lambda_i}(z_i,r_i;\widetilde P_i)$ lie in one fixed box of the
normalized coordinates. Indeed, writing
$N_i=(\lambda_i|\xi|^2+(1+\lambda_iq)^2)^{1/2}\to1$, a point of such
a cylinder in units of $r_i$ has the form
\[
 s\frac{(\sqrt{\lambda_i}\xi,1+\lambda_iq)}{N_i}
       +\sqrt{\lambda_i}\zeta,
 \qquad |s|\le1,\quad |\zeta|\le1,
\]
with $\zeta\in\R^{m+1}$ perpendicular to its axis. Its normalized coordinates
satisfy $|x|\le |\xi|/N_i+1$ and $|t|\le1+\sqrt{\lambda_i}$.
The error of the proposed affine fit is exactly
\[
 r_ic_i\lambda_i\bigl(v_i(x,t)-\xi\cdot x-qt\bigr)
       =o(\lambda_ir_i)
\]
uniformly on this box. It is eventually at most $\lambda_ir_i$ on
the entire cylinder, contradicting badness. Thus $v$ is nonaffine.
\end{proof}

\subsection{Sheared fits, changes of frame, and a logarithmic modulus}

The limit in Proposition~\ref{prop:cylinder-compactness} admits
a sheared affine fit at every center and at every positive radius,
with the same constant $C_0$. To use this information in
Section~\ref{sec:transition}, we need to know how the fits transform
under a change of frame and how much the function can oscillate in
a fixed region after normalization. We give the geometric arguments
of \cite[Lemmas~4.1--4.2]{InfinityInput} in the form needed here.

\begin{defn}\label{Fclass}
Let $\mathcal F_{m,C_0}$ be the class of continuous functions on
$\R^m\times\R$ with the sheared affine fits \eqref{eq:sheared-fit}.
A function $v$ in this class is \emph{centered} if $v(0,0)=0$
and $(\xi,a)=(0,0)$ is a fit there of radius one.
\end{defn}

\begin{rem}
Membership in $\mathcal F_{m,C_0}$ imposes no differential equation
on $v$. Enlarging $C_0$ if necessary, we assume $C_0\ge1$.
\end{rem}

To normalize a fit it is natural to move its center to the
origin, change its radius to one and subtract its affine function.
There is one further point. The shear of the box is determined by
the transverse slope of that same affine function. Subtracting the
slope thus calls for a corresponding shear of the coordinates.

\begin{lem}\label{lem:fit-frame}
If $v\in\mathcal F_{m,C_0}$, $z_0=(x_0,t_0)$, $R>0$, and
$(\xi_0,a_0)\in\R^m\times\R$, then
\begin{equation}\label{eq:fit-frame}
 \bar v(y,s)=
 \frac{v(x_0+R(y+\xi_0s),t_0+Rs)-v(x_0,t_0)}R
       -\xi_0\cdot y-\bigl(a_0+{|\xi_0|^2}/2\bigr)s
\end{equation}
belongs to $\mathcal F_{m,C_0}$. An old fit $(\xi,a)$ at the
corresponding center and radius $Rr$ becomes the fit
$(\xi-\xi_0,a-a_0)$ at radius $r$. In particular, choosing $(\xi_0,a_0)$
as a fit of $v$ at $(z_0,R)$ makes $\bar v$ centered.
\end{lem}
\begin{proof}
Recall that the axial slope is $q_0=a_0-|\xi_0|^2/2$.
The plus sign in \eqref{eq:fit-frame} comes from evaluating
the affine increment in the sheared coordinates. After division by
$R$ it becomes
\[
 \xi_0\cdot(y+\xi_0s)+q_0s
 =\xi_0\cdot y+\bigl(a_0+{|\xi_0|^2}/{2}\bigr)s.
\]
An increment $(h,\ell)$ in the new coordinates corresponds to the
old increment $R(h+\xi_0\ell,\ell)$. The old box conditions become
$|\ell|\le r$ and $|h-(\xi-\xi_0)\ell|\le r$. After division by $R$
and subtraction of the affine correction in \eqref{eq:fit-frame},
the old affine increment is
\[
 (\xi-\xi_0)\cdot h+
 \bigl(a-a_0-{|\xi-\xi_0|^2}/2\bigr)\ell.
\]
The fitting error is at most $C_0r$, as required.
\end{proof}

To bound oscillations, we compare the parameters $\xi$ and
$a=q+|\xi|^2/2$ at successive dyadic radii. Each changes by a
bounded amount, even when the transverse slope is large. On
returning to the axial slope $q$, the accumulated logarithmic
bound for $\xi$ enters quadratically. This accounts for the square
of the logarithm in the following lemma.

\begin{lem}\label{lem:fit-modulus}
Let $v\in\mathcal F_{m,C_0}$ be centered. Put
$L(K)=1+\log K$ and
$\mathcal B_K=\{(x,t):|x|\le K,\ |t|\le K\}$ for $K\ge2$.
Then there is $C=C(m,C_0)$ such that
\begin{equation}\label{eq:fit-growth}
 |v(x,t)|\le CK L(K)^2\qquad((x,t)\in\mathcal B_K).
\end{equation}
Every fit $(\xi,a)$ at a center of $\mathcal B_K$ and radius $r>0$
satisfies
\begin{equation}\label{eq:fit-parameter-log}
 |\xi|+|a|\le C\bigl(L(K)+|\log r|\bigr).
\end{equation}
In particular, for $0<|z-z'|\le1/2$ and $z,z'\in\mathcal B_K$,
\begin{equation}\label{eq:fit-log-modulus}
 |v(z)-v(z')|\le C_K|z-z'|
             (1+|\log|z-z'||)^2.
\end{equation}
Thus for every $\beta\in(0,1)$ the centered functions have a
common $C^{0,\beta}$ bound on $\mathcal B_K$, depending only on
$m,C_0,K$ and $\beta$.
\end{lem}
\begin{proof} \leavevmode\par
\smallskip
\noindent\textbf{Step 1. Comparison at one center.}
First compare fits $(\xi,a)$ and $(\xi',a')$ at one center and radii
$R\le R'\le2R$. On the common horizontal slice their difference
has absolute value at most $3C_0R$, so $|\xi-\xi'|\le3C_0$.
Choose a fixed $c>0$ small enough that the increment $(cR\xi,cR)$
lies in both boxes. This is possible since
$|(\xi-\xi')cR|\le3C_0cR$. At this increment the difference of the two
affine expressions is
\[
 \left(a-a'+\tfrac12|\xi-\xi'|^2\right)cR.
\]
Since the absolute value of this difference is at most $3C_0R$,
we obtain $|a-a'|\le C(C_0)$. The bound involves only the
slope difference, however large the slopes themselves might be.
This explains the choice of $a$ as the second fit parameter.
Successive dyadic comparisons with the centered fit imply that
every fit at the origin with radius $r>0$ satisfies
\begin{equation}\label{eq:origin-parameter-log}
 |\xi|+|a|\le C(1+|\log r|).
\end{equation}
This conclusion concerns every choice of fit, since the comparisons
were independent of such choices.

\medskip
\noindent\textbf{Step 2. An enclosing fit and bounds on the function.}
The box of a fit may be sheared, so a radius comparable to $K$
alone does not guarantee that it contains $\mathcal B_K$. The
additional logarithmic factor compensates for the bound on the
shear obtained in Step 1.
Fix $K\ge2$ and set $R=AKL(K)$, where $A$ is a large constant
depending only on $C_0$. For a fit $(\xi_R,a_R)$ of radius $R$ at
the origin, \eqref{eq:origin-parameter-log} implies that the box
$\mathcal B_K$ lies in its quarter-radius interior, namely
\[
 |t|\le R/4,\qquad |x-t\xi_R|\le R/4.
\]
To see this uniformly in $K$, use
$\log R\le\log A+2L(K)$ and choose $A$ larger than a fixed multiple
of $1+\log A$. The fitting estimate then gives
\[
 |v(x,t)|\le C_0R+|\xi_R|K+
          \left(|a_R|+\tfrac12|\xi_R|^2\right)K
       \le CKL(K)^2,
\]
proving \eqref{eq:fit-growth}.

\medskip
\noindent\textbf{Step 3. Fit parameters at arbitrary centers and radii.}
The enclosing fit transfers the bounds at the origin to every
center of $\mathcal B_K$. We can then change the radius while
keeping that center fixed.
Let $(\xi_z,a_z)$ be a radius-$R$ fit at $z=(x,t)\in\mathcal B_K$.
Compare it with the enclosing fit at the origin. Subtracting the
enclosing fit at $z$ from its values at horizontal increments of
length at most $R/2$ yields $|\xi_z-\xi_R|\le6C_0$. For a sufficiently
small constant $c'>0$, the increment $(c'R\xi_z,c'R)$ from $z$ stays
inside the enclosing box as well as the new box. In fact,
$|x-t\xi_R|+c'R|\xi_z-\xi_R|\le R/4+6c'C_0R$ and
$|t|+c'R\le R/4+c'R$. The same affine identity as in Step~1
gives $|a_z-a_R|\le C(C_0)$. Thus
$|\xi_z|+|a_z|\le CL(K)$. Dyadic comparisons at $z$ between radius
$R$ and arbitrary radius $r$ give
\[
 |\xi|+|a|\le CL(K)+C(1+|\log(r/R)|)
       \le C\bigl(L(K)+|\log r|\bigr),
\]
which proves \eqref{eq:fit-parameter-log}.

\medskip
\noindent\textbf{Step 4. A modulus for arbitrary increments.}
We estimate transverse and axial increments separately. A
transverse increment already lies in a fitted box of comparable
radius. An axial increment requires a larger radius to allow for
the shear.
A horizontal increment $h$, $0<|h|\le1/2$, can be evaluated in a
fit of radius $r=|h|$. This gives
\begin{equation}\label{eq:fit-horizontal-modulus}
 |v(x+h,t)-v(x,t)|
       \le Cr\bigl(L(K)+|\log r|\bigr).
\end{equation}
For a vertical increment $\ell$ with $0<|\ell|\le1/2$, put
$B=L(K)+|\log|\ell||$ and choose radius $r=A'|\ell|B$.
The constant $A'\ge1$ can be fixed so large that
\eqref{eq:fit-parameter-log} gives $|\xi\ell|\le r$ for every fit
at this radius. Indeed,
\[
 |\log r|\le|\log|\ell||+\log A'+\log B
              \le2B+\log A',
\]
so $|\xi|\le C(3+\log A')B$, and it suffices to choose
$A'\ge C(3+\log A')$. The vertical increment is then inside the
fitted box. Hence
\begin{equation}\label{eq:fit-vertical-modulus}
 |v(x,t+\ell)-v(x,t)|
 \le\left(|a|+\tfrac12|\xi|^2\right)|\ell|+C_0r
 \le C|\ell|\bigl(L(K)+|\log|\ell||\bigr)^2.
\end{equation}
Apply \eqref{eq:fit-horizontal-modulus} and
\eqref{eq:fit-vertical-modulus} successively between $z$ and $z'$.
Writing $d=|z-z'|$, we have $|h|,|\ell|\le d$, and
$s\mapsto s(L(K)+|\log s|)^2$ is increasing on $(0,1/2]$
for $K\ge2$. This gives \eqref{eq:fit-log-modulus}. The asserted
H\"older bounds follow from \eqref{eq:fit-growth} and
$d(1+|\log d|)^2\le C_\beta d^\beta$ for $0<d\le1/2$.
\end{proof}

\section{Rigidity for the positive-diffusion transition equation}
\label{sec:transition}

Suppose that the rescaled diffusion has a finite, strictly
positive limit $\tau$. In Section~\ref{sec:scale-selection} we will
show that the entire limit obtained from
Proposition~\ref{prop:cylinder-compactness} then solves an equation
with diffusion in all directions. One might expect a classical
elliptic Liouville argument to apply immediately. However, there are two
difficulties. The first is that  ellipticity depends on the unknown transverse
gradient, and the second is that the sheared fits allow the slopes to change with the
scale. We show how to use the geometry of the fits to resolve both
difficulties.

We return to the notation of Section~\ref{sec:geometry}, with
$m\ge1$ the transverse dimension, $N=m+1$ and
$z=(x,t)\in\R^m\times\R$. The variable $t$ is the distinguished
spatial coordinate. For fixed $\tau>0$ the equation is
\begin{equation}
 F_\tau[v]
 :=D^2v[(D_xv,1),(D_xv,1)]+\tau\Delta_xv=0.
 \label{eq:tr-equation}
\end{equation}
For $\zeta\in\R^m$, set
\begin{equation}
 A_\tau(\zeta)=
 \begin{pmatrix}\tau I_m+\zeta\otimes \zeta&\zeta\\\zeta^T&1\end{pmatrix},
 \qquad
 S_\tau(\zeta)=
 \begin{pmatrix}\sqrt\tau I_m&\zeta\\0&1\end{pmatrix}.
 \label{eq:tr-factor}
\end{equation}
Thus $A_\tau=S_\tau S_\tau^T$ and
$F_\tau[v]=\operatorname{tr}(A_\tau(D_xv)D^2v)$.
In particular, $A_\tau(\zeta)$ is positive definite for every $\zeta$.
For each fixed $\tau>0$,
\begin{equation}
 \|S_\tau(\zeta)\|_{\mathrm{op}}+\|S_\tau(\zeta)^{-1}\|_{\mathrm{op}}
 \leq C_\tau(1+|\zeta|).
 \label{eq:tr-factor-bounds}
\end{equation}
To see why there is no positive lower ellipticity bound independent
of $\zeta$, take $h=\zeta/|\zeta|$ for $\zeta\ne0$. At the
vector $(h,-\zeta\cdot h)$ the quadratic form of $A_\tau(\zeta)$
has value $\tau$, whereas the squared length of the vector is
$1+|\zeta|^2$.

The following theorem is the main result of the section.

\begin{thm}
\label{thm:transition-liouville}
Let $\tau>0$ and $0\le C_0<\infty$. Suppose that
$v\in C(\R^m\times\R)$ is a viscosity solution of
\eqref{eq:tr-equation} with sheared affine fits
\eqref{eq:sheared-fit} of constant $C_0$ at every center and
every positive radius. Then $v$ is affine.
\end{thm}

The fitting hypothesis in Theorem \ref{thm:transition-liouville} is the same as in
Theorem~\ref{thm:zero-liouville}. To see what the presence of
$\tau$ adds, recall the quantity $a$ used to describe an affine
fit in Definition~\ref{shearedaffine}. If $P=(\xi,q)$ is its
gradient, then
\begin{equation}
 a=H(P)=q+\tfrac12|\xi|^2.
 \label{eq:tr-fit}
\end{equation}
The same function $H$ provides a way of writing
\eqref{eq:tr-equation} in divergence form. In fact, for
$P=(P_x,P_t)$ put
\[
 G_\tau(P)=\tau\exp\bigl(H(P)/\tau\bigr)-\tau-P_t .
\]
The Hessian of $G_\tau$ is a positive scalar multiple of
$A_\tau(P_x)$. Thus, formally, each difference of two translates
of $v$ solves a linear divergence form equation. A global bound
on $Dv$ would give uniform ellipticity of this equation and at
the same time bound the difference of the translates. This is
the setting in which the classical Liouville argument applies.

To obtain the global Lipschitz bound, we first prove a local
estimate in coordinates adapted to one fit. We then let the fitting radius tend to infinity and
show that the fitted slopes and shears remain bounded.
Finally we justify the divergence form for viscosity solutions and
carry out the argument with translates.

\begin{rem}
It is natural to ask whether the envelope argument used in
\cite[Sections~4--8]{InfinityInput} to establish rigidity for
the zero-diffusion equation can also be applied when $\tau>0$.
There is, however, an obstruction to a direct extension of
that argument. To explain this, recall the forward quadratic
envelope
\[
 P_sv(x,t)
 =\sup_{y\in\R^m}
 \left\{v(y,t+s)-\frac{|y-x|^2}{2s}\right\},
 \qquad s>0.
\]
For solutions of the zero-diffusion equation with subquadratic
growth in $x$, locally uniformly in $t$, the associated
envelope slope
\[
 s\longmapsto\frac{P_sv(x,t)-v(x,t)}{s}
\]
is nondecreasing. This monotonicity plays an important role
in the proof of the Liouville theorem in
\cite{InfinityInput}, see in particular Lemma~4.4 therein.
Related monotonicity properties were established earlier by
Evans and Savin \cite[Theorem~3.1]{EvansSavin2008}. To see why positive diffusion changes the situation, consider
the Hamiltonian
\[
 H(Dv)=v_t+\frac12|D_xv|^2.
\]
For smooth solutions of the transition equation we have
\[
 (\partial_t+D_xv\cdot D_x)H(Dv)
 =F_0[v]=-\tau\Delta_xv.
\]
When $\tau=0$, the Hamiltonian is therefore constant along
the integral curves of the vector field $(D_xv,1)$. When
$\tau>0$, the right-hand side has no prescribed sign. In fact, the monotonicity of the forward envelope slope
can fail even for smooth entire solutions with subquadratic
growth in $x$, locally uniformly in $t$. To see this, fix
$\tau>0$ and define $g$ and $\psi$ on $\R$ by
\[
 \tau g(r)+\tfrac13g(r)^3=r,\qquad
 \psi(r)=\int_0^r g(s)\dd s.
\]
The function $g$ is smooth and odd, and
$(\tau+g^2)g'=1$. In particular, $\psi$ is even and
$\psi(r)=O(|r|^{4/3})$ as $|r|\to\infty$. Put
\[
 v(x,t)=\psi(x_1)-\tfrac12t^2.
\]
Then $F_\tau[v]=(\tau+g(x_1)^2)g'(x_1)-1=0$.
Moreover, $\psi(0)=\psi'(0)=0$ and
$0<\psi''\le1/\tau$, so $\psi(y_1)\le |y|^2/(2\tau)$.
Consequently, for $0<s<\tau$ the supremum defining
$P_sv(0,t)$ is attained at $y=0$. Hence
\[
 \frac{P_sv(0,t)-v(0,t)}s=-t-\frac{s}{2},
\]
which is strictly decreasing in $s$. Thus the monotonicity
in \cite[Lemma~4.4]{InfinityInput} does not extend to
positive diffusion under the same growth assumption.

This example does not satisfy the fitting hypothesis of
Theorem~\ref{thm:transition-liouville}. Indeed, evaluating
a fit centered at the origin at $(\pm Re_1,0)$ and adding
would give $\psi(R)\le C_0R$ for every $R>0$, whereas
$\psi(R)/R\to\infty$ since $g(R)\to\infty$ and $g$ is
increasing.
This motivates the different approach adopted below, based
on gradient estimates and the convex variational structure
of the transition equation.
\end{rem}

\subsection{Normalization and local regularity}

The first lemma provides the changes of coordinates used throughout the
argument. The shear follows the fitted transverse slope, and the affine
subtraction removes the selected fit. The preservation of $\tau$ is
important because the same local estimate must apply after every such
normalization.

\begin{lem}
\label{lem:tr-invariance}
Suppose that $v$ solves \eqref{eq:tr-equation} in $\R^m\times\R$.
Let $z_0=(x_0,t_0)\in\R^m\times\R$, $R>0$, $\xi_0\in\R^m$
and $a_0\in\R$. Then the function
\begin{equation}
 \bar v(y,s)
 =\frac{v(x_0+R(y+\xi_0s),t_0+Rs)-v(z_0)}R
 -\xi_0\cdot y-\bigl(a_0+{|\xi_0|^2}/{2}\bigr)s
 \label{eq:tr-frame}
\end{equation}
solves the same equation with the same value of $\tau$.
If $v$ has the fits \eqref{eq:sheared-fit}, then $\bar v$ has sheared
affine fits with the same constant $C_0$. Choosing $(\xi_0,a_0)$ to
be a radius-$R$ fit at
$z_0$ makes $\bar v(0,0)=0$ and makes $(0,0)$ a radius-one fit there.
\end{lem}

\begin{proof}
Let
\[
 \mathsf S=S_1(\xi_0)=\begin{pmatrix}I_m&\xi_0\\0&1\end{pmatrix}.
\]
For smooth functions, at corresponding points,
\[
 D_y\bar v=D_xv-\xi_0,
 \qquad D^2\bar v=R\mathsf S^TD^2v\,\mathsf S,
 \qquad \mathsf S(D_y\bar v,1)=(D_xv,1).
\]
Also $\Delta_y\bar v=R\Delta_xv$, since horizontal coordinate vectors
are fixed by $\mathsf S$. Hence
$F_\tau[\bar v]=RF_\tau[v]$.
Pulling smooth upper and lower tests through the invertible affine map
proves the same assertion for viscosity solutions.
By Lemma~\ref{lem:fit-frame}, a fit $(\xi,a)$ at radius $R\rho$
becomes a fit $(\xi-\xi_0,a-a_0)$ at the corresponding center
and radius $\rho$. This proves the remaining assertions.
\end{proof}

Recall that $v$ is centered in the sense of Definition~\ref{Fclass}
if $v(0,0)=0$ and $(0,0)$ is a radius-one fit there.
Lemma~\ref{lem:fit-modulus}, which uses only the fits, implies that for
every $\beta\in(0,1)$ and $0<K<\infty$, centered functions satisfy
\begin{equation}
 \|v\|_{C^{0,\beta}(B_K)}\leq C(m,C_0,K,\beta).
 \label{eq:tr-fit-holder}
\end{equation}
Indeed, that lemma bounds local increments by
$C_Kr(1+|\log r|)^2$, and this is bounded by $C_{K,\beta}r^\beta$.
No equation is used in \eqref{eq:tr-fit-holder}.

We now use the equation to improve this modulus to a Lipschitz bound.
The restriction $\beta>2/3$ in the next lemma allows the concavity term
in the doubling-variables argument to dominate its errors. It imposes
no extra assumption on the centered fitting class, since
\eqref{eq:tr-fit-holder} is available for every $\beta<1$.

\begin{lem}
\label{lem:tr-local-lipschitz}
Let $\tau>0$, $\beta\in(2/3,1)$, and $0\le M_0<\infty$.
If $v\in C^{0,\beta}(B_2)$ solves \eqref{eq:tr-equation} in $B_2$ and
\[
 \|v\|_{\mathrm L^\infty(B_2)}+[v]_{C^{0,\beta}(B_2)}\leq M_0,
\]
then
\begin{equation}
 \operatorname{Lip}(v;B_1)\leq C(m,\tau,\beta,M_0).
 \label{eq:tr-lipschitz-bound}
\end{equation}
The constant is uniform when $\tau$ ranges over a compact subset of
$(0,\infty)$.
\end{lem}

\begin{proof}\leavevmode\par
\smallskip
\noindent\textbf{Step 1. Choose a concave penalty and localize the contact points.}
The term $L\phi(|z-w|)$ tests the desired Lipschitz bound. Its small
concave correction will provide a strictly negative second derivative,
while the quadratic term below keeps the first contact point near a
prescribed center. We may increase $M_0$ to ensure that $M_0\geq1$.
Choose
\[
 0<\theta<3\beta-2,
 \qquad
 c_\theta=\frac1{2(1+\theta)3^\theta},
 \qquad
 \phi(r)=r-c_\theta r^{1+\theta}\quad(0\leq r\leq3).
\]
Then
\begin{equation}
 \frac r2\leq\phi(r)\leq r,
 \qquad \frac12\leq\phi'(r)\leq1,
 \qquad \phi''(r)=-c_\theta\theta(1+\theta)r^{\theta-1}
 \quad(0<r\leq3).
 \label{eq:tr-phi}
\end{equation}
Fix $z_0\in B_1$, set $K=512M_0$, and consider on
$\overline{B}_{3/2}\times\overline{B}_{3/2}$ the function
\[
 \Psi(z,w)
 =v(z)-v(w)-L\phi(|z-w|)-K|z-z_0|^2.
\]
We prove that for sufficiently large $L$, depending only on the quantities
in the lemma, this function has no positive maximum.
Suppose otherwise, and let $(z,w)$ be a point of positive maximum.
Write $r=|z-w|$ and $e=(z-w)/r$.
Since $\Psi(z,z)\leq0$, one has $r>0$.
Positivity, the H\"older bound, and \eqref{eq:tr-phi} give
\begin{equation}
 r\leq\bigl({2M_0}/{L}\bigr)^{1/(1-\beta)},
 \qquad K|z-z_0|^2\leq M_0r^\beta.
 \label{eq:tr-contact-scales}
\end{equation}
Also $K|z-z_0|^2\leq2M_0$, so $|z-z_0|\leq1/16$.
For large $L$, the first estimate gives $r<1/8$.
Both points are therefore interior to $B_{3/2}$.

\medskip
\noindent\textbf{Step 2. Compare the viscosity inequalities at the two points.}
The gradients of the two test functions differ only by the derivative
of the localization term. The second estimate in
\eqref{eq:tr-contact-scales} makes this difference small as the contact
points approach one another. Let $\pi\colon\R^N\to\R^m$ denote horizontal projection and put
\[
 P_z=L\phi'(r)e+2K(z-z_0),
 \qquad P_w=L\phi'(r)e,
 \qquad \zeta_z=\pi P_z,
 \qquad \zeta_w=\pi P_w.
\]
The estimates above imply, for $L\geq1$,
\begin{equation}
 |\zeta_z|+|\zeta_w|\leq CL,
 \qquad |\zeta_z-\zeta_w|\leq Cr^{\beta/2}.
 \label{eq:tr-jet-gradients}
\end{equation}
Here and in the rest of this proof, constants may depend on
$m,\tau,\beta,M_0$, and the chosen $\theta$, but not on $L,r,z,w$.
Define
\[
 B=L\left(\phi''(r)e\otimes e
  +\frac{\phi'(r)}r(I_N-e\otimes e)\right),
 \qquad
 \mathcal H=
 \begin{pmatrix}B+2KI_N&-B\\-B&B\end{pmatrix}.
\]
The theorem of sums for viscosity jets \cite[Theorem~3.2]{CIL}
supplies, for every $\eta>0$, matrices $X_\eta,Y_\eta$ such that
\[
 (P_z,X_\eta)\in\overline J^{2,+}v(z),
 \qquad (P_w,Y_\eta)\in\overline J^{2,-}v(w),
\]
and
\begin{equation}
 \begin{pmatrix}X_\eta&0\\0&-Y_\eta\end{pmatrix}
 \leq\mathcal H+\eta\mathcal H^2.
 \label{eq:tr-ishii-matrix}
\end{equation}
Continuity of the operator allows its viscosity inequalities to be used
on these closed jets. Thus
\begin{equation}
 0\leq
 \operatorname{tr}(A_\tau(\zeta_z)X_\eta)
 -\operatorname{tr}(A_\tau(\zeta_w)Y_\eta).
 \label{eq:tr-jet-pde}
\end{equation}

\medskip
\noindent\textbf{Step 3. Use a reflection to retain the negative radial term.}
The matrix inequality in \eqref{eq:tr-ishii-matrix} must be combined
with the two different coefficient matrices in \eqref{eq:tr-jet-pde}.
We can multiply $S_w=S_\tau(\zeta_w)$ on the right by any
orthogonal matrix $O$ without changing $S_wS_w^T$. We choose a
reflection so that $S_w-S_wO$ takes values precisely in the
direction $e$ in which the penalty is concave. This will give a
negative term whose size we can estimate even when the lower
ellipticity bound deteriorates with $L$.
Set
\[
 S_z=S_\tau(\zeta_z),\qquad
 \omega=\frac{S_w^{-1}e}{|S_w^{-1}e|},\qquad
 \delta=\frac1{|S_w^{-1}e|},\qquad O=I_N-2\omega\otimes\omega.
\]
Then $O$ is orthogonal, $S_w\omega=\delta e$, and
\eqref{eq:tr-factor-bounds} and \eqref{eq:tr-jet-gradients} give
\begin{equation}
 \delta\geq cL^{-1}.
 \label{eq:tr-reflection-size}
\end{equation}
Set $D=S_z-S_w$ and $E=S_z-S_wO$. Since $\zeta$ occurs only in the
last column of $S_\tau(\zeta)$, we have
\begin{equation}
 \|D\|_{\mathrm F}=|\zeta_z-\zeta_w|\leq Cr^{\beta/2},
 \qquad E=D+2\delta e\otimes\omega.
 \label{eq:tr-factor-difference}
\end{equation}
Write
\[
 T=\begin{pmatrix}S_z\\S_wO\end{pmatrix}.
\]
Multiplying \eqref{eq:tr-ishii-matrix} on the left by $T^T$ and
on the right by $T$, taking traces and using \eqref{eq:tr-jet-pde}
gives
\[
 0\leq
 \tr(E^TBE)+2K\tr(A_\tau(\zeta_z))+
 \eta\|\mathcal H T\|_{\mathrm F}^2 .
\]
Indeed, the trace on the left of the matrix inequality is the
difference in \eqref{eq:tr-jet-pde}, and
$\tr(T^T\mathcal H^2T)=\|\mathcal H T\|_{\mathrm F}^2$.
For fixed $L$ and fixed contact points, neither $T$ nor $\mathcal H$
depends on $\eta$. Letting $\eta\downarrow0$ gives
\begin{equation}
 0\leq \tr(E^TBE)+2K\tr(A_\tau(\zeta_z)).
 \label{eq:tr-reflected-inequality}
\end{equation}
No convergence of the jet matrices is needed in this passage.

\medskip
\noindent\textbf{Step 4. Dominate the error terms and conclude.}
The reflection affects only the radial component of $E$. In fact,
\[
 |E^Te|^2=|D^Te+2\delta\omega|^2
  \geq 2\delta^2-\|D\|_{\mathrm F}^2,
 \qquad
 (I_N-e\otimes e)E=(I_N-e\otimes e)D.
\]
Since $\phi''<0$, it follows that
\begin{align*}
 \tr(E^TBE)
 &=L\phi''(r)|E^Te|^2
 +\frac{L\phi'(r)}r\|(I_N-e\otimes e)E\|_{\mathrm F}^2\\
 &\leq2\delta^2L\phi''(r)
 +L\left(|\phi''(r)|+\frac{\phi'(r)}r\right)\|D\|_{\mathrm F}^2.
\end{align*}
Since $\tr(A_\tau(\zeta_z))=m\tau+|\zeta_z|^2+1\le CL^2$,
using \eqref{eq:tr-phi}, \eqref{eq:tr-reflection-size} and
\eqref{eq:tr-factor-difference} in
\eqref{eq:tr-reflected-inequality}, we obtain
\begin{equation}
 0\leq-cL^{-1}r^{\theta-1}
  +CLr^{\beta-1}+CL^2.
 \label{eq:tr-final-contact-inequality}
\end{equation}
After division by $L^{-1}r^{\theta-1}$, the sum of the positive
terms is bounded by
\[
 C\left(L^2r^{\beta-\theta}+L^3r^{1-\theta}\right).
\]
Here $\theta<3\beta-2<\beta<1$. Substituting the upper bound
for $r$ in \eqref{eq:tr-contact-scales}, we find that both terms
have the same strictly negative exponent of $L$,
\[
 2-\frac{\beta-\theta}{1-\beta}
 =3-\frac{1-\theta}{1-\beta}
 =-\frac{3\beta-2-\theta}{1-\beta}<0.
\]
This is where we need $\beta>2/3$.
For large $L$ the two positive terms together are therefore
strictly smaller than $cL^{-1}r^{\theta-1}$, contradicting
\eqref{eq:tr-final-contact-inequality}.
Consequently $\Psi\leq0$ for this choice of $L$ and every $z_0\in B_1$.
Taking $z=z_0$ gives
$v(z_0)-v(w)\leq L|z_0-w|$ for $w\in B_1$.
Interchanging the two points proves \eqref{eq:tr-lipschitz-bound}.
All factor and inverse-factor estimates used above are uniform for
$\tau$ in a compact subset of $(0,\infty)$, which proves the final assertion.
\end{proof}

\subsection{From local to global Lipschitz bounds}

The preceding lemma gives the same local bound in every centered frame.
To return to the original coordinates, we must also control the affine
slopes and shears used to define those frames. The next proof obtains
this control by comparing each large-scale fit with the values of $v$
at fixed points.

\begin{lem}
\label{lem:tr-global-lipschitz}
Under the hypotheses of Theorem~\ref{thm:transition-liouville}, $v$ is
globally Lipschitz. The global Lipschitz constant may depend on $v$.
\end{lem}

\begin{proof}\leavevmode\par
\smallskip
\noindent\textbf{Step 1. Normalize the fits on expanding scales.}
Subtract $v(0,0)$, and choose, for each $R\geq2$, a radius-$R$ fit
$(\xi_R,a_R)$ at the origin. Let $v_R$ be the centered function
\eqref{eq:tr-frame} with these parameters. By
\eqref{eq:tr-fit-holder}, applied for example with $\beta=7/8$ on $B_2$,
and Lemma~\ref{lem:tr-local-lipschitz},
\begin{equation}
 \operatorname{Lip}(v_R;B_1)\leq M
 \label{eq:tr-centered-lipschitz}
\end{equation}
with $M=M(m,\tau,C_0)$ independent of $R$.

\medskip
\noindent\textbf{Step 2. Bound the fitted affine slopes.}
Although the estimate for $v_R$ is uniform, its definition contains the
possibly varying parameters $(\xi_R,a_R)$. Fixed horizontal increments
first control $\xi_R$. A fixed increment in the distinguished coordinate
then controls the ordinary coefficient of $t$. For any horizontal
unit vector $e$, the point $(e/R,0)$ belongs to $B_1$.
Using $v_R(0,0)=0$ in \eqref{eq:tr-centered-lipschitz} gives
\[
 |v(e,0)-\xi_R\cdot e|\leq M.
\]
It follows that
\begin{equation}
 |\xi_R|\leq M+\sup_{|e|=1}|v(e,0)|=:M_1<\infty.
 \label{eq:tr-bounded-horizontal-slopes}
\end{equation}
Write $q_R=a_R-|\xi_R|^2/2$. For sufficiently large $R$, the point
$(-\xi_R/R,1/R)$ is in $B_1$. The frame formula gives
\[
 Rv_R(-\xi_R/R,1/R)=v(0,1)-q_R.
\]
Thus
\begin{equation}
 |q_R-v(0,1)|\leq M\sqrt{1+M_1^2}.
 \label{eq:tr-bounded-vertical-slopes}
\end{equation}
Both the ordinary fitted affine slopes $(\xi_R,q_R)$ and the matrices
\[
 \mathsf S_R=S_1(\xi_R)=\begin{pmatrix}I_m&\xi_R\\0&1\end{pmatrix},
 \qquad \mathsf S_R^{-1}=\begin{pmatrix}I_m&-\xi_R\\0&1\end{pmatrix}
\]
are therefore uniformly bounded for large $R$.

\medskip
\noindent\textbf{Step 3. Undo the normalization for an arbitrary pair of points.}
The bounds just obtained allow the centered Lipschitz estimate to be
transferred back with a bound independent of $R$.
Fix any $z_1,z_2\in\R^N$. For sufficiently large $R$, both
$\mathsf S_R^{-1}z_i/R$ lie in $B_1$. Undoing the frame change gives
\[
 v(x,t)=Rv_R\big(\mathsf S_R^{-1}(x,t)/R\big)+\xi_R\cdot x+q_Rt.
\]
Consequently
\[
 |v(z_1)-v(z_2)|
 \leq\bigl(M\|\mathsf S_R^{-1}\|_{\mathrm{op}}+|(\xi_R,q_R)|\bigr)|z_1-z_2|.
\]
The bracket has a bound independent of $R,z_1,z_2$ once $R$ is large.
This proves the claim.
\end{proof}

\subsection{Divergence structure and rigidity}

The divergence form of the transition equation is related to
the exponential variational principle introduced by Evans
\cite{EvansWeakKAM2003}. In its time-periodic formulation,
S\'anchez Morgado \cite[equations~(1) and~(4)]{SanchezMorgado2018}
considers the integrand $\exp(k(v_t+H_0(D_xv)))$. For the quadratic
Hamiltonian $H_0(\xi)=|\xi|^2/2$, the corresponding Euler--Lagrange
equation is precisely \eqref{eq:tr-equation} with $\tau=1/k$.
Here $t$ is the axial coordinate in the rescaling, and no
periodicity is assumed.

To make use of this observation we need the weak formulation
for a solution known only to be locally Lipschitz. We give the
details because the computation on smooth functions alone would
leave this point open.

\begin{lem}
\label{lem:tr-weak-structure}
Every locally Lipschitz viscosity solution of \eqref{eq:tr-equation}
on an open set $\Omega\subseteq\R^N$ is a weak solution in $\Omega$ of
\begin{equation}
 \operatorname{div}DG_\tau(Dv)=0,
 \qquad
 G_\tau(P)=\tau\exp\biggl(\frac{P_t+|P_x|^2/2}{\tau}\biggr)-\tau-P_t.
 \label{eq:tr-divergence}
\end{equation}
Here the divergence and the gradient $D$ involve all $N$ variables.
On each bounded subset of gradient space the Hessian $D^2G_\tau$ is
uniformly positive definite and bounded.
\end{lem}

\begin{proof}\leavevmode\par
\smallskip
\noindent\textbf{Step 1. Verify the convexity and normalization of the integrand.}
The affine terms in $G_\tau$ normalize its value and derivative at
the origin without changing the Euler--Lagrange equation. With
$H(P)=P_t+|P_x|^2/2$ as in \eqref{eq:tr-fit}, differentiation gives
\begin{equation}
 DG_\tau(P)=e^{H(P)/\tau}(P_x,1)-e_t,
 \qquad
 D^2G_\tau(P)=\frac{e^{H(P)/\tau}}\tau A_\tau(P_x).
 \label{eq:tr-integrand-derivatives}
\end{equation}
In view of \eqref{eq:tr-factor}, the Hessian is positive definite
everywhere and has uniform upper and lower bounds on every compact set.
To identify the zero set it is useful to write
\[
 G_\tau(P)=\frac{|P_x|^2}{2}
 +\tau\left(e^{H(P)/\tau}-1-\frac{H(P)}{\tau}\right).
\]
Both terms are nonnegative. They vanish simultaneously exactly
when $P_x=0$ and $H(P)=0$, that is, when $P=0$. Hence $G_\tau$ is
smooth and convex with $G_\tau(0)=0$ and $\{G_\tau=0\}=\{0\}$.

\medskip
\noindent\textbf{Step 2. Pass from the viscosity equation to the weak equation.}
For a smooth test function $\phi$, \eqref{eq:tr-integrand-derivatives}
gives
\[
 D^2G_\tau(D\phi):D^2\phi
 =\frac{e^{H(D\phi)/\tau}}{\tau}\,F_\tau[\phi].
\]
The multiplier is positive. Thus a viscosity solution of
\eqref{eq:tr-equation} is a viscosity solution of this expanded
Euler--Lagrange equation, and in particular is a feeble viscosity solution
with exceptional set $\{0\}$ in the terminology of \cite{Katzourakis}.
We apply \cite[Theorem~1(b)]{Katzourakis}, using its locally Lipschitz
alternative (1.6). Its convexity, normalization, and zero-set hypotheses
have just been verified. Its integrability condition (1.5) at the origin
holds because $D^2G_\tau$ is bounded near the origin. Moreover,
$v\in W^{1,1}_{\mathrm{loc}}$ by the assumed local Lipschitz regularity.
That theorem therefore gives \eqref{eq:tr-divergence} in the weak sense.
In this application no growth hypothesis at infinity in gradient space
is needed. Explicitly, the conclusion is
\[
 \int_{\Omega}DG_\tau(Dv)\cdot D\psi\,\mathrm d z=0
 \qquad\bigl(\psi\in C_0^\infty(\Omega)\bigr).
\]
This completes the proof.
\end{proof}

\subsection{Proof of Theorem~\ref{thm:transition-liouville}}
We can now complete the rigidity argument. The function $v$ itself
need not be bounded, but each of its normalized finite differences is
bounded by the global Lipschitz constant. These are the functions to
which we apply the linear elliptic Liouville argument.

\medskip
\noindent\textbf{Step 1. Derive a linear equation for each finite difference.}
Lemma~\ref{lem:tr-global-lipschitz} gives a finite constant $M_v$ such
that $v$ is globally $M_v$-Lipschitz, and
Lemma~\ref{lem:tr-weak-structure} gives its weak divergence equation.
Fix $h\in\R^N\setminus\{0\}$ and set
\[
 w_h(z)=\frac{v(z+h)-v(z)}{|h|}.
\]
Then $w_h\in W^{1,\infty}_{\mathrm{loc}}(\R^N)$ and
$|w_h|\leq M_v$ everywhere.
Subtracting the weak equation for $v$ from its translate and using the
fundamental theorem of calculus in gradient space gives
\begin{equation}
 \operatorname{div}(\mathsf A_h(z)Dw_h)=0
 \quad\text{weakly in }\R^N,
 \label{eq:tr-difference-equation}
\end{equation}
where
\[
 \mathsf A_h(z)=\int_0^1D^2G_\tau\bigl((1-s)Dv(z)+sDv(z+h)\bigr)\,\mathrm d s.
\]
Indeed,
\[
 \frac{DG_\tau(Dv(z+h))-DG_\tau(Dv(z))}{|h|}
 =\mathsf A_h(z)Dw_h(z)
\]
almost everywhere, and substitution in the difference of the two weak
identities proves \eqref{eq:tr-difference-equation}.

\medskip
\noindent\textbf{Step 2. Obtain uniform ellipticity and let the outer radius grow.}
The segment joining $Dv(z)$ and $Dv(z+h)$ lies in the fixed closed
ball $\{|P|\leq M_v\}$ for almost every $z$. The ellipticity bounds for
$D^2G_\tau$ on this ball pass to its average $\mathsf A_h$. Thus there are
constants $0<\lambda\leq\Lambda<\infty$,
depending on $\tau,M_v,m$ but not on $z$ or $h$, for which
\[
 \lambda|\zeta|^2\leq\zeta^T\mathsf A_h(z)\zeta\leq\Lambda|\zeta|^2
 \quad\text{for almost every }z\text{ and every }\zeta\in\R^N.
\]
The De Giorgi--Nash oscillation estimate for scalar divergence equations
with bounded measurable uniformly elliptic coefficients \cite[Chapter~8]{GT}
therefore gives constants $C<\infty$ and $\eta\in(0,1)$ such that
\[
 \operatorname*{osc}_{B_r(z_0)}w_h
 \leq C\left(\frac rR\right)^\eta
  \operatorname*{osc}_{B_R(z_0)}w_h
 \leq2CM_v\left(\frac rR\right)^\eta
 \qquad(0<r\leq R/2).
\]
Here every radius $R$ is admissible because the equation is entire.
Letting $R\to\infty$ with $r,z_0$ fixed shows that $w_h$ is constant.
Continuity of $v$ gives the assertion at every point.

\medskip
\noindent\textbf{Step 3. Recover an affine function from the constant increments.}
It follows that $v(z+h)-v(z)=c(h)$ is independent of $z$ for every $h$.
The function $c$ is additive and continuous, so $c(h)=b\cdot h$ for some
$b\in\R^N$. Taking $z=0$ gives $v(z)=v(0)+b\cdot z$.\qed

\begin{rem}
\label{rem:tr-no-uniform-tau-required}
The constants in the proof may deteriorate as $\tau\downarrow0$.
This causes no difficulty. For finite limiting diffusion, we first
pass to the limit in the equation in Section~\ref{sec:scale-selection}.
When the limit $\tau$ is positive, it remains fixed throughout
the proof of
Theorem~\ref{thm:transition-liouville}. At $\tau=0$ we will apply
Theorem~\ref{thm:zero-liouville} directly.
\end{rem}

\section{The lifted equation and the elliptic stopping estimate}
\label{sec:small-flatness}

Suppose that an affine approximation of the lift $U(y,b)=V(y)+b$
fails at a radius $r$. Can we rule out this failure by finding a good
approximation at a larger radius $H$? The answer depends both on
the accuracy of the larger fit and on the length of its slope.
The latter determines how much diffusion is present in directions
perpendicular to the fitted axis. In this section we show that, if the
error is sufficiently small relative to this diffusion, one can bound
the second derivatives of $U$ on an ellipsoid inside the fitting
cylinder. In Section~\ref{sec:scale-selection} we will use this
estimate when $\sigma_i/\lambda_i\to\infty$. The bounds in the
axial and transverse directions will have different sizes, and this
distinction is essential when we return to the original radius.

\subsection{The equation satisfied by the linear lift}

We use the linear lift of \cite[Lemma~2.1]{InfinityInput}. In our
setting the identity $|DU|^2=1+|DV|^2$ has two consequences.
It gives us a nonvanishing gradient, even above a critical point of
$V$, and it allows us to express the coefficient of $\Delta V$ in
\eqref{eq:p-expanded-intro} entirely in terms of $DU$. Thus we
consider the operator
\[
 \mathcal G_\varepsilon(q,M)
 =q^TMq+\varepsilon(|q|^2-1)_+\tr M,\qquad 0<\varepsilon\leq1.
\]
At a point of contact with the lift, the gradient $q$ of a test
function satisfies $q_b=1$. The positive part leaves the coefficient
unchanged there and ensures that the operator is degenerate elliptic
on the whole space of test gradients and Hessians. We shall use this
last property after rotating coordinates and subtracting an affine
function.

\begin{lem}
\label{lem:exact-lift}
Let $3\le p<\infty$, let $V$ be $p$-harmonic in an open set
$\mathcal O\subset\R^n$, and set
\[
 \varepsilon=1/{(p-2)},
 \qquad U(y,b)=V(y)+b.
\]
Then $U$ is a viscosity solution in $\mathcal O\times\R$ of
\begin{equation}
 \Delta_\infty U+
 \varepsilon(|DU|^2-1)_+\Delta U=0.
 \label{eq:exact-lifted-equation}
\end{equation}
\end{lem}

\begin{proof}
By classical interior regularity, $V\in C^1_{\mathrm{loc}}(\mathcal O)$.
On the open set where $DV\ne0$, the function $V$ is smooth and satisfies
\begin{equation}
 D^2V[DV,DV]+\varepsilon|DV|^2\Delta V=0.
 \label{eq:polynomial-p-equation}
\end{equation}
Since $DU=(DV,1)$, $\Delta U=\Delta V$ and
$\Delta_\infty U=\Delta_\infty V$, we obtain
\eqref{eq:exact-lifted-equation} classically there. Suppose now that $DV(y_0)=0$ and that $\phi$ touches $U$ at
$(y_0,b_0)$ from above or below. At this point $D\phi=(0,1)$,
so that
\[
 \mathcal G_\varepsilon(D\phi,D^2\phi)=\phi_{bb}.
\]
Along the line $y=y_0$ the function $U$ is affine in $b$.
Consequently $\phi_{bb}\ge0$ for an upper test and
$\phi_{bb}\le0$ for a lower test. This proves both viscosity
inequalities at the remaining points.
\end{proof}

\subsection{An elliptic estimate when diffusion dominates flatness}

Let $\ell(z+h)=U(z)+P\cdot h$ be an affine fit centered at $z$,
with $c=|P|>1$ and $\nu=N_P=P/c$. To determine
the spatial scales associated with this fit, we linearize the
lifted equation \eqref{eq:exact-lifted-equation} about $\ell$. Write
\[
 \mathcal G_\varepsilon[U]
 =D^2U[DU,DU]+\varepsilon(|DU|^2-1)_+\Delta U
\]
and consider a smooth perturbation $\ell+\delta w$. Since
$D\ell=P$ and $D^2\ell=0$, differentiating the coefficients
contributes no first-order term. The linearized operator is
therefore
\[
 L_Pw
 =\left.\frac{\mathrm d}{\mathrm d\delta}\mathcal G_\varepsilon[\ell+\delta w]
 \right|_{\delta=0}
 =D^2w[P,P]+\varepsilon(c^2-1)\Delta w.
\]
Decompose $h=s\nu+y$, where $s\in\R$ is the axial coordinate
and $y\in\nu^\perp$ is the transverse variable. Then
$D^2w[P,P]=c^2\partial_{ss}w$ and
$\Delta w=\partial_{ss}w+\Delta_yw$. Dividing by $c^2$ gives
\[
 c^{-2}L_Pw
 =(1+\sigma)\partial_{ss}w+\sigma\Delta_yw,
 \qquad
 \sigma=\varepsilon(1-c^{-2}).
\]
When $\sigma$ is small, the axial coefficient is close to one,
whereas the transverse coefficient is only $\sigma$. We therefore
leave $s$ unchanged and set $Y=y/\sqrt{\sigma}$, $S=s$. In the
coordinates $(S,Y)$, the normalized operator becomes
\[
 (1+\sigma)\partial_{SS}+\Delta_Y.
\]
Since $p\ge3$ and $c>1$, we have $0<\sigma<1$, so the ellipticity
ratio of this operator is at most two. A ball of radius $H$ in
the rescaled coordinates corresponds in the original coordinates
to the ellipsoid
\[
 s^2+{|y|^2}/{\sigma}<H^2,
\]
with axial radius $H$ and transverse radius $\sqrt{\sigma}\,H$. The transverse radius of the cylinder on which we know the fit
is $H\sqrt\mu$. If $\mu<\sigma$, the ellipsoid just described is
too wide. In the notation of Definition~\ref{cylfit}, the
cylinder is given by $|h_\parallel|\le H$ and
$|h_\perp|\le H\sqrt\mu$. On it we control the affine error
by $\mu H$.

To apply the preceding change of variables, we choose the axial
radius $R$ so that the corresponding ellipsoid fits inside the
cylinder. Its transverse radius is $R\sqrt{\sigma}$, so matching
this radius to that of the cylinder gives
\[
 R\sqrt{\sigma}=H\sqrt{\mu},
 \qquad
 R=H\sqrt{\mu/\sigma}.
\]
If $\mu\le\kappa\sigma$ with $\kappa<1$, then $R<H$,
so the ellipsoid also fits in the axial direction.
More precisely, the ellipsoid
\[
 \left\{z+y+s\nu\mid
 \frac{|y|^2}{\sigma R^2}+\frac{s^2}{R^2}<1,
 \quad y\in\nu^\perp\right\}
\]
is contained in the cylinder on which we control the
affine error. To transform this ellipsoid into the unit
ball, we introduce the dimensionless variables
\[
 x=\frac{y}{R\sqrt{\sigma}},
 \qquad t=\frac{s}{R}.
\]
Thus $|x|^2+t^2<1$. Subtracting the affine approximation
with slope $P=c\nu$ and normalizing the resulting error,
we define
\[
 w(x,t)=
 \frac{U(z+R\sqrt{\sigma}\,x+Rt\nu)-U(z)-cRt}
      {c\sigma R}.
\]
Since the affine error is bounded by $\mu H$ throughout
the original cylinder, we obtain
\[
 \|w\|_{\mathrm L^\infty(B_1)}
 \le\frac{\mu H}{c\sigma R}
 =\frac1c\sqrt{\frac{\mu}{\sigma}}
 \le\sqrt{\kappa}.
\]

The two rescalings serve different purposes. The change
of independent variables balances the axial and transverse
coefficients of the linearized operator, while the
normalization of the affine error allows us to control
the amplitude of $w$ in terms of the ratio $\mu/\sigma$.
As we show in the proof below, the equation satisfied by
$w$ is uniformly elliptic for gradients sufficiently
close to zero, with structural constants independent of
$\sigma$. Choosing $\kappa$ sufficiently small therefore
allows us to apply Savin's small-perturbation theorem
\cite{Savin}. Returning to the original coordinates, the ball $B_{1/4}$
corresponds to the concentric ellipsoid with transverse
radius $R\sqrt{\sigma}/4=H\sqrt{\mu}/4$ and axial radius
$R/4$. It is on this ellipsoid that we obtain the
derivative estimates stated in Proposition \ref{prop:uniform-stopping} below.
The constants remain bounded as $c\downarrow1$, provided
that $\mu\le\kappa\sigma$.

At this point it may be helpful to consult
Figure~\ref{fig:stopping-scales} in Section~\ref{sec:scale-selection}.
The left panel illustrates the position of this ellipsoid
inside the cylinder on which the affine approximation is
given. The right panel illustrates how we intend to use the
estimate. In returning to the original radius $r$, we will
need to show that a smaller cylinder, now oriented in the
direction of $DU(z)$, lies entirely inside the ellipsoid.
Since the directions of $P$ and $DU(z)$ may differ, this
will require control of both the dimensions and the relative
orientation of the two cylinders.

In the following proposition and its proof, $m$ denotes
the full ambient dimension. We will apply the proposition
with $m=N=n+1$.

\begin{prop}
\label{prop:uniform-stopping}
For every $m\ge2$ there are constants $\kappa\in(0,1)$ and
$C<\infty$, depending only on $m$, with the following property.
Fix a center $z\in\R^m$, an axial radius $H>0$, and a unit
vector $\nu\in\R^m$. Let $0<\varepsilon\le1$ and $1<c\le3$,
and set $P=c\nu$, so that $\nu=N_P$. Define the effective diffusion by
\begin{equation}\label{eq:effective-diffusion}
 \sigma=\varepsilon(1-c^{-2}).
\end{equation}
Choose a flatness parameter $0<\mu\le\kappa\sigma$. Suppose
that $U$ is a viscosity solution of
\eqref{eq:exact-lifted-equation} in an open neighborhood of
$Z_\mu(z,H;P)$ and that
\begin{equation}\label{eq:stopping-fit}
 \sup_{z+h\in Z_\mu(z,H;P)}
 \bigl|U(z+h)-U(z)-P\cdot h\bigr|
 \le \mu H.
\end{equation}
Then $U$ is smooth in the ellipsoid
\begin{equation}
 \mathcal E=
 \left\{z+h:
 \frac{|h_\perp|^2}{\mu H^2}
 +\frac{\sigma|h_\parallel|^2}{\mu H^2}<\frac1{16}\right\}.
 \label{eq:stopping-ellipsoid}
\end{equation}
Writing $D_\perp U=(I-\nu\otimes\nu)DU$ for the component of
the gradient orthogonal to $\nu$, we have throughout $\mathcal E$
\begin{equation}
 |D_\perp U|\leq C\sqrt\mu,
 \qquad |\partial_\nu U-c|\leq C\sqrt{\sigma\mu},
 \label{eq:stopping-gradient}
\end{equation}
and
\begin{equation}
 |D^2_{\perp\perp}U|\leq\frac CH,
 \qquad |D_\perp\partial_\nu U|\leq\frac{C\sqrt\sigma}{H},
 \qquad |\partial_{\nu\nu}U|\leq\frac{C\sigma}{H}.
 \label{eq:stopping-hessian}
\end{equation}
Here the first Hessian norm is the operator norm on $\nu^\perp$.
In particular, for every $Z\in\mathcal E$ and $h\in\R^m$,
\begin{equation}
 |D^2U(Z)[h,h]|
 \leq\frac CH
  \bigl(|h_\perp|+\sqrt\sigma|h_\parallel|\bigr)^2.
 \label{eq:stopping-quadratic-form}
\end{equation}
\end{prop}

\smallskip
\begin{rem}
It is instructive to consider the dependence of the derivative
estimates in Proposition~\ref{prop:uniform-stopping} on the
axial radius $H$. While the gradient estimates are independent
of $H$, the bounds for the second derivatives improve as $H$
increases, provided that the hypotheses of the proposition
continue to hold. The intuition behind this observation comes from classical
interior estimates for harmonic functions. Suppose that $u$
is harmonic in $B_H$ and that, for some affine function $\ell$,
\[
 \sup_{B_H}|u-\ell|\le\mu H.
\]
Since $u-\ell$ is harmonic, classical interior estimates give
\[
 |D^2u(0)|
 =|D^2(u-\ell)(0)|
 \le\frac{C}{H^2}\sup_{B_H}|u-\ell|
 \le\frac{C\mu}{H}.
\]
Thus, although the permitted affine error grows linearly
with $H$, the estimate for the second derivatives improves
by a factor of $1/H$. The same principle underlies the estimates in
Proposition~\ref{prop:uniform-stopping}, with the additional
feature that the geometry is anisotropic. Indeed, the
characteristic transverse and axial lengths of the ellipsoid
are
\[
 L_\perp=H\sqrt\mu,
 \qquad
 L_\parallel=H\sqrt{\mu/\sigma}.
\]
Once an interior Hessian estimate proportional to the
amplitude of the rescaled affine error has been established,
each differentiation in the original coordinates introduces
the reciprocal of the corresponding characteristic length.
Dividing the bound $\mu H$ for the affine error by the
appropriate products of these lengths gives
\[
 \frac{\mu H}{L_\perp^2}=\frac1H,
 \qquad
 \frac{\mu H}{L_\perp L_\parallel}
 =\frac{\sqrt\sigma}{H},
 \qquad
 \frac{\mu H}{L_\parallel^2}=\frac{\sigma}{H}.
\]
These are precisely the orders of magnitude appearing in
\eqref{eq:stopping-hessian}. Notice that the dependence on
$\mu$ cancels, reflecting the fact that $\mu$ controls both
the permitted affine error and the dimensions of the
ellipsoid on which the estimates are obtained. The gain of a factor $1/H$ plays a central role in
Section~\ref{sec:scale-selection}, where we obtain estimates
for the second derivatives at a larger radius in order to
improve an affine approximation at a smaller radius.
\end{rem}

\begin{proof}[Proof of Proposition~\ref{prop:uniform-stopping}]  Before starting the proof we emphasize that $\mathcal E$ is compactly contained in the
interior of $Z_\mu(z,H;P)$. Indeed, its transverse and
axial semiaxes are, respectively,
\[
 \frac{\sqrt\mu H}{4}
 \qquad\text{and}\qquad
 \frac H4\sqrt{\frac\mu\sigma}
 \le\frac{\sqrt\kappa H}{4}<\frac H4.
\]
We divide the proof into steps.

\smallskip
\noindent\textbf{Step 1. Choose coordinates adapted to the diffusion.}
We normalize the ellipsoid to a fixed ball and the affine part to
a fixed axial slope. The remaining function will have amplitude
controlled by $\sqrt{\mu/\sigma}$.
Translate, rotate, and subtract $U(z)$ so that $z=0$, $\nu=e_m$, and
$U(0)=0$. Write the transverse variable as $x\in\R^{m-1}$ and the axial
variable as $t$. Put
\[
 R=H\sqrt{\frac\mu\sigma},
 \qquad
 U(R\sqrt\sigma\,x,Rt)=cRt+c\sigma Rw(x,t).
\]
The image of $B_1^m$ is contained in $Z_\mu(0,H;ce_m)$, since
$R\sqrt\sigma=H\sqrt\mu$ and $R\leq H$. The fit gives
\begin{equation}
 \|w\|_{\mathrm L^\infty(B_1)}
 \leq\eta,
 \qquad
 \eta=\frac1c\sqrt{\frac\mu\sigma}\leq\sqrt\kappa.
 \label{eq:stopping-small-amplitude}
\end{equation}

\medskip
\noindent\textbf{Step 2. Compute the normalized equation exactly.}
The normalization must retain the dependence on both
$\varepsilon$ and $\sigma$, since either can tend to zero.
For later use, the derivative transformations are
\begin{equation}
 DU=c\bigl(\sqrt\sigma D_xw,1+\sigma w_t\bigr),
 \qquad
 D^2U=\frac cR
 \begin{pmatrix}
 D^2_{xx}w&\sqrt\sigma D_{xt}w\\
 \sqrt\sigma D_{tx}w&\sigma w_{tt}
 \end{pmatrix}.
 \label{eq:stopping-derivative-transform}
\end{equation}
These identities also compute the transformed viscosity equation by
applying the affine change of variables to test functions. Let
\[
 A_\sigma(Dw)
 =(1+\sigma w_t)^2+\sigma|D_xw|^2.
\]
After division by the positive factor $c^3\sigma/R$, the equation for
$w$ becomes
\[
 D^2w[(D_xw,1+\sigma w_t)]
 +\frac\varepsilon\sigma
  (A_\sigma(Dw)-c^{-2})_+
  (\Delta_xw+\sigma w_{tt})=0.
\]
Since $\sigma=\varepsilon(1-c^{-2})$, this is exactly
\begin{equation}
 D^2w[(D_xw,1+\sigma w_t)]
 +\bigl(1+\varepsilon[2w_t+|D_xw|^2+\sigma w_t^2]\bigr)_+
  (\Delta_xw+\sigma w_{tt})=0.
 \label{eq:stopping-normalized-equation}
\end{equation}
No approximation has been used here. In particular, the coefficient
of the transverse Laplacian is now close to one when $Dw$ is small,
even if the original diffusion $\sigma$ is arbitrarily small.

\medskip
\noindent\textbf{Step 3. Verify uniform ellipticity near the zero gradient.}
We verify the uniform hypotheses of the small-perturbation theorem in
\cite[Theorem~1.3]{Savin}. For $q=(q',q_m)$ define
\[
 Q_\sigma(q)=(q',1+\sigma q_m),
 \qquad
 h_{\varepsilon,\sigma}(q)
 =\bigl(1+\varepsilon[2q_m+|q'|^2+\sigma q_m^2]\bigr)_+,
\]
and
\[
 \mathcal A_{\varepsilon,\sigma}(q)
 =Q_\sigma(q)\otimes Q_\sigma(q)
 +h_{\varepsilon,\sigma}(q)\operatorname{diag}(I_{m-1},\sigma).
\]
The operator
\[
 \mathcal G_{\varepsilon,\sigma}(q,M)
 =\mathcal A_{\varepsilon,\sigma}(q):M
\]
is continuous on the whole jet space, vanishes at $(q,M)=(0,0)$, and is
degenerate elliptic everywhere. The latter assertion follows because
both summands in $\mathcal A_{\varepsilon,\sigma}$ are positive
semidefinite.

For $|q|\leq1/8$ and $0<\sigma\leq\varepsilon\leq1$, the argument
of the positive part in the definition of $h_{\varepsilon,\sigma}(q)$
is at least $3/4$. Thus we may omit the positive-part operation
in this neighborhood. If $\zeta=(\zeta',\zeta_m)$, then
\[
 \begin{split}
 \zeta^T\mathcal A_{\varepsilon,\sigma}(q)\zeta
 &=\bigl(q'\cdot\zeta'+(1+\sigma q_m)\zeta_m\bigr)^2
 +h_{\varepsilon,\sigma}(q)
  (|\zeta'|^2+\sigma\zeta_m^2)\\
 &\geq
 \bigl(h_{\varepsilon,\sigma}(q)-|q'|^2\bigr)|\zeta'|^2
 +\frac12(1+\sigma q_m)^2\zeta_m^2.
 \end{split}
\]
The last two coefficients are bounded below by
$3/4-1/64$ and $(1-1/8)^2/2=49/128$, respectively. For the upper
bound, both $|Q_\sigma(q)|^2$ and $h_{\varepsilon,\sigma}(q)$
are at most $1+2|q|+|q|^2$. We conclude that
\begin{equation}
 \frac38 I_m\leq\mathcal A_{\varepsilon,\sigma}(q)\leq3I_m
 \qquad (|q|\leq1/8).
 \label{eq:stopping-uniform-ellipticity}
\end{equation}
Thus, for a positive semidefinite matrix $D$ and $|q|\le1/8$,
\[
 \frac38\|D\|_{\mathrm{op}}
 \le \mathcal G_{\varepsilon,\sigma}(q,M+D)
  -\mathcal G_{\varepsilon,\sigma}(q,M)
 \le 3m\|D\|_{\mathrm{op}} .
\]
On the neighborhood $|q|,\|M\|_{\mathrm{op}}\le1/8$ of the zero jet
the operator is a polynomial with bounded coefficients. In particular
its $C^2$ norm there is bounded in terms of $m$ alone. This verifies
hypotheses H1, H2 and H4 of \cite[pp.~558--560]{Savin} with common
constants.

\medskip
\noindent\textbf{Step 4. Obtain derivative bounds proportional
to the amplitude.}
The dependence of the derivative estimates on the amplitude
of $w$ is important when we return to the original variables.
Indeed, in view of \eqref{eq:stopping-derivative-transform},
the transverse second derivatives of $w$ will be multiplied
by $c/R$, which can be much larger than $1/H$. On the other
hand, recalling the definitions of $R$ and $\eta$, we have
\[
 R=H\sqrt{\frac{\mu}{\sigma}},
 \qquad
 \eta=\frac1c\sqrt{\frac{\mu}{\sigma}},
 \qquad
 \frac{c\eta}{R}=\frac1H.
\]
Thus, to obtain the desired estimate for the transverse
second derivatives of $U$, we need an estimate for the
second derivatives of $w$ which is proportional to $\eta$.

To this end, we introduce an additional parameter
$\rho\in[0,1]$ and consider the family of operators
\[
 \mathcal G^\rho_{\varepsilon,\sigma}(q,M)
 =\mathcal A_{\varepsilon,\sigma}(\rho q):M.
\]
The reason for introducing $\rho$ is that normalizing the
amplitude of a solution of the original rescaled equation
leads to an equation belonging to this family. Since
$|\rho q|\le |q|$, all the structural bounds established
in Step~3 hold uniformly for the enlarged family. We use the
following uniform version of the conclusion of
\cite[Theorem~1.3]{Savin}. We prove the claim in
Subsection~\ref{subsec:uniform-stopping-claim}.

\medskip
\noindent\textit{Claim.}
There exist constants $\eta_*>0$ and $\beta\in(0,1)$,
depending only on $m$, such that, for every
$0<\sigma\le\varepsilon\le1$ and $0\le\rho\le1$,
any viscosity solution $W$ of
\[
 \mathcal G^\rho_{\varepsilon,\sigma}[W]=0
 \qquad\text{in }B_1
\]
satisfies
\[
 \|W\|_{\mathrm L^\infty(B_1)}\le\eta_*
 \quad\Longrightarrow\quad
 \|W\|_{C^{2,\beta}(B_{1/2})}\le1/8.
\]
\smallskip

The essential point of the claim is that
both the smallness threshold $\eta_*$ and the exponent
$\beta$ can be chosen independently of $\varepsilon$,
$\sigma$ and $\rho$. We now use the uniformity with respect to $\rho$ to
obtain the desired dependence on the amplitude $\eta$.
Choose $\kappa\in(0,1)$ sufficiently small that
$\sqrt\kappa\le\eta_*$ and put
\[
 \rho={\eta}/{\eta_*},
 \qquad
 W={w}/{\rho}.
\]
By \eqref{eq:stopping-small-amplitude}, we have
$0<\rho\le1$ and
\[
 \|W\|_{\mathrm L^\infty(B_1)}
 \le\frac{\eta}{\rho}=\eta_*.
\]
Furthermore, the linearity of the operator in the
Hessian variable gives
\[
 \mathcal G_{\varepsilon,\sigma}(\rho q,\rho M)
 =\rho\,\mathcal A_{\varepsilon,\sigma}(\rho q):M
 =\rho\,\mathcal G^\rho_{\varepsilon,\sigma}(q,M).
\]
Since $w=\rho W$, multiplying a test function for $W$
by $\rho$ gives a test function for $w$. It follows that
$W$ is a viscosity solution of
\[
 \mathcal G^\rho_{\varepsilon,\sigma}[W]=0
 \qquad\text{in }B_1.
\]
The claim therefore applies to $W$. Returning to $w$,
we obtain
\begin{equation}
 \|w\|_{C^{2,\beta}(B_{1/2})}
 =\rho\|W\|_{C^{2,\beta}(B_{1/2})}
 \le\frac{\rho}{8}
 =\frac{\eta}{8\eta_*}.
 \label{eq:stopping-proportional-schauder}
\end{equation}
This is the desired estimate proportional to the
amplitude $\eta$. In particular, since $\rho\le1$,
we also have $|Dw|\le1/8$ throughout $B_{1/2}$.

\medskip
\noindent\textbf{Step 5. Return to the original variables.}
We now return to the original variables and derive the
estimates stated in the proposition. Recall that
\[
 R=H\sqrt{{\mu}/{\sigma}},
 \qquad
 \eta=\frac1c\sqrt{{\mu}/{\sigma}}.
\]
Since $R\sqrt\sigma=H\sqrt\mu$, the map
$(x,t)\mapsto(R\sqrt\sigma\,x,Rt)$ takes $B_{1/4}$
onto the ellipsoid \eqref{eq:stopping-ellipsoid}. Combining \eqref{eq:stopping-derivative-transform} with
\eqref{eq:stopping-proportional-schauder}, we obtain
throughout this ellipsoid
\[
 |D_\perp U|
 \le Cc\sqrt\sigma\,\eta=C\sqrt\mu,
 \qquad
 |\partial_\nu U-c|
 \le Cc\sigma\eta=C\sqrt{\sigma\mu}.
\]
Similarly, for the second derivatives we obtain
\[
 \begin{aligned}
 |D^2_{\perp\perp}U|
 &\le C\frac{c\eta}{R}
 =\frac CH,\quad
 |D_\perp\partial_\nu U|
 \le C\frac{c\sqrt\sigma\,\eta}{R}
 =\frac{C\sqrt\sigma}{H},\quad
 |\partial_{\nu\nu}U|
 \le C\frac{c\sigma\eta}{R}
 =\frac{C\sigma}{H},
 \end{aligned}
\]
where we have used the identity ${c\eta}/{R}=1/H$. This is precisely where the dependence on the amplitude
$\eta$ established in Step~4 becomes essential. Without
this factor, the bound for the transverse second derivatives,
for example, would be of order $c/R$ rather than $1/H$. This proves \eqref{eq:stopping-gradient} and
\eqref{eq:stopping-hessian}. Writing
$h=h_\perp+h_\parallel\nu$ and expanding the quadratic
form, we further obtain
\[
 \begin{aligned}
 |D^2U(Z)[h,h]|
 &\le\frac CH\bigl(
 |h_\perp|^2
 +2\sqrt\sigma|h_\perp||h_\parallel|
 +\sigma|h_\parallel|^2\bigr)=\frac CH
 \bigl(|h_\perp|+\sqrt\sigma|h_\parallel|\bigr)^2
 \end{aligned}
\]
for every $Z\in\mathcal E$ and $h\in\R^m$.
This proves \eqref{eq:stopping-quadratic-form}.

It remains to establish smoothness. By Step~4,
$|Dw|\le1/8$ throughout $B_{1/2}$. Consequently,
\[
 1+\varepsilon
 \bigl(2w_t+|D_xw|^2+\sigma w_t^2\bigr)
 \ge1-2\varepsilon|w_t|
 \ge\frac34.
\]
Thus the expression inside the positive part in
\eqref{eq:stopping-normalized-equation} is strictly
positive throughout $B_{1/2}$, so the positive-part
operation can be omitted. In particular, the matrix
$\mathcal A_{\varepsilon,\sigma}(q)$ is smooth in
a neighborhood of the range of $Dw$. Moreover, by \eqref{eq:stopping-uniform-ellipticity},
the equation
\[
 \mathcal A_{\varepsilon,\sigma}(Dw):D^2w=0
 \qquad\text{in }B_{1/2}
\]
is uniformly elliptic. Since
$w\in C^{2,\beta}(B_{1/2})$, its coefficients belong
to $C^{1,\beta}_{\mathrm{loc}}(B_{1/2})$.
Interior Schauder estimates
\cite[Theorem~6.17]{GT} therefore give
$w\in C^{3,\beta}_{\mathrm{loc}}(B_{1/2})$.
Repeating the argument yields
$w\in C^\infty(B_{1/2})$ and hence
$U\in C^\infty(\mathcal E)$.
\end{proof}

\begin{rem}
We call Proposition~\ref{prop:uniform-stopping} an \emph{elliptic
stopping estimate}. As soon as a fit satisfies its hypotheses, we
can control the Taylor remainder of the solution itself. To see the
importance of the region in \eqref{eq:stopping-ellipsoid}, note
that the axial semiaxis $H\sqrt{\mu/\sigma}/4$ is
$1/\sqrt\sigma$ times the transverse semiaxis $H\sqrt\mu/4$.
When $\sigma$ is small, a cylinder can extend well beyond the
inscribed Euclidean ball and still lie in the ellipsoid. This is
why we retain the full ellipsoid together with the factor $\sigma$
in the axial second derivative estimate.
\end{rem}

\subsection{Uniform estimate used in Step~4 of Proposition~\ref{prop:uniform-stopping}}
\label{subsec:uniform-stopping-claim}
We prove the claim made in Step~4, keeping track of why both
the smallness threshold and the regularity estimate can be
chosen independently of $\varepsilon$, $\sigma$ and $\rho$.
We fix $\theta=1/2$ in \cite[Proposition~4.1]{Savin}.
By Step~3 in the proof of Proposition~\ref{prop:uniform-stopping}, the radius $\delta$ of the neighborhood of
the zero jet, the ellipticity constants and the $C^2$
bound for the operator in this neighborhood are common
to the entire family. Consequently, the contraction
factor $a\in(0,1)$ and the upper bound on the initial
radius in \cite[Proposition~4.1]{Savin} can be chosen
to depend only on $m$.

Let $0<r<1/4$ be smaller than this upper bound, to be
further restricted below, and suppose that
\[
 \|W\|_{\mathrm L^\infty(B_1)}\le r^{2+\theta}.
\]
Fix $z\in B_{1/2}$. Since $\mathcal G^\rho_{\varepsilon,\sigma}$
does not depend on the spatial variable, we may translate $z$
to the origin when applying \cite[Proposition~4.1]{Savin}.
We introduce the sequence of radii
\[
 r_k=a^kr,\qquad k=0,1,2,\ldots.
\]
We construct a sequence of quadratic polynomials $P_k$
such that
\[
 \|W-P_k\|_{\mathrm L^\infty(B_{r_k}(z))}
 \le r_k^{2+\theta},
 \qquad
 \mathcal G^\rho_{\varepsilon,\sigma}
 (DP_k(z),D^2P_k(z))=0.
\]
Since the operator vanishes at the zero jet, the
assumption on the amplitude of $W$ allows us to start
the iteration with $P_0=0$. Given $P_k$, provided that
its value, gradient and Hessian at $z$ remain sufficiently
small, \cite[Proposition~4.1]{Savin} yields a quadratic
polynomial $P_{k+1}$ satisfying the same two conditions
at radius $r_{k+1}$.

To verify that the iteration can be continued indefinitely,
we compare two successive polynomials on $B_{r_{k+1}}(z)$.
By the approximation properties of $P_k$ and $P_{k+1}$,
\[
 \|P_{k+1}-P_k\|_{\mathrm L^\infty(B_{r_{k+1}}(z))}
 \le r_k^{2+\theta}+r_{k+1}^{2+\theta}
 \le 2r_k^{2+\theta}.
\]
Rescaling to the unit ball and using the equivalence of
norms on the finite-dimensional space of polynomials
of degree at most two, we obtain
\[
 |D^j(P_{k+1}-P_k)(z)|
 \le Cr_k^{2+\theta-j},
 \qquad j=0,1,2.
\]
Since $r_k=a^kr$ and $P_0=0$, summation gives
\[
 |D^jP_k(z)|
 \le C\sum_{\ell=0}^{k-1}r_\ell^{2+\theta-j}
 \le Cr^{2+\theta-j},
 \qquad j=0,1,2.
\]
Choosing $r$ sufficiently small, depending only on $m$,
we therefore ensure that the value, gradient and Hessian
of every $P_k$ at $z$ have norms at most $\delta/2$.
This justifies the repeated application of
\cite[Proposition~4.1]{Savin}.

The same summability estimates show that the coefficients
of $P_k$ converge to those of a quadratic polynomial,
which we denote by $P_z$. Moreover, summing from level
$k$ onwards gives
\[
 |D^j(P_z-P_k)(z)|
 \le Cr_k^{2+\theta-j},
 \qquad j=0,1,2.
\]
Combining these estimates with the approximation property
of $P_k$, and choosing $k$ so that $r_{k+1}<s\le r_k$,
we conclude that
\[
 \|W-P_z\|_{\mathrm L^\infty(B_s(z))}
 \le Cs^{2+\theta}
 \qquad (0<s\le r).
\]
In particular, $W(z)=P_z(z)$ and $DW(z)=DP_z(z)$. It remains to compare the limiting polynomials at
different centers. Let $z,z'\in B_{1/2}$ and suppose
first that $0<d=|z-z'|\le r/2$. Since
$B_d(z')\subset B_{2d}(z)$, the preceding approximation
estimates give
\[
 \|P_z-P_{z'}\|_{\mathrm L^\infty(B_d(z'))}
 \le Cd^{2+\theta}.
\]
Rescaling once more, we obtain
\[
 |DP_{z'}(z')-DP_z(z')|\le Cd^{1+\theta},
 \qquad
 \|D^2P_{z'}-D^2P_z\|_{\mathrm{op}}\le Cd^\theta.
\]
As $P_z$ is quadratic, the first inequality can be
written as
\[
 |DW(z')-DW(z)-D^2P_z(z'-z)|
 \le C|z'-z|^{1+\theta}.
\]
Hence $DW$ is differentiable at $z$ and
$D^2W(z)=D^2P_z$. The second inequality therefore gives
\[
 \|D^2W(z')-D^2W(z)\|_{\mathrm{op}}
 \le C|z'-z|^\theta
 \qquad (|z'-z|\le r/2).
\]
For $|z'-z|>r/2$, we instead use the uniform bound
\[
 \|D^2W\|_{\mathrm L^\infty(B_{1/2})}
 \le Cr^\theta
\]
obtained above.

Taking $\beta=\theta/2$ and combining the estimates
for the two ranges of distances, we obtain
\[
 [D^2W]_{C^{0,\beta}(B_{1/2})}
 \le Cr^{\theta-\beta}.
\]
Together with the bounds for $W$ and its first and
second derivatives, this yields
\[
 \|W\|_{C^{2,\beta}(B_{1/2})}
 \le Cr^{\theta-\beta}.
\]
We finally fix $r$ sufficiently small that the right-hand
side is at most $1/8$ and set $\eta_*=r^{2+\theta}$.
All choices depend only on $m$. This proves the claim.\qed

\section{Uniform power decay of cylinder flatness}\label{sec:scale-selection}

At any fixed exponent the tangent plane to a $p$-harmonic function
gives a good approximation at sufficiently small scales. The question
here is how small a scale we must take if the exponent is allowed to
vary. We shall measure the error of approximation by a single modulus
$\omega(s)$ for the whole family $\mathcal U$. We first prove that
$\omega(s)\to0$ as $s\downarrow0$, and then, in
Proposition~\ref{prop:power-decay}, that $\omega(s)\le Bs^\gamma$ for
some $\gamma>0$ and all sufficiently small $s$.

There is an important difference between the two assertions. For the
first, if the error stays bounded away from zero, the obstruction to
affine approximation is visible under an ordinary change of scale.
For the second, the error tends to zero and we must magnify it to see
what prevents a better approximation. It is in this second rescaling
that the relative sizes of the diffusion and the error become decisive.

\subsection{The family modulus and qualitative flatness}

Recall from Definition~\ref{def:normalized-family} that
$U(y,b)=V(y)+b$, where $V$ is $p$-harmonic in $B_2^n$ for some
$p\ge p_0=3$, $V(0)=0$ and $|DV|\le1$ in $B_1^n$. We use the notation
\[
 N=n+1,\qquad G=B_{3/4}^{N},\qquad D(z)=\dist(z,\partial G).
\]
In particular, $U_b=1$ and $U$ is $\sqrt2$-Lipschitz in $B_1^N$.

Given $U\in\mathcal U$ and $z\in G$, we consider the cylinder fits
of Definition~\ref{cylfit} at radii $0<r\le D(z)/8$.
The ratio $r/D(z)$ measures the size of the cylinder relative to
the room available for enlarging it. Indeed, for $0<\lambda<1$
and any nonzero slope $P$, the closed cylinder
$Z_\lambda(z,r;P)$ lies in $B_{2r}(z)\subset G$. Recall that
$\lambda$ is good at $(z,r)$ if there is such a $P$ with
\begin{equation}\label{eq:good-cylinder}
 |U(Z)-U(z)-P\cdot(Z-z)|\le\lambda r
 \qquad\text{for every }Z\in Z_\lambda(z,r;P).
\end{equation}
Otherwise $\lambda$ is bad. Increasing $\lambda$ allows a larger
error, but also enlarges the cylinder on which we must control that
error. To avoid any assumption on the ordering of the good parameters,
we put
\begin{equation}\label{eq:bad-parameter-supremum}
 \beta_U(z,r)=\sup\bigl(\{0\}\cup
 \{\lambda\in(0,1):\lambda\text{ is bad for }U\text{ at }(z,r)\}\bigr).
\end{equation}
Then every parameter satisfying $\beta_U(z,r)<\lambda<1$ is good.
We now take the supremum over all solutions, centers and radii
under consideration, and define
\begin{equation}\label{eq:family-modulus}
 \omega(s)=\sup\bigl\{\beta_U(z,r): U\in\mathcal U,\ z\in G,
                  \ 0<r\le sD(z)\bigr\},
 \qquad 0<s\le 1/8.
\end{equation}
The sets over which we take the supremum increase with $s$, so $\omega$ is
nondecreasing and $0\le \omega\le1$. In particular, if $\omega(s)<\lambda<1$,
every member of the family admits a fit with parameter $\lambda$ at
every $z\in G$ and every $0<r\le sD(z)$.

\begin{lem}\label{lem:qualitative-flatness}
For the modulus in \eqref{eq:family-modulus} we have
\[
 \lim_{s\downarrow0}\omega(s)=0.
\]
\end{lem}

\begin{proof}
We argue by contradiction and suppose that the conclusion
fails. By the definitions of $\omega$ and $\beta_U$, there
exist $\delta>0$, a sequence $s_i\downarrow0$, functions
$U_i(y,b)=V_i(y)+b$ in $\mathcal U$ with corresponding
exponents $p_i\ge p_0$, centers $z_i\in G$, radii
$0<r_i\le s_iD(z_i)$ and parameters $\lambda_i\ge\delta$
which are bad for $U_i$ at $(z_i,r_i)$.

\medskip
\noindent\textbf{Step 1. Reduction to exponents tending to infinity.}
We claim that $p_i\to\infty$. Indeed, if the sequence
$\{p_i\}$ had a bounded subsequence, we could assume along
this subsequence that $p_i\in[p_0,\widehat p]$ for some
$\widehat p<\infty$. By Lemma~\ref{lem:compact-p} and the
normalization $|DV_i|\le1$ in $B_1^n$, there would then
exist $\eta>0$ and $C<\infty$, independent of $i$, such that
\[
 [DV_i]_{C^{0,\eta}(B_{7/8}^n)}\le C.
\]
Since $DU_i=(DV_i,1)$, the same estimate holds for $DU_i$
in $B_{7/8}^N$. Moreover, $z_i\in B_{3/4}^N$ and
$r_i\to0$, so that $B_{2r_i}(z_i)\subset B_{7/8}^N$
for all sufficiently large $i$. Taylor's formula therefore
gives
\[
 \sup_{|h|\le2r_i}
 |U_i(z_i+h)-U_i(z_i)-DU_i(z_i)\cdot h|
 \le Cr_i^{1+\eta}.
\]
Recalling that $|DU_i(z_i)|\ge1$ and that
\[
 Z_{\lambda_i}(z_i,r_i;DU_i(z_i))
 \subset B_{2r_i}(z_i),
\]
we conclude, for all sufficiently large $i$, that
\[
 Cr_i^{1+\eta}<\delta r_i\le\lambda_i r_i.
\]
Thus the tangent plane to $U_i$ at $z_i$ provides a
successful affine approximation with parameter $\lambda_i$,
contradicting the choice of the sequence. Consequently,
\[
 p_i\longrightarrow\infty,
 \qquad
 \varepsilon_i=(p_i-2)^{-1}\longrightarrow0.
\]

\medskip
\noindent\textbf{Step 2. Isotropic rescaling.}
 Put
\[
 W_i(X)=\frac{U_i(z_i+r_iX)-U_i(z_i)}{r_i},
 \qquad X\in B_{1/(4r_i)}^N.
\]
Since $|z_i|<3/4$, these balls are mapped into $B_1^N$, where the
common Lipschitz bound is available. As $r_i\to0$ the balls exhaust
$\R^N$. Hence $W_i(0)=0$ and the $\sqrt2$-Lipschitz bound give,
along a subsequence, locally uniform convergence to an entire
Lipschitz function $W$. The exact increments of $U_i$ in the added
direction are preserved under this rescaling. Passing to the limit gives
\begin{equation}\label{eq:lift-increment-limit}
 W(X+te_b)-W(X)=t
 \qquad(X\in\R^N,\ t\in\R).
\end{equation}

\medskip
\noindent\textbf{Step 3. Affinity of the limit.}
The lifted equation \eqref{eq:exact-lifted-equation} is
invariant under the isotropic rescaling in Step~2.
Since $\varepsilon_i\to0$ by Step~1, viscosity stability
gives $\Delta_\infty W=0$. We now use the additional information in
\eqref{eq:lift-increment-limit}. In the original lifted coordinates,
write $X=(y,b)$ and $W(y,b)=w(y)+b$, where $w(y)=W(y,0)$ is
globally Lipschitz. If a smooth test function $\phi$ touches $W$
from above or below, restriction to the line in the $b$ direction
gives $\phi_b=1$, so at the contact point
\[
 \Delta_\infty\phi=D^2\phi[(D_y\phi,1),(D_y\phi,1)]=F_0[\phi].
\]
It follows that $W$ solves $F_0[W]=0$ in the viscosity sense.
It also satisfies the fitting hypothesis of
Theorem~\ref{thm:zero-liouville}. At every center and radius $R$,
choose the fit parameters $(\xi,a)=(0,1)$ in
\eqref{eq:sheared-fit}. The axial slope is then $q=1$ and the
box is unsheared. For $|h|\le R$ and $|\ell|\le R$,
\[
 |W(y+h,b+\ell)-W(y,b)-\ell|
 =|w(y+h)-w(y)|\le \operatorname{Lip}(w)R.
\]
The same fitting constant works for every center and radius,
so Theorem~\ref{thm:zero-liouville} makes $W$ affine.
Since $W(0)=0$, we have $W(X)=P\cdot X$ for some $P\in\R^N$, and
\eqref{eq:lift-increment-limit} gives $P\cdot e_b=1$.

\medskip
\noindent\textbf{Step 4. Transfer the affine fit back to the sequence.}
The lower bound $\lambda_i\ge\delta$ leaves a fixed positive error
tolerance. The cylinders $Z_{\lambda_i}(0,1;P)$ are contained in $B_2^N$.
Local uniform convergence therefore yields
\[
 \sup_{Z_{\lambda_i}(0,1;P)}|W_i(X)-P\cdot X|<\delta
 \le\lambda_i
\]
for all sufficiently large $i$. This makes $\lambda_i$ good, a
contradiction.
\end{proof}

\subsection{Control of the fitted slopes}

The identity $U_b=1$ also gives direct information about a fit
at a single radius. We will use it to normalize by the length of the
fitted slope even above a critical point of $V$.

\begin{lem}\label{lem:lift-fit-slopes}
For every $0<\lambda<1$ and every slope $P$ satisfying
\eqref{eq:good-cylinder} we have
\begin{equation}\label{eq:rough-lift-slopes}
 |P\cdot e_b-1|\le\sqrt\lambda,\qquad
 1-\lambda\le |P|\le\sqrt2+\lambda.
\end{equation}
\end{lem}

\begin{proof}
Write $c=|P|$, $\nu=N_P$ and $\nu_b=\nu\cdot e_b$.
Testing the fit at $z+\sqrt\lambda\,r e_b$ gives the first
inequality, so $\nu_b>0$. Testing at $z+r\nu$ and using the Lipschitz
bound gives $c\le\sqrt2+\lambda$.

For the lower bound we can do better than the estimate
$c\ge1-\sqrt\lambda$ supplied by the inscribed ball. Set
$\eta=(1-\nu_b^2)^{1/2}$. The axial and transverse components of
$te_b$ have lengths $|t|\nu_b$ and $|t|\eta$, respectively.
Consequently the longest vertical segment through $z$ in the cylinder
has half-length $r/\max\{\nu_b,\eta/\sqrt\lambda\}$. Evaluating
\eqref{eq:good-cylinder} at an endpoint gives
\[
 |1-c\nu_b|\le\max\{\lambda\nu_b,\sqrt\lambda\,\eta\}.
\]
If the maximum is attained by the first term, then
$1\le(c+\lambda)\nu_b\le c+\lambda$. Otherwise
\[
 1\le c\nu_b+\sqrt\lambda\,\eta\le\sqrt{c^2+\lambda}.
\]
In this case $c\ge\sqrt{1-\lambda}\ge1-\lambda$ as well.
The lower bound is attained for $U(y,b)=b$ and
$P=(1-\lambda)e_b$.
\end{proof}

\subsection{Selecting a bad scale with controlled larger scales}

Suppose now that $\omega$ tends to zero so slowly that every power bound
fails. For each $\gamma>0$ the quotient $\omega(s)/s^\gamma$ then becomes
arbitrarily large along some sequence tending to zero.
Following \cite[Lemma~3.4]{InfinityInput}, we select a scale $s_i$
at which this quotient, with $\gamma=\gamma_i\downarrow0$, is
nearly maximal among all scales $s\ge s_i$ in our range.

This choice serves two purposes. It gives the neighboring fits required
by Proposition~\ref{prop:cylinder-compactness} on each fixed multiple
of the selected radius. It also controls the growth of the fitting
error over a number of doublings that may tend to infinity. In the
latter application we shall need a quantitative lower bound on
$\lambda_i$ in terms of $s_i$. We retain it in
\eqref{eq:selected-lower-bound} below.

\begin{lem}\label{lem:power-selection}
Suppose that no estimate $\omega(s)\le Bs^\gamma$ holds near zero for any
$B<\infty$ and $\gamma>0$. Then there are numbers
$0<\gamma_i\le1/4$ decreasing to zero, $s_i\to0$, functions
$U_i\in\mathcal U$, centers $z_i\in G$, radii
$0<r_i\le s_iD(z_i)$ and parameters $\lambda_i\to0$, bad for
$U_i$ at $(z_i,r_i)$, such that
\begin{align}
 \omega(s)&\le2\omega(s_i)(s/s_i)^{\gamma_i}
       \qquad(s_i\le s\le1/8),\label{eq:approximate-maximality}\\
 \tfrac14 \omega(s_i)&<\lambda_i\le \omega(s_i),\qquad\quad
       \lambda_i\ge i s_i^{\gamma_i}.
       \label{eq:selected-lower-bound}
\end{align}
Furthermore, for every fixed $M\ge2$ and all sufficiently large $i$,
the parameter $32\lambda_i$ is good for $U_i$ at every center and
radius satisfying
\begin{equation}\label{eq:nearby-fit-range}
 |z-z_i|\le Mr_i,\qquad 0<r\le Mr_i.
\end{equation}
All such centers and radii are admissible.
\end{lem}

\begin{figure}[htbp]
\centering
\begin{tikzpicture}[x=1.45cm,y=1.15cm,font=\small,
                    axis/.style={-{Stealth[length=2mm]},thin}]
  % Coordinates are log_2(s/s_i) and log_2(\omega(s)/\omega(s_i)).
  \draw[axis] (-.45,-.35) -- (6.75,-.35) node[right] {$s$};
  \draw[axis] (-.45,-.35) -- (-.45,2.85)
    node[above right] {$\omega(s)/\omega(s_i)$};
  \foreach \x/\lab in {0/{s_i},1/{2s_i},2/{4s_i},6/{T_i s_i}}
    \draw (\x,-.30) -- (\x,-.40) node[below] {$\lab$};
  \node at (4,-.68) {$\cdots$};
  \foreach \y/\lab in {0/1,1/2,2/4}
    \draw (-.40,\y) -- (-.50,\y) node[left] {$\lab$};

  % The intercept 1 on the log scale represents the factor 2.
  \draw[densely dotted] (0,-.35) -- (0,1)
                         (6,-.35) -- (6,2.2);
  \draw[thick,dashed] (0,1) -- (6,2.2)
    node[pos=.55,above,sloped] {$2(s/s_i)^{\gamma_i}$};

  % Schematic nondecreasing profile.
  \draw[thick] (0,0) -- (.8,.16) -- (1.5,.16) -- (2.3,.38)
               -- (2.8,.38) -- (3.15,.70) -- (3.8,.70)
               -- (4.7,1.04) -- (6,1.15);
  \fill (0,0) circle (2pt);
\end{tikzpicture}
\caption{Control of the flatness modulus to the right of the selected
scale $s_i$. Both axes are logarithmic. The solid graph is schematic.
The dashed line is the upper bound in \eqref{eq:approximate-maximality},
divided by $\omega(s_i)$. At $s_i$ the two values are $1$ and $2$.
Here $T_i\ge1$ is a dyadic factor. The bound holds at every
intermediate dyadic scale up to $T_i s_i$ provided $T_i s_i\le1/8$.
When $\tau_i\to\infty$ we choose $T_i$ as in
\eqref{eq:growing-radius}.}
\label{fig:scale-selection}
\end{figure}
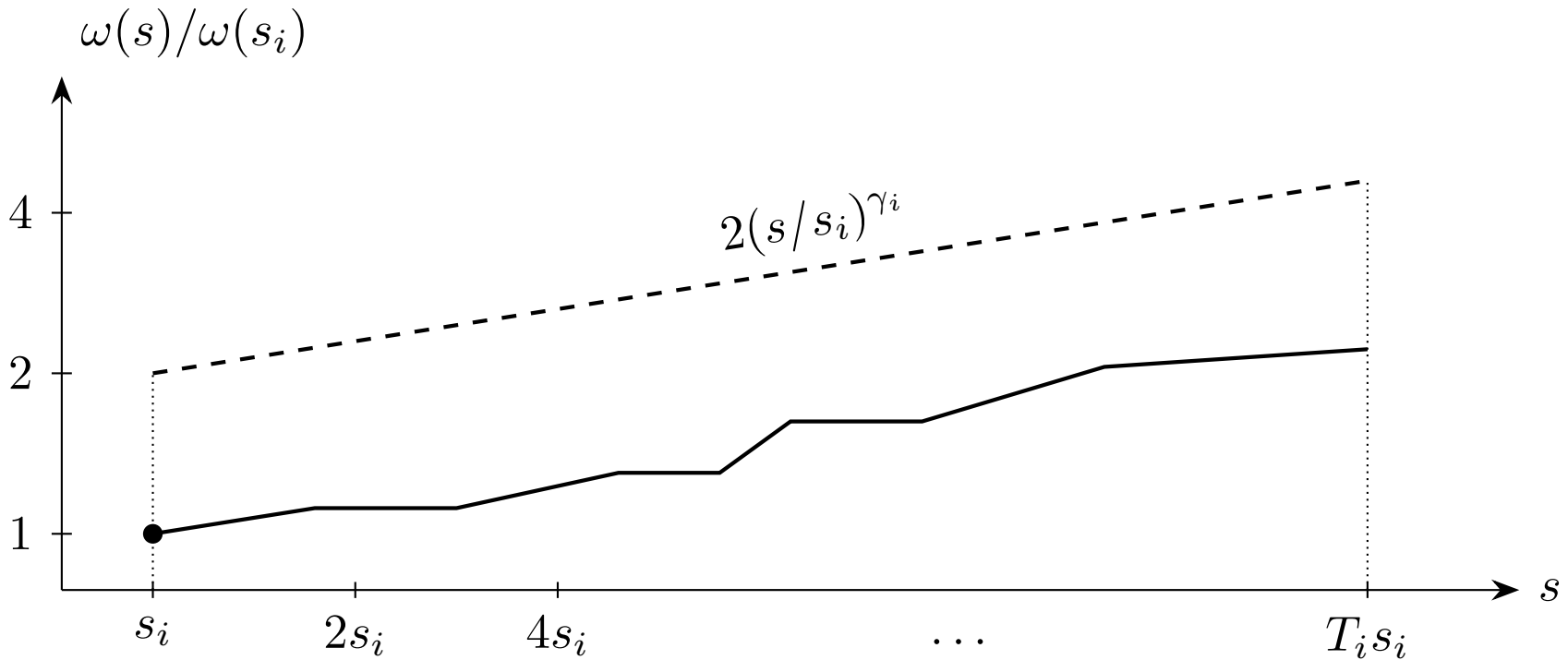

Figure~\ref{fig:scale-selection} illustrates what the choice of
$s_i$ gives at larger scales. The upper bound is $2\omega(s_i)$ at
the selected scale and $2\omega(s_i)2^{k\gamma_i}$ after $k$ doublings.
The factor $2$ reflects the choice of an approximate maximum in
Step~1 below. The estimate remains valid even when the number of
doublings grows with $i$, provided that $2^ks_i\le 1/8$.

\begin{proof}[Proof of Lemma~\ref{lem:power-selection}]\leavevmode\par
\smallskip
\noindent\textbf{Step 1. Choose a scale at which the quotient is large.}
Fix $0<\gamma_i\le1/4$ decreasing to zero and put
\[
 m_i(s)=\frac{\omega(s)}{s^{\gamma_i}},\qquad 0<s\le1/8.
\]
By hypothesis $m_i$ is unbounded on each interval $(0,\delta]$
with $0<\delta\le1/8$. Choose $h_i\in(0,1/8)$ with $m_i(h_i)>8i$.
As $\omega\le1$, we have
\[
 8i<M_i:=\sup_{h_i\le s\le1/8}m_i(s)\le h_i^{-\gamma_i}<\infty.
\]
Choose $s_i\in[h_i,1/8]$ such that $m_i(s_i)>M_i/2$.
Then $1\ge \omega(s_i)>4i s_i^{\gamma_i}$, forcing $s_i\to0$
since $s_i\le s_i^{\gamma_i}$. For every $s\in[s_i,1/8]$ we have
\[
 \frac{\omega(s)}{s^{\gamma_i}}\le M_i<2\frac{\omega(s_i)}{s_i^{\gamma_i}}.
\]
This is \eqref{eq:approximate-maximality}. The factor $2$ allows us
to choose $s_i$ even if the supremum is never attained.

\medskip
\noindent\textbf{Step 2. Choose a bad parameter at the selected scale.}
We again take approximate suprema, this time in the definitions of
$\omega$ and $\beta_U$. Choose $U_i,z_i,r_i$ as in
\eqref{eq:family-modulus} with $\beta_{U_i}(z_i,r_i)>\omega(s_i)/2$
and then a bad parameter $\lambda_i>\beta_{U_i}(z_i,r_i)/2$.
Thus $\lambda_i\le \omega(s_i)$ and
$\lambda_i>\omega(s_i)/4>i s_i^{\gamma_i}$. This proves
\eqref{eq:selected-lower-bound}, and
Lemma~\ref{lem:qualitative-flatness} gives $\lambda_i\to0$.

\medskip
\noindent\textbf{Step 3. Obtain good fits near the selected center.}
Fix $M\ge2$. For large $i$, if $|z-z_i|\le Mr_i$, then $z\in G$
and $D(z)\ge D(z_i)-Mr_i\ge D(z_i)/2$.
Consequently $r/D(z)\le2Ms_i\le1/8$ for all $0<r\le Mr_i$.
By \eqref{eq:approximate-maximality} and \eqref{eq:selected-lower-bound},
\[
 \beta_{U_i}(z,r)
 \le \omega(2Ms_i)
 \le2\omega(s_i)(2M)^{\gamma_i}
 <8\lambda_i(2M)^{\gamma_i}<32\lambda_i<1
\]
for all sufficiently large $i$, since $(2M)^{\gamma_i}\to1$.
This proves the assertion by \eqref{eq:bad-parameter-supremum}.
\end{proof}

\subsection{From the selected scales to power decay}

If the power bound fails, the preceding lemma gives a bad parameter
at a center and radius surrounded by good fits. We now use the equation to show
that such a configuration cannot persist along a sequence of scales.
The argument will depend on the diffusion associated with a good fit
at the selected center and radius.

\begin{prop}\label{prop:power-decay}
There are $B<\infty$, $0<s_0\le1/8$, and $\gamma\in(0,1)$, depending only
on $n$, such that
\begin{equation}\label{eq:uniform-power-decay}
 \omega(s)\le Bs^\gamma\qquad(0<s\le s_0).
\end{equation}
\end{prop}
\begin{proof}
Suppose \eqref{eq:uniform-power-decay} fails for every choice of
$B,s_0$ and $\gamma\in(0,1)$. A bound with a larger exponent would
imply one with an exponent in $(0,1)$, so
Lemma~\ref{lem:power-selection} applies. Choose the sequence
$(\gamma_i,s_i,U_i,z_i,r_i,\lambda_i)$ given by that lemma. Recall
that $\lambda_i$ is bad at $(z_i,r_i)$, that $r_i\le s_i D(z_i)$,
and that
\[
 \lambda_i\to0
 \qquad\text{and}\qquad
 \lambda_i\ge i\,s_i^{\gamma_i}.
\]
By the definition of $\mathcal U$, we can write
$U_i(y,b)=V_i(y)+b$, where $V_i$ is $p_i$-harmonic in $B_2^n$
for some $p_i\ge p_0$. Fix one such exponent for each $i$. 

\medskip
\noindent\textbf{Step 1. Reduction to exponents tending to infinity.}
We claim that $p_i\to\infty$. Indeed, if $\{p_i\}$ had a
bounded subsequence, the tangent plane argument in Step~1
of the proof of Lemma~\ref{lem:qualitative-flatness}, based
on Lemma~\ref{lem:compact-p}, would give
\[
 \beta_{U_i}(z_i,r_i)\le Cr_i^\eta\le Cs_i^\eta
\]
along this subsequence, for some $\eta>0$ and $C<\infty$
independent of $i$. Recalling the choice of $\lambda_i$
and using that $\gamma_i<\eta$ for all sufficiently large
$i$, we obtain
\[
 i s_i^{\gamma_i}\le\lambda_i
 \le\beta_{U_i}(z_i,r_i)
 \le Cs_i^\eta\le Cs_i^{\gamma_i},
\]
a contradiction. Consequently,
\[
 p_i\longrightarrow\infty,
 \qquad
 \varepsilon_i=(p_i-2)^{-1}\longrightarrow0.
\]

\medskip
\noindent\textbf{Step 2. Normalize around the selected fit.}
At the base scale, $\lambda_i$ is bad while $32\lambda_i$ is good.
Choose a slope $P_i$ for the latter fit at $(z_i,r_i)$ and set
$c_i=|P_i|$. By Lemma~\ref{lem:lift-fit-slopes}, after deleting
finitely many indices,
\begin{equation}\label{eq:base-slope-range}
 \tfrac12\le c_i\le\sqrt2+1.
\end{equation}
As in \eqref{rescalef}, choose an orthogonal map $R_i$ with
$R_i e_t=N_{P_i}$. In the resulting coordinates $(x,t)$, the
original direction $e_b$ is represented by $R_i^T e_b$ and need
not coincide with $e_t$. We suppress $R_i$ in these coordinates
and define $v_i$ by
\begin{equation}\label{eq:anisotropic-normalization}
 U_i\bigl(z_i+r_i(\sqrt{\lambda_i}\,x,t)\bigr)
 =U_i(z_i)+r_ic_i\bigl(t+\lambda_i v_i(x,t)\bigr).
\end{equation}
In these coordinates the axial scale is $r_i$, the transverse scale
is $r_i\sqrt{\lambda_i}$, and the error is divided by $r_ic_i\lambda_i$.
The domains of $v_i$ exhaust $\R^n\times\R$, since
\[
 \big|r_i(\sqrt{\lambda_i}\,x,t)\big|\le r_i|(x,t)|
 <r_i/s_i\le D(z_i)\qquad\text{if }|(x,t)|<1/s_i .
\]

To see how the diffusion changes under this rescaling, let
$S_i=\operatorname{diag}(\sqrt{\lambda_i}I_n,1)$ in the rotated
coordinates. If $\psi$ touches $v_i$, then the corresponding test
$\phi$ for $U_i$ satisfies
\[
 D\phi=c_i(\sqrt{\lambda_i}D_x\psi,1+\lambda_i\psi_t),
 \qquad
 D^2\phi=\frac{c_i\lambda_i}{r_i}
         S_i^{-1}D^2\psi\,S_i^{-1}.
\]
In particular, writing $\zeta=(\zeta_x,\zeta_t)=D\psi$, we have
\[
 c_i^{-2}|D\phi|^2=1+\lambda_i\mathcal P_{\lambda_i}(\zeta),
 \qquad
 \mathcal P_\lambda(\zeta)=2\zeta_t+|\zeta_x|^2+\lambda\zeta_t^2.
\]
To distinguish the signed term in the exact equation from the
nonnegative diffusion at the fitted slope, put
\[
 d_i=\frac{\varepsilon_i}{\lambda_i}(1-c_i^{-2}),
 \qquad \sigma_i=\varepsilon_i(1-c_i^{-2})_+,
 \qquad \tau_i=\frac{\sigma_i}{\lambda_i}=(d_i)_+.
\]
Inserting these expressions into \eqref{eq:exact-lifted-equation}
and dividing by $c_i^3\lambda_i/r_i$ gives the exact equation
\begin{equation}\label{eq:exact-rescaled-operator}
 D^2v_i\bigl[(D_xv_i,1+\lambda_i(v_i)_t)\bigr]
 +\bigl[d_i+\varepsilon_i \mathcal P_{\lambda_i}(Dv_i)\bigr]_+
     \bigl(\Delta_xv_i+\lambda_i(v_i)_{tt}\bigr)=0.
\end{equation}
Here the positive part is taken after adding the term that depends on
the test gradient. Since the positive-part map is $1$-Lipschitz,
\begin{equation}\label{eq:rescaled-diffusion-error}
 \left|\bigl[d_i+\varepsilon_i \mathcal P_{\lambda_i}(\zeta)\bigr]_+-\tau_i\right|
 \le\varepsilon_i|\mathcal P_{\lambda_i}(\zeta)|.
\end{equation}
The right-hand side tends to zero uniformly for $\zeta$ in compact sets.
This comparison concerns test gradients and requires no estimate for
$Dv_i$. It holds also when $c_i<1$ and hence $d_i<0$.
Passing to a subsequence, we may assume that $\tau_i\to\tau$
for some $\tau\in[0,\infty]$.

\medskip
\noindent\textbf{Step 3. Exclude finite diffusion limits by rigidity.}
Suppose first that $\tau<\infty$. We verify the hypotheses of
Proposition~\ref{prop:cylinder-compactness} with $\Lambda=32$.
For any fixed $M\ge2$ we have $3Mr_i<D(z_i)$ for all sufficiently
large $i$, and hence $B_{3Mr_i}(z_i)\subset G$.
Lemma~\ref{lem:power-selection} supplies the good fits throughout
\eqref{eq:nearby-fit-range}, and \eqref{eq:rough-lift-slopes} gives
the bounds in \eqref{eq:base-slope-range} for the lengths of
\emph{all} the corresponding slopes. The proposition therefore gives,
on a further subsequence,
\begin{equation}\label{eq:normalized-compactness}
 v_i\longrightarrow v\qquad\text{locally uniformly in }\R^n\times\R,
\end{equation}
where $v$ is nonaffine and satisfies \eqref{eq:geometric-sheared-fit}
at every center and radius with a common constant $C_0$.

By \eqref{eq:rescaled-diffusion-error} and $\lambda_i\to0$, the operators
in \eqref{eq:exact-rescaled-operator} converge uniformly on compact
sets of test jets $(\zeta,X)$. The directional term converges to
$X[(\zeta_x,1)]$, and the diffusion term converges to
$\tau\operatorname{tr}_xX$, where $\operatorname{tr}_x X$ denotes
the trace of the transverse block of $X$. Their sum is the
transition operator from \eqref{eq:transition-intro},
\[
 F_\tau(\zeta,X)=X[(\zeta_x,1)]+\tau\operatorname{tr}_xX.
\]
Viscosity stability and \eqref{eq:normalized-compactness} imply
\[
 D^2v[(D_xv,1)]+\tau\Delta_xv=0
 \qquad\text{in }\R^n\times\R.
\]
For $\tau=0$, Theorem~\ref{thm:zero-liouville} makes $v$ affine.
For $\tau>0$, Theorem~\ref{thm:transition-liouville} gives the same
conclusion. This contradicts the nonaffinity of $v$ in either case.

\medskip
\noindent\textbf{Step 4. Choose a larger radius when $\tau_i\to\infty$.}
It remains to consider the case $\tau_i\to\infty$.
As explained in Subsection~\ref{subproof}, dividing
\eqref{eq:exact-rescaled-operator} by $\tau_i$ leads in
the limit to the equation $\Delta_xv=0$, which provides
no control over the dependence of $v$ on the axial
variable $t$. Even in the presence of sheared affine fits,
the corresponding Liouville statement is false. Thus the
argument in Step~3 cannot be applied in this regime.

Instead, we return to the approximating functions $U_i$
and use the elliptic estimate in
Proposition~\ref{prop:uniform-stopping} to obtain a
contradiction before passing to the limit. The first
issue is to determine the radius at which this estimate
should be applied. Since $\tau_i\to\infty$, for all sufficiently
large $i$ we have $\tau_i>0$ and hence $c_i>1$. It follows that
\[
 \sigma_i=\varepsilon_i(1-c_i^{-2})
 =\lambda_i\tau_i>0.
\]
Recall that Proposition~\ref{prop:uniform-stopping}
requires the flatness parameter $\mu$ to be sufficiently
small relative to the effective diffusion $\sigma$,
in the precise sense that $\mu\le\kappa\sigma$.
At the original radius $r_i$, the successful fit with
slope $P_i$ has flatness parameter $32\lambda_i$ and
effective diffusion $\sigma_i$. Since
\[
 \frac{32\lambda_i}{\sigma_i}
 =\frac{32}{\tau_i}\longrightarrow0,
\]
we have $32\lambda_i\le\kappa\sigma_i$ for all
sufficiently large $i$. Thus
Proposition~\ref{prop:uniform-stopping} is already
applicable at the original radius $r_i$. Applying the proposition at this radius, however, is
insufficient for both geometric and quantitative reasons.   At $r_i$ the ellipsoid
in Proposition~\ref{prop:uniform-stopping} has axial radius
$\frac14 r_i\sqrt{32/\tau_i}=o(r_i)$. Moreover, even if the axial
Hessian bound $C\sigma_i/r_i$ were available on the full axial
segment, it would give a Taylor error of order $\sigma_i r_i$.
Our target is $\lambda_i r_i$, smaller by a factor $\tau_i$.
At a radius $H_i=T_i r_i$ we expect an error of order
$\sigma_i r_i^2/H_i$ on the original cylinder, provided the diffusion
remains comparable to $\sigma_i$. Relative to our target, this is of
order $\tau_i/T_i$. This motivates the choice of a dyadic number
\begin{equation}\label{eq:growing-radius}
 T_i=2^{N_i}\in[\tau_i^2,2\tau_i^2],\qquad H_i=T_i r_i.
\end{equation}
Figure~\ref{fig:stopping-scales} shows the two radii and the ellipsoid
on which we will use the Hessian estimate.

To see that we have room for this enlargement, we use the lower
bound in \eqref{eq:selected-lower-bound}. Since
$\sigma_i\le\varepsilon_i\le1$, we have $\tau_i\le1/\lambda_i$ and
\[
 \frac{H_i}{D(z_i)}\le T_i s_i\le\frac{2s_i}{\lambda_i^2}
 \le\frac{2}{i^2}s_i^{1-2\gamma_i}\longrightarrow0,
\]
where, as we recall from \eqref{eq:G-domain},
\[
 D(z_i)=\dist(z_i,\partial G)=\frac34-|z_i|.
\]
Thus, although $H_i/r_i\to\infty$, we have
$H_i/D(z_i)\to0$. In particular, for all sufficiently
large $i$, every radius between $r_i$ and $H_i$ is
admissible at $z_i$. Moreover, for every $0<\mu<1$,
every nonzero slope $P$ and every $0<r\le H_i$, we have
\[
 Z_\mu(z_i,r;P)
 \subset B_{2H_i}(z_i)\Subset G.
\]
Consequently, all the cylinders considered below, as well
as the ellipsoids on which we apply the derivative estimates
of Proposition~\ref{prop:uniform-stopping}, lie in the region
where $U_i$ is defined and satisfies the lifted equation.

\begin{figure}[tbp]
\centering
\begin{tikzpicture}[x=1cm,y=1cm,font=\small,
  axis/.style={-{Stealth[length=2mm]},thin},
  dimension/.style={{Stealth[length=1.5mm]}-{Stealth[length=1.5mm]},thin}]
\begin{scope}[shift={(-3.9,0)}]
\node at (0,4.1) {The larger fitting region};
\fill[black!3] (-.95,-3) rectangle (.95,3);
\draw[line width=.7pt] (-.95,-3) rectangle (.95,3);
\fill[black!12] (0,0) ellipse[x radius=.48,y radius=1.45];
\draw[line width=.7pt] (0,0) ellipse[x radius=.48,y radius=1.45];
\draw[axis] (0,-3.25) -- (0,3.35) node[above] {$\nu_i$};
\fill (0,0) circle[radius=1.3pt];
\node[below left=2pt] at (0,0) {$z_i$};
\draw[dimension] (-1.3,0) -- (-1.3,3)
  node[midway,left] {$H_i$};
\draw[thin] (-1.36,3) -- (-1,3);
\draw[dimension] (0,-3.2) -- (.95,-3.2);
\node[below] at (.475,-3.28) {$\sqrt{\mu_i}\,H_i$};
\draw[thin] (.95,-3.07) -- (.95,-3.27);
\draw[thin] (.42,.65) -- (1.4,1.15);
\node[anchor=west] at (1.43,1.15) {$\mathcal E_i$};
\node[align=center] at (0,-4.05)
  {$H_i=T_i r_i,\qquad T_i\asymp\tau_i^2$};
\end{scope}
\draw[dashed,black!50] (-3.48,.65) -- (3.0,2.1);
\draw[dashed,black!50] (-3.48,-.65) -- (3.0,-2.1);
\begin{scope}[shift={(4.1,0)}]
\node at (0,4.1) {Inside the stopping ellipsoid};
\fill[black!8] (0,0) ellipse[x radius=1.8,y radius=2.65];
\draw[line width=.7pt] (0,0) ellipse[x radius=1.8,y radius=2.65];
\draw[axis] (0,-2.95) -- (0,3.1) node[above] {$\nu_i$};
\draw[axis] (-2.2,0) -- (2.5,0) node[right] {$\nu_i^\perp$};
\begin{scope}[rotate=-13]
\fill[white] (-.16,-1.2) rectangle (.16,1.2);
\draw[line width=.85pt] (-.16,-1.2) rectangle (.16,1.2);
\draw[dashed,axis] (0,-1.5) -- (0,1.72);
\draw[dimension] (.38,0) -- (.38,1.2);
\end{scope}
\draw[thin,black!65] (.4,1.7) -- (1.35,2.05) -- (1.6,2.05);
\node[anchor=west] at (1.63,2.05) {$a_i/|a_i|$};
\node[anchor=west] at (.58,.55) {$r_i$};
\fill (0,0) circle[radius=1.3pt];
\node[below left=2pt] at (0,0) {$z_i$};
\node[align=center,fill=white,inner sep=2pt] at (0,-2.12)
  {$Z_{\lambda_i}(z_i,r_i;a_i)$};
\node[align=center] at (0,-3.45)
  {$a_i=DU_i(z_i)$};
\node[align=center] at (0,-4.05)
  {The candidate cylinder lies in $\mathcal E_i$};
\end{scope}
\end{tikzpicture}
\caption{The larger-scale argument when $\tau_i\to\infty$.
The fit at radius $H_i$ yields a Hessian estimate on the ellipsoid
$\mathcal E_i$. The cylinder at the original radius $r_i$, now aligned
with $a_i=DU_i(z_i)$, lies inside this ellipsoid for large $i$.
Taylor's formula gives an error bounded by
$C\sigma_i r_i^2/H_i\le C\lambda_i r_i/\tau_i$.
Thus the error is a vanishing fraction of the allowed error
$\lambda_i r_i$. The drawings are schematic, and the right panel
enlarges the inner region without preserving the aspect ratio.
The two axes indicate why we must control the change of direction.}
\label{fig:stopping-scales}
\end{figure}
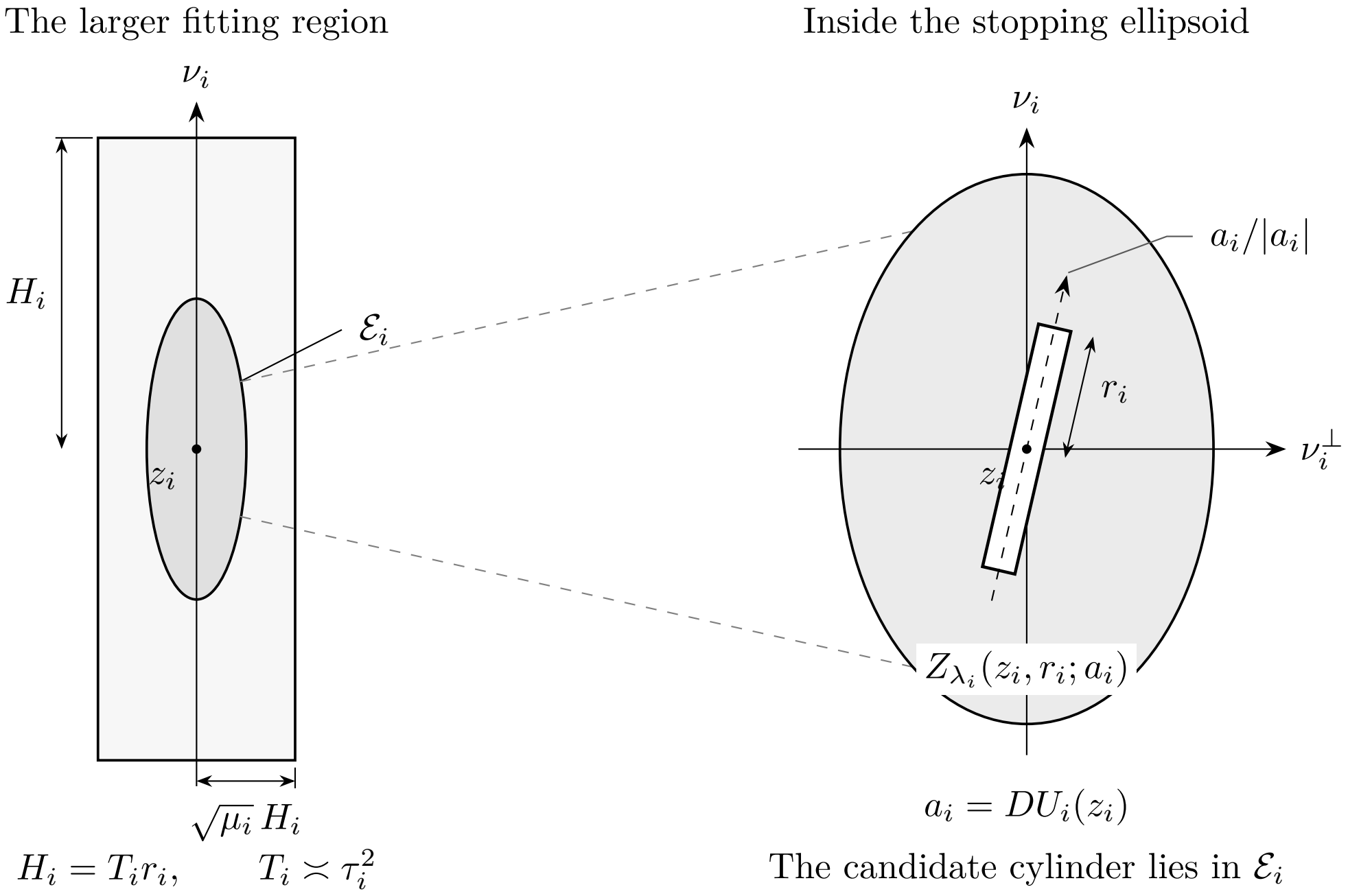

\medskip
\noindent\textbf{Step 5. Construct fits up to the larger radius.}
The intermediate dyadic radii allow us to compare successive fitted
slopes using Lemma~\ref{lem:cylinder-comparison}. Their flatness
parameters are allowed to increase according to the selected power
$\gamma_i$. For $0\le k\le N_i$, put
\[
 r_{i,k}=2^kr_i,\qquad
 \mu_{i,k}=32\lambda_i2^{k\gamma_i}.
\]
Since $T_i s_i\to0$ by Step~4, for all sufficiently large $i$ we have
\[
 s_i\le 2^k s_i\le T_i s_i\le 1/8
 \qquad (0\le k\le N_i).
\]
Thus \eqref{eq:approximate-maximality} holds simultaneously at
all these scales, even though $N_i\to\infty$. As
$r_{i,k}/D(z_i)\le 2^k s_i$, it follows from
\eqref{eq:family-modulus}, \eqref{eq:approximate-maximality} and
\eqref{eq:selected-lower-bound},
\[
 \beta_{U_i}(z_i,r_{i,k})
 \le \omega(2^ks_i)
 \le2\omega(s_i)2^{k\gamma_i}
 <8\lambda_i2^{k\gamma_i}<\mu_{i,k}.
\]
To check that all these parameters are admissible, let
$\mu_i=\mu_{i,N_i}$. From $\gamma_i\le1/4$,
$T_i\le2\tau_i^2$ and $\tau_i\le1/\lambda_i$ we have
\begin{equation}\label{eq:coarse-flatness-small}
 \mu_{i,k}\le\mu_i=32\lambda_iT_i^{\gamma_i}
 \le C\lambda_i\sqrt{\tau_i}\le C\sqrt{\lambda_i}\longrightarrow0.
\end{equation}
We may therefore choose a fit $P_{i,k}$ at $(z_i,r_{i,k})$ with
parameter $\mu_{i,k}$, taking $P_{i,0}=P_i$.

\medskip
\noindent\textbf{Step 6. Control the change in the diffusion coefficient.}
Here the distinction between the two estimates in
Lemma~\ref{lem:cylinder-comparison} is essential. The dependence
of the diffusion on the fitted slope is entirely through its length.
This allows us to sum errors of order $\mu_{i,k}$ even though
the direction may change by as much as $C\sqrt{\mu_{i,k}}$.

By \eqref{eq:rough-lift-slopes} and \eqref{eq:coarse-flatness-small},
all the fitted slopes have lengths in $[1/2,\sqrt2+1]$ for large $i$.
The ratio of consecutive radii is two and that of consecutive
parameters is at most $2^{1/4}$. Hence
Lemma~\ref{lem:cylinder-comparison}(i) yields
\[
 \bigl||P_{i,k+1}|-|P_{i,k}|\bigr|\le C\mu_{i,k+1}.
\]
Let $P_{i,H}=P_{i,N_i}$ and $c_{i,H}=|P_{i,H}|$. Summing gives
\begin{equation}\label{eq:coarse-norm-drift}
 |c_{i,H}-c_i|\le C\sum_{k=1}^{N_i}\mu_{i,k}
 \le C\mu_i(1+\log T_i).
\end{equation}
Bounding each summand by $\mu_i$ avoids a constant that would
diverge as $\gamma_i\downarrow0$ if we summed a geometric series
to infinity. At radius $H_i$ the diffusion is
\[
 \sigma_{i,H}=\varepsilon_i(1-c_{i,H}^{-2})_+.
\]
The map $c\mapsto(1-c^{-2})_+$ has a fixed Lipschitz constant on
the range of the fitted norms. Using \eqref{eq:coarse-norm-drift},
$\mu_i=32\lambda_iT_i^{\gamma_i}$ and $\sigma_i=\lambda_i\tau_i>0$,
we obtain
\begin{equation}\label{eq:coarse-diffusion-drift}
 \frac{|\sigma_{i,H}-\sigma_i|}{\sigma_i}
 \le C\varepsilon_i\frac{T_i^{\gamma_i}(1+\log T_i)}{\tau_i}
 \le C\frac{1+\log\tau_i}{\sqrt{\tau_i}}\longrightarrow0,
\end{equation}
where we used $\varepsilon_i\le1$ and
$T_i^{\gamma_i}\le C\sqrt{\tau_i}$. Consequently
$\sigma_{i,H}/\sigma_i\to1$. In particular, $\sigma_{i,H}>0$
and $c_{i,H}>1$ for large $i$. Furthermore,
\begin{equation}\label{eq:coarse-flatness-diffusion}
 \frac{\mu_i}{\sigma_{i,H}}
 \le\frac{2\mu_i}{\sigma_i}
 \le C\frac{T_i^{\gamma_i}}{\tau_i}
 \le \frac C{\sqrt{\tau_i}}\longrightarrow0 .
\end{equation}
Thus the fit at $H_i$ meets the smallness requirement of
Proposition~\ref{prop:uniform-stopping}.

\medskip
\noindent\textbf{Step 7. Locate the original cylinder inside the stopping ellipsoid.}
Apply Proposition~\ref{prop:uniform-stopping} with $m=N$, slope
$P_{i,H}$, radius $H_i$ and parameter $\mu_i$. The entire fitting
cylinder lies in $G$, and $1<c_{i,H}\le\sqrt2+1<3$.
Write $\nu_i=N_{P_{i,H}}$ and decompose vectors as
$h=h_\perp+h_\parallel\nu_i$ with $h_\perp\perp\nu_i$.
On the ellipsoid
\begin{equation}\label{eq:selection-stopping-ellipsoid}
 \mathcal E_i=
 \left\{z_i+h:
 \frac{|h_\perp|^2}{\mu_iH_i^2}
 +\frac{\sigma_{i,H}|h_\parallel|^2}{\mu_iH_i^2}
 <\frac1{16}\right\},
\end{equation}
we obtain, for $Z\in\mathcal E_i$ and all $h\in\R^N$,
\begin{equation}\label{eq:selection-stopping-hessian}
 |D^2U_i(Z)[h,h]|
 \le\frac C{H_i}
       \bigl(|h_\perp|+\sqrt{\sigma_{i,H}}|h_\parallel|\bigr)^2.
\end{equation}
The same proposition gives
\begin{equation}\label{eq:selection-stopping-gradient}
 |DU_i(z_i)-P_{i,H}|\le C\sqrt{\mu_i}.
\end{equation}
The natural candidate for the slope of a new fit at radius $r_i$
is $a_i=DU_i(z_i)$. Since $|DU_i(z_i)|\ge1$ for every lift in
$\mathcal U$, \eqref{eq:selection-stopping-gradient} gives
$|N_{a_i}-\nu_i|\le C\sqrt{\mu_i}$. The change of direction matters
because the cylinder $Z_{\lambda_i}(z_i,r_i;a_i)$ is long and thin.
A point $z_i+h$ in this cylinder has
$h=t N_{a_i}+w$ with $|t|\le r_i$ and
$|w|\le\sqrt{\lambda_i}\,r_i$. Projecting onto the new transverse
space $\nu_i^\perp$ gives
\[
 |h_\perp|\le |t|\,|N_{a_i}-\nu_i|+|w|.
\]
As $\mu_i\ge\lambda_i$, this yields
\begin{equation}\label{eq:small-cylinder-offsets}
 |h_\parallel|\le2r_i,
 \qquad |h_\perp|\le C\sqrt{\mu_i}\,r_i.
\end{equation}
Using \eqref{eq:small-cylinder-offsets} together with
$H_i=T_i r_i$, $\sigma_{i,H}\le2\lambda_i\tau_i$ and
$\mu_i\ge\lambda_i$, we obtain
\[
 \frac{|h_\perp|^2+\sigma_{i,H}|h_\parallel|^2}{\mu_iH_i^2}
 \le \frac{C(1+\tau_i)}{T_i^2}\longrightarrow0.
\]
For all sufficiently large $i$ the left-hand side is therefore
less than $1/16$ throughout the candidate cylinder. By
\eqref{eq:selection-stopping-ellipsoid} this proves that
$Z_{\lambda_i}(z_i,r_i;a_i)\subset\mathcal E_i$.

\medskip
\noindent\textbf{Step 8. Improve the fit at the original radius.}
For each $z_i+h$ in the candidate cylinder the segment from $z_i$ to
$z_i+h$ lies in the ellipsoid by convexity. Taylor's formula,
\eqref{eq:selection-stopping-hessian} and
\eqref{eq:small-cylinder-offsets} therefore give
\begin{align*}
 |U_i(z_i+h)-U_i(z_i)-a_i\cdot h|
 &\le \frac{C(\mu_i+\sigma_{i,H})r_i^2}{H_i}
 \le \frac{C\sigma_i r_i}{T_i}\le \frac{C}{\tau_i}\lambda_i r_i
 =o(\lambda_i r_i).
\end{align*}
Here we used \eqref{eq:coarse-diffusion-drift},
\eqref{eq:coarse-flatness-diffusion} and $T_i\ge\tau_i^2$. Consequently, for all sufficiently large $i$, the affine
function with slope $a_i=DU_i(z_i)$ satisfies
\[
 \sup_{z_i+h\in Z_{\lambda_i}(z_i,r_i;a_i)}
 |U_i(z_i+h)-U_i(z_i)-a_i\cdot h|
 \le\lambda_i r_i.
\]
Thus, by Definition~\ref{cylfit}, the parameter $\lambda_i$
is good at the very center and radius at which it was
chosen to be bad in Lemma~\ref{lem:power-selection}.
This contradiction rules out the remaining case
$\tau_i\to\infty$.

\medskip
\noindent\textbf{Step 9. Conclusion of the contradiction argument.}
Both alternatives for the rescaled diffusion, $\tau_i\to\tau\in[0,\infty)$
and $\tau_i\to\infty$, have led to a contradiction. This proves
\eqref{eq:uniform-power-decay}.
Since we fixed $p_0=3$ in the definition of the normalized
family, the constants in this bound depend only on $n$.
\end{proof}

\section{Completion of the gradient estimate}\label{sec:completion}

In this section we extract the gradient estimate from the power decay established in
Proposition~\ref{prop:power-decay}. We follow the passage from
cylinders to balls in \cite[Section~3]{InfinityInput}.
The relation between the two exponents can be seen before the dyadic
construction. A fit with $\lambda$ of order $r^\gamma$ has error of
order $r^{1+\gamma}$ on a cylinder containing a ball of radius
$\rho$ of order $r^{1+\gamma/2}$. Comparing two such affine
functions on their common ball bounds the difference of their slopes
by the error divided by $\rho$. Thus the relevant powers satisfy
\[
 \frac{r^{1+\gamma}}{r^{1+\gamma/2}}=r^{\gamma/2},
 \qquad
 \bigl(r^{1+\gamma/2}\bigr)^{\gamma/(2+\gamma)}=r^{\gamma/2}.
\]
This calculation explains the exponent $\gamma/(2+\gamma)$.
The proof below makes the slope comparisons at successive scales,
identifies their limit with the gradient, and compares nearby centers.

\subsection{Proof of the normalized gradient estimate}

We now return to the normalized gradient estimate
\eqref{eq:main-estimate}. Recall that our aim is to prove that
if $u$ is $p$-harmonic in $B_4$, $2\le p<\infty$, and
\[
 \|Du\|_{\mathrm L^\infty(B_2)}\le1,
\]
then
\[
 |Du(x)-Du(y)|\le C|x-y|^\alpha
 \qquad (x,y\in B_1),
\]
where $C$ and $\alpha$ depend only on $n$. We present the proof in steps.

\medskip
\noindent\textbf{Step 1. Affine fits at dyadic scales.}
We first work with the family \eqref{eq:normalized-family}, for
which $p\ge3$.
Let $B,\gamma,s_0$ be the constants in the power bound for $\omega$.
Decreasing $\gamma$ if necessary, assume $0<\gamma<1$.
For $z\in B_{1/2}^N$ one has $D(z)\ge d_0:=1/4$.
Choose $A>Bd_0^{-\gamma}$ and then $r_0>0$ sufficiently small so that
\[
 r_0/d_0\le\min\{s_0,1/8\},\qquad Ar_0^\gamma\le 1/4.
\]
For every $U\in\mathcal U$, $z\in B_{1/2}^N$, and $0<r\le r_0$,
\[
 \beta_U(z,r)\le \omega(r/D(z))\le B(r/d_0)^\gamma<Ar^\gamma.
\]
Hence $\lambda=Ar^\gamma$ is good at $(z,r)$. Put
\begin{equation}\label{eq:dyadic-rho}
 r_j=2^{-j}r_0,\qquad \mu_j=Ar_j^\gamma,\qquad
 \rho_j=\sqrt A\,r_j^{1+\gamma/2},\qquad j=0,1,\ldots.
\end{equation}
Choose a fitted slope $P_j(z)$ for the parameter $\mu_j$ at
radius $r_j$. The corresponding cylinder contains $\overline B_{\rho_j}(z)$,
where
\begin{equation}\label{eq:ball-fit-completion}
 |U(z+h)-U(z)-P_j(z)\cdot h|\le Ar_j^{1+\gamma}.
\end{equation}
On the common ball of radius $\rho_{j+1}$, comparison gives
\[
 |P_{j+1}(z)-P_j(z)|
 \le\frac{A(r_j^{1+\gamma}+r_{j+1}^{1+\gamma})}{\rho_{j+1}}
 \le Cr_j^{\gamma/2}.
\]
The geometric tail converges uniformly in $U$ and $z$. There is
therefore a vector $P_\infty(z)$ such that
\begin{equation}\label{eq:slope-tail-completion}
 |P_j(z)-P_\infty(z)|\le Cr_j^{\gamma/2}.
\end{equation}

\medskip
\noindent\textbf{Step 2. Identification of the limiting slope.}
Given $0<|h|\le\rho_0$, choose $j$ with
$\rho_{j+1}<|h|\le\rho_j$. Equations
\eqref{eq:ball-fit-completion} and \eqref{eq:slope-tail-completion}
imply
\begin{align*}
 \frac{|U(z+h)-U(z)-P_\infty(z)\cdot h|}{|h|}
 &\le\frac{Ar_j^{1+\gamma}}{\rho_{j+1}}
       +Cr_j^{\gamma/2}\le C|h|^{\alpha_\infty},
\end{align*}
where $\alpha_\infty={\gamma}/{(2+\gamma)}\in(0,1/3)$. In particular, $P_\infty(z)=DU(z)$ and
\begin{equation}\label{eq:taylor-completion}
 |U(z+h)-U(z)-DU(z)\cdot h|\le C|h|^{1+\alpha_\infty}.
\end{equation}
The constants and the allowed radius are uniform. The increments in
this estimate remain inside $G$ by construction.

\medskip
\noindent\textbf{Step 3. Comparison of gradients at nearby centers.}
Let $z,z'\in B_{1/2}^N$ and put $\ell=|z-z'|$.
If $0<\ell\le\rho_0/2$, fix a unit vector $e\in\R^N$.
The Taylor estimate centered at $z'$ gives
\[
 U(z'+\ell e)-U(z')=\ell DU(z')\cdot e+O(\ell^{1+\alpha_\infty}).
\]
Subtracting the estimates centered at $z$ for the increments
$z'-z+\ell e$ and $z'-z$ gives
\[
 U(z'+\ell e)-U(z')=\ell DU(z)\cdot e+O(\ell^{1+\alpha_\infty}).
\]
The evaluation point $z'+\ell e$ need not belong to $B_{1/2}^N$,
but both Taylor estimates apply there. Subtraction and the supremum
over unit vectors yield
\begin{equation}\label{eq:lift-holder}
 |DU(z)-DU(z')|\le C|z-z'|^{\alpha_\infty}.
\end{equation}
For larger distances the same estimate follows from $|DU|\le\sqrt2$,
after increasing $C$.

\medskip
\noindent\textbf{Step 4. Return to the original solution and all exponents.}
Let $u$ be $p$-harmonic in $B_4^n$ with $p\ge3$ and
$\|Du\|_{\mathrm L^\infty(B_2^n)}\le1$. As in \eqref{DEfV}, put
\[
 V(y)=\frac{u(2y)-u(0)}2,
 \qquad U(y,b)=V(y)+b.
\]
Thus the lift $U$ belongs to the family $\mathcal U$ introduced in
Definition~\ref{def:normalized-family}. Apply
\eqref{eq:lift-holder} to $(x/2,0)$ and $(y/2,0)$, with $x,y\in B_1^n$.
Since $DV(x/2)=Du(x)$, this gives \eqref{eq:main-estimate} with
exponent $\alpha_\infty$ for $p\ge3$. When $2\le p\le3$, we
apply Lemma~\ref{lem:compact-p} to $V$ with $\widehat p=3$ and
obtain the same estimate with exponent $\beta_c=\eta(n,3)$,
where $\eta$ is the exponent in that lemma. For the rest of the
paper we fix
\begin{equation}\label{eq:common-alpha}
 \alpha_\infty=\frac{\gamma}{2+\gamma},\qquad
 \alpha=\min\{\alpha_\infty,\beta_c/2\}.
\end{equation}
The factor $1/2$ in the second term ensures that the compact range
will also allow the exponent $2\alpha$ in \eqref{eq:square-bound}.
As $B_1$ has diameter two, decreasing either exponent in the
gradient estimate costs at most a factor of two. This proves
\eqref{eq:main-estimate} with constants depending only on $n$.

\subsection{Proof of Theorem~\ref{thm:main}}
Suppose first that $u$ is $p$-harmonic in $B_{4s}(w)$. Write
$M$ for the supremum of $|Du|$ on $B_{2s}(w)$. When $M>0$,
we can apply \eqref{eq:main-estimate} to the function
\[
 X\longmapsto\frac{u(w+sX)-u(w)}{sM}.
\]
It follows, also when $M=0$, that
\begin{equation}\label{eq:local-normalized-bound}
 s^\alpha[Du]_{C^{0,\alpha}(B_s(w))}\le CM .
\end{equation}
If $u$ is bounded, Theorem~\ref{thm:uniform-gradient-bounds} gives
$sM\le C\osc_{B_{4s}(w)}u$. We now assume that $u$ is $p$-harmonic in $B_{2r}(z)$. For every
$w\in B_r(z)$ we can use the preceding estimates with $s=r/4$.
This proves both gradient seminorm bounds for pairs of points in
$B_r(z)$ separated by less than $r/4$. For the remaining pairs we
use $|Du(x)-Du(y)|\le2\|Du\|_{\mathrm L^\infty(B_r(z))}$ and,
in the oscillation estimate, \eqref{eq:intro-uniform-gradient}.
This proves \eqref{eq:oscillation-holder} and \eqref{eq:scaled-estimate}.\qed 

\subsection{Proof of the convergence in Corollary~\ref{cor:dirichlet-approximation}} We first recall why $u_p\to u_\infty$ uniformly on $\overline B$.
Since $B\Subset\Omega$, the function $u_\infty$ is Lipschitz on
$\overline B$. Fix $s>n$. Minimality of $u_p$ and H\"older's
inequality give, for $p\ge s$,
\[
 \|Du_p\|_{\mathrm L^s(B)}
 \le |B|^{1/s-1/p}\|Du_p\|_{\mathrm L^p(B)}
 \le |B|^{1/s}\|Du_\infty\|_{\mathrm L^\infty(B)}.
\]
Morrey's inequality and the maximum principle give compactness up
to the boundary. Equation \eqref{eq:p-expanded-intro} holds in the
viscosity sense, including at a zero test gradient, as recalled in
Section~\ref{sec:inputs}. Stability gives the infinity Laplace
equation for every subsequential limit. Jensen's uniqueness theorem
\cite{Jensen1993} identifies that limit with $u_\infty$, see also
\cite{LindqvistManfredi1995}.

Fix a ball $B'\Subset B$. The maximum principle bounds the oscillation
of every $u_p$ on $B$ by that of $u_\infty$ on $\partial B$. Applying
\eqref{eq:oscillation-holder} at points of $\overline{B'}$ with
a common radius smaller than $\dist(B',\partial B)/2$ gives a
uniform $C^{1,\alpha}(\overline{B'})$ bound. As above, the supremum
bound for the gradient takes care of pairs farther apart than this
radius. For $0<\beta<\alpha$, compactness in
$C^{1,\beta}(\overline{B'})$ and the uniform convergence on
$\overline B$ identify every subsequential limit with $u_\infty$.
This proves convergence of the whole family. We note also that the uniform $\alpha$-H\"older seminorm bound for
$Du_p$ passes to $Du_\infty$ by taking limits at each pair of
points. Convergence of the gradients in the $\alpha$-H\"older
seminorm itself would be a stronger assertion.\qed

\section{Further consequences of the uniform gradient estimates}
\label{sec:consequences}

In passing from a cylinder to its inscribed ball in
Section~\ref{sec:completion} we used only part of the information
contained in the affine approximation. The ball sufficed to estimate
the difference of the two slopes as vectors. To see how their lengths
change, it is useful to go back to the full cylinder. We begin with
this observation and then consider the approximation of
infinity-harmonic functions and the growth of entire solutions.

\subsection{The length of the gradient}

We retain the notation of \eqref{eq:dyadic-rho} and
\eqref{eq:common-alpha}. Thus $\mu_j=Ar_j^\gamma\le 1/4$, and
$\rho_j=r_j\sqrt{\mu_j}$ is the transverse radius of a cylinder of
axial radius $r_j$. The constants below are uniform over the family
$\mathcal U$.

\begin{lem}\label{lem:length-tail}
Let $U\in\mathcal U$ and $z\in B_{1/2}^N$. For every choice of
the slopes $P_j(z)$ in Section~\ref{sec:completion} we have
\begin{equation}\label{eq:length-tail}
 |P_j(z)-DU(z)|\le Cr_j^{\gamma/2},\qquad
 \big||P_j(z)|-|DU(z)|\big|\le Cr_j^\gamma.
\end{equation}
In particular,
\begin{equation}\label{eq:length-lift}
 \big||DU(z)|-|DU(z')|\big|\le C|z-z'|^{2\alpha_\infty}
 \qquad (z,z'\in B_{1/2}^N).
\end{equation}
\end{lem}

\begin{proof}
The first estimate in \eqref{eq:length-tail} is
\eqref{eq:slope-tail-completion}. By Lemma~\ref{lem:lift-fit-slopes},
the slopes have lengths between $1/2$ and $3$. Successive radii
have ratio two, and $\mu_j/\mu_{j+1}=2^\gamma\le2$. Thus the
second estimate in Lemma~\ref{lem:cylinder-comparison}(i) gives
\[
 \big||P_j(z)|-|P_{j+1}(z)|\big|\le C\mu_j.
\]
We now sum this inequality from $j$ to infinity. The sum is bounded
by $CAr_j^\gamma/(1-2^{-\gamma})$. Here the exponent $\gamma$ in
Proposition~\ref{prop:power-decay} has been fixed. This is the
point at which summing a geometric series with that exponent
becomes harmless. For $0<|z-z'|\le\rho_0/4$, choose $j$ so that
$\rho_{j+1}/4<|z-z'|\le\rho_j/4$. The displacement between the
centers uses at most one quarter of each radius of the first
cylinder. Applying Lemma~\ref{lem:cylinder-comparison}(ii) at level
$j$ and using \eqref{eq:length-tail} at both centers, we obtain
\[
 \big||DU(z)|-|DU(z')|\big|\le Cr_j^\gamma
 \le C|z-z'|^{2\gamma/(2+\gamma)}.
\]
For larger separations use $|DU|\le\sqrt2$.
\end{proof}

\begin{cor}\label{cor:gradient-square}
Let $u$ be $p$-harmonic in $B_{2r}(z)\subset\R^n$, $n\ge2$,
$2\le p<\infty$, and suppose that
$M=\|Du\|_{\mathrm L^\infty(B_{2r}(z))}<\infty$. Then
\begin{equation}\label{eq:square-bound}
 r^{2\alpha}\big[\,|Du|^2\,\big]_{C^{0,2\alpha}(B_r(z))}
 \le CM^2 .
\end{equation}
Here $\alpha$ is the exponent in Theorem~\ref{thm:main} and
$C$ depends only on $n$. For $p\ge3$ the estimate holds with
$\alpha_\infty$ in place of $\alpha$.
\end{cor}

\begin{proof}
Suppose first that $p\ge3$ and that $u$ is normalized as in
\eqref{eq:main-normalization}. For the lift in \eqref{DEfV} we have
\[
 |DU(x/2,0)|^2=1+|Du(x)|^2 .
\]
The two lifted gradients in \eqref{eq:length-lift} have bounded
length, so we may square their lengths in that estimate at a cost of
at most $2\sqrt2$. Subtracting the added constant one gives the
desired estimate on $B_1$ with exponent $2\alpha_\infty$. For $2\le p\le3$, we use the H\"older estimate for $Du$
with exponent $\beta_c$ established in
Lemma~\ref{lem:compact-p}, together with the elementary
inequality
\[
 \big||P|^2-|Q|^2\big|\le (|P|+|Q|)|P-Q|.
\]
Since $|Du|\le1$ in $B_2$ and $2\alpha\le\beta_c$, this
proves the normalized estimate also in this range. To remove the normalization, let
$M=\|Du\|_{\mathrm L^\infty(B_{2r}(z))}$ and assume that
$M>0$, the case $M=0$ being immediate. For $w\in B_r(z)$
and $s=r/4$, consider the function
\[
 \widetilde u(X)=\frac{u(w+sX)-u(w)}{sM}.
\]
Then $\widetilde u$ is $p$-harmonic in $B_4$ and satisfies
\eqref{eq:main-normalization}. As
\[
 |D\widetilde u(X)|^2=\frac{|Du(w+sX)|^2}{M^2},
\]
the normalized estimate gives
\[
 s^{2\alpha}
 \big[\,|Du|^2\,\big]_{C^{0,2\alpha}(B_s(w))}
 \le CM^2.
\]
We now conclude by the same localization argument as in
the proof of Theorem~\ref{thm:main}. For $p\ge3$, the
argument applies with $\alpha_\infty$ in place of $\alpha$.
\end{proof}

\begin{rem}
For $3\le p<\infty$, the same decay of the fitting error gives
the exponent $\alpha_\infty=\gamma/(2+\gamma)$ for $Du$ and
$2\alpha_\infty$ for $|Du|^2$. With the choice of $\alpha$ in
\eqref{eq:common-alpha}, the corresponding exponents on the full
range $2\le p<\infty$ are $\alpha$ and $2\alpha$. The lift keeps
$|DU|$ bounded away from zero and allows us to compare the
lengths of the fitted slopes. On returning to $u$ we obtain
an estimate for $|Du|^2$ even at critical points. Where
$|Du|\ge m_0>0$, we may divide the difference of the squares
by the sum of the two lengths and retain the larger exponent
for $|Du|$ itself.
\end{rem}

\subsection{Increments in the direction of the gradient}

We next exploit the axial length of the cylinder to compare
affine approximations at two centers separated in the
direction of the gradient at the first center. The angle
estimate in \eqref{eq:length-tail} ensures that the two
fits can be compared at the same scale even when the
distance between the centers is a fixed fraction of the
axial radius.

\begin{lem}\label{lem:directional}
Let $U\in\mathcal U$ and $P=DU(0)$. There exist $s_*>0$ and
$C<\infty$, depending only on $n$, such that for every
$|s|\le s_*$ the vector $Q=DU(sP)$ satisfies
\begin{equation}\label{eq:directional}
 |Q-P|\le C|s|^{\gamma/2},\qquad
 \big||Q|-|P|\big|\le C|s|^\gamma,\qquad
 |P\cdot(Q-P)|\le C|s|^\gamma .
\end{equation}
\end{lem}

\begin{proof}
Let $c_0>0$ be a small dimensional constant and put $s_*=c_0r_0$.
For $0<|s|\le s_*$ take $j$ with
$c_0r_{j+1}<|s|\le c_0r_j$. Write $N_j=N_{P_j(0)}$.
The axial component of $sP$ relative to $N_j$ has length at most
$\sqrt2 c_0r_j$. Since $P_j(0)$ has zero transverse component,
\[
 |sP-(sP\cdot N_j)N_j|\le |s|\,|P-P_j(0)|
 \le Cc_0r_j^{1+\gamma/2}.
\]
Thus we can fix $c_0$ so that $sP\in B_{1/2}^N$ and the two
components have lengths at most $r_j/4$ and $\rho_j/4$,
respectively. Lemma~\ref{lem:cylinder-comparison}(ii) and
\eqref{eq:length-tail} at $0$ and $sP$ give the first two
estimates in \eqref{eq:directional}, since $r_j<2|s|/c_0$.
For the third estimate use
\[
 2P\cdot(Q-P)=|Q|^2-|P|^2-|Q-P|^2.
\]
Both terms on the right, the difference of the squared lengths and
the squared distance between the vectors, are of order $|s|^\gamma$.
\end{proof}

\begin{rem} 
In terms of the original function $V$, write $g=DV(0)$.
Since $P=(g,1)$, we have $DU(sP)=(DV(sg),1)$ and hence
\[
 |DV(sg)-g|\le C|s|^{\gamma/2},\qquad
 |g\cdot(DV(sg)-g)|\le C|s|^\gamma
 \qquad (|s|\le s_*).
\]
When $g\ne0$, these estimates concern increments along the
straight line through the origin in the direction of $DV(0)$.
If $g=0$, both increments vanish. No regularity or uniqueness
of gradient flow lines is needed.
\end{rem}

\subsection{A rate for the Dirichlet approximations}

The estimate for the gradient and a bound for the difference of
the functions can be used together. The length at which to take
a difference quotient is determined by balancing the two errors
in this comparison.

\begin{proof}[Proof of \eqref{eq:rate} in Corollary~\ref{cor:dirichlet-approximation}]
Write $\delta_p=\|u_p-u_\infty\|_{\mathrm L^\infty(B)}$. For the
common Lipschitz data in \eqref{eq:dirichlet-data}, the estimate of
Bungert \cite[Theorem~1 and Remarks~2.4--2.5]{Bungert} gives
$\delta_p=O(p^{-1/4})$. In applying that theorem one may take
the H\"older exponent $1-n/p$ for $p>n$. Indeed, the zero extension
of $u_p-u_\infty$ has gradient bounded in $\mathrm L^p(\R^n)$
uniformly for large $p$ by minimality, and the constants in
Morrey's inequality are bounded as $p\to\infty$.

Choose $B''$ with $B'\Subset B''\Subset B$. By the convergence argument in
Section~\ref{sec:completion}, both gradients have
a common $\alpha$-H\"older bound in $B''$. For a unit vector $e$
and $0<h<\dist(B',\partial B'')$, compare the two difference
quotients in direction $e$ at any $x\in\overline{B'}$. It follows
that
\[
 |(Du_p(x)-Du_\infty(x))\cdot e|\le 2\delta_p/h+Ch^\alpha .
\]
For $p$ large with $\delta_p>0$, set $h=\delta_p^{1/(1+\alpha)}$.
Taking the supremum over $e$ gives
$\|Du_p-Du_\infty\|_{\mathrm L^\infty(B')}
 \le C\delta_p^{\alpha/(1+\alpha)}$.
For $f=Du_p-Du_\infty$, bound $|f(x)-f(y)|$ by the smaller of
$2\|f\|_\infty$ and $[f]_{C^{0,\alpha}}|x-y|^\alpha$. Taking
the geometric mean with weights $1-\beta/\alpha$ and $\beta/\alpha$
gives
\[
 [f]_{C^{0,\beta}(\overline{B'})}
 \le (2\|f\|_{\mathrm L^\infty(B')})^{1-\beta/\alpha}
       [f]_{C^{0,\alpha}(\overline{B'})}^{\beta/\alpha}
 \le C\delta_p^{(\alpha-\beta)/(1+\alpha)} .
\]
The case $\delta_p=0$ is immediate. This proves \eqref{eq:rate}.
\end{proof}

\begin{rem}
If, in addition, $\inf_B|Du_\infty|>0$, then Bungert
\cite[Theorem~1 and Remark~2.4]{Bungert} gives
$\delta_p=O(p^{-1/2})$. The same interpolation argument
therefore yields
\[
 \|u_p-u_\infty\|_{C^{1,\beta}(\overline{B'})}
 =O\bigl(p^{-\frac{\alpha-\beta}{2(1+\alpha)}}\bigr)
 \qquad (0<\beta<\alpha).
\]
The implicit constant may now also depend on the positive
lower bound for $|Du_\infty|$ on $B$.
\end{rem}

\subsection{Growth at infinity and the upper bound on the exponent}

Theorem~\ref{thm:main} also has implications for the behaviour
of entire $p$-harmonic functions at infinity. In particular,
if $u$ is nonaffine, then its oscillation on $B_R$ must grow
at least as fast as $R^{1+\alpha}$ as $R\to\infty$, where
$\alpha>0$ depends only on the dimension.

\begin{cor}\label{cor:growth}
Let $n\ge2$, $2\le p\le\infty$, and let $\alpha=\alpha(n)$
be as in Theorem~\ref{thm:main}. Suppose that $u$ is
$p$-harmonic in $\R^n$, where for $p=\infty$ we mean that
$u$ is a viscosity solution of $\Delta_\infty u=0$. If
\begin{equation}\label{eq:entire-growth}
 \liminf_{R\to\infty}\frac{\osc_{B_R}u}{R^{1+\alpha}}=0,
\end{equation}
then $u$ is affine.
\end{cor}
\begin{proof}
For $p=\infty$ the estimate \eqref{eq:oscillation-holder} follows
by using \eqref{eq:dirichlet-data} on the outer ball, applying the
maximum principle, and taking limits at each pair of interior
points as in Corollary~\ref{cor:dirichlet-approximation}.
For every $p$ we may therefore fix $s>0$ and use
\eqref{eq:oscillation-holder} with $r=R/2>s$ to obtain
\[
 [Du]_{C^{0,\alpha}(B_s)}
 \le C R^{-1-\alpha}\osc_{B_R}u .
\]
Let $R$ tend to infinity along a sequence realizing the lower limit
in \eqref{eq:entire-growth}. The gradient is constant on every $B_s$.
\end{proof}

\begin{rem}
In particular, Corollary~\ref{cor:growth} implies that every
entire $p$-harmonic function satisfying
\[
 \osc_{B_R}u=O(R^{1+\delta})\qquad\text{as }R\to\infty,
\]
for some $\delta<\alpha$, is affine. At the endpoint
$\delta=\alpha$, dividing this bound by $R^{1+\alpha}$ gives
only boundedness of the quotient in \eqref{eq:entire-growth}.
For the argument above it suffices that
\[
 \osc_{B_R}u=o(R^{1+\alpha})\qquad\text{as }R\to\infty
\]
along some sequence of radii tending to infinity.
\end{rem}

\begin{rem}
As mentioned in the introduction, the exponent $\alpha$ in
Theorem~\ref{thm:main} cannot exceed $1/3$. To see this,
consider the classical example of Aronsson \cite{Aronsson},
\[
 w(x)=|x_1|^{4/3}-|x_2|^{4/3},
\]
regarded as a function in $\R^n$, $n\ge2$, by extending it
constantly in the remaining variables. We first recall why $w$ is infinity-harmonic in $\R^n$.
At points where $x_1x_2\ne0$, a direct computation shows
that
\[
 \Delta_\infty w
 =w_{x_1}^2w_{x_1x_1}+w_{x_2}^2w_{x_2x_2}
 =\frac{64}{81}-\frac{64}{81}=0.
\]
At points where $x_1=0$ and $x_2\ne0$, no $C^2$ function
can touch $w$ from above, as is seen by restricting $w$ to
the first coordinate direction. If $\phi$ touches $w$ from
below at such a point, then $D\phi=Dw$ is parallel to $e_2$
and $\phi_{x_2x_2}\le w_{x_2x_2}<0$. Consequently,
$\Delta_\infty\phi\le0$. The case $x_2=0$ and $x_1\ne0$
follows by symmetry. Finally, at points where $x_1=x_2=0$,
every touching test function has zero gradient, and both
viscosity inequalities are automatically satisfied. For each $2\le p<\infty$, let $u_p$ be the solution to
\[
 \Delta_pu_p=0\quad\text{in }B_2,\qquad
 u_p=w\quad\text{on }\partial B_2.
\]
By the maximum principle,
\[
 \osc_{B_2}u_p\le\osc_{B_2}w,
\]
and, by Corollary~\ref{cor:dirichlet-approximation},
$Du_p\to Dw$ locally uniformly in $B_2$ as $p\to\infty$.
Hence, if \eqref{eq:oscillation-holder} were valid with
some exponent $\theta>1/3$ and a constant independent of $p$,
passing to the limit would give
\[
 [Dw]_{C^{0,\theta}(B_1)}\le C\osc_{B_2}w.
\]
This is impossible, since
\[
 |Dw(te_1)-Dw(0)|=\frac43|t|^{1/3}.
\]
Thus Aronsson's example imposes an upper bound on the
H\"older exponent even when considering uniform estimates
for finite $p$. Whether the endpoint $\alpha=1/3$ can be
attained in Theorem~\ref{thm:main} remains open.
\end{rem}

\subsection{Decay of the gradient at critical points}

Fix $n\ge2$. For $2\le p<\infty$, let $a_p$ denote the supremum
of the exponents $a>0$ such that every $p$-harmonic function $u$
satisfies
\[
 |Du(x)|=O(|x-z|^a)\qquad\text{as }x\to z
\]
at every interior point $z$ where $Du(z)=0$. The constant and
the neighborhood of $z$ may depend on $u$ and $z$. We define
$a_\infty$ in the same way for infinity-harmonic functions.
In the notation of Behn, Diening and Nowak
\cite[(1.6)--(1.7)]{BDN2026}, $a_p=\alpha(n,1;p)$ and
\[
 \tau(n,1;\theta)=(1-\theta)a_p,\qquad \theta=1/p.
\]
In \cite[Section~1.4, p.~9]{BDN2026} the authors ask whether
$\tau(n,1;\theta)$ tends to $1/3$ as $\theta\downarrow0$.
The following consequence of Theorem~\ref{thm:main} gives a
positive lower bound for the lower limit in terms of the
corresponding exponent for infinity-harmonic functions.

\begin{cor}\label{cor:critical-decay}
Let $\alpha=\alpha(n)$ be as in Theorem~\ref{thm:main}.
If $2\le p<\infty$, $u$ is $p$-harmonic in $\Omega$,
$B_{2R}(z)\Subset\Omega$ and $Du(z)=0$, then
\[
 \sup_{B_\rho(z)}|Du|
 \le C\left(\frac{\rho}{R}\right)^\alpha
       \|Du\|_{\mathrm L^\infty(B_{2R}(z))}
 \qquad (0<\rho\le R),
\]
where $C$ depends only on $n$. Furthermore, for every $0<a<a_\infty$ there exist $p_*=p_*(n,a)\ge2$
and $C=C(n,a)<\infty$ such that, if $p_*\le p<\infty$,
$u$ is $p$-harmonic in $\Omega$, $B_R(z)\Subset\Omega$
and $Du(z)=0$, then
\begin{equation}\label{eq:uniform-critical-decay}
 \sup_{B_\rho(z)}|Du|
 \le C\left(\frac{\rho}{R}\right)^a
       \|Du\|_{\mathrm L^\infty(B_R(z))}
 \qquad (0<\rho\le R).
\end{equation}
Moreover,
\[
 0<\alpha\le a_\infty
 \le\liminf_{\theta\downarrow0}\tau(n,1;\theta)
 \le\limsup_{\theta\downarrow0}\tau(n,1;\theta)
 \le\frac13.
\]
\end{cor}

\begin{proof}
The first estimate follows from \eqref{eq:scaled-estimate}
by subtracting $Du(z)=0$. As in the proof of
Corollary~\ref{cor:growth}, \eqref{eq:oscillation-holder}
passes to infinity-harmonic functions. Hence $a_\infty\ge\alpha$. 

To prove \eqref{eq:uniform-critical-decay}, we adapt the argument
in \cite[Remark~4.5]{BDN2026}. Fix $0<a<a_\infty$ and choose
$b=(a+a_\infty)/2$. We claim that there are an integer $J\ge1$
and $p_*\ge2$, depending only on $n$ and $a$, such that
every $p$-harmonic function $w$ in $B_1$ with $p\ge p_*$,
$w(0)=0$, $Dw(0)=0$ and $\sup_{B_1}|Dw|\le1$ satisfies
\[
 \sup_{B_r}|Dw|<r^a
 \quad\text{for some }r\in\{2^{-1},\ldots,2^{-J}\}.
\]
Otherwise there would be $p_i\to\infty$ and normalized
$p_i$-harmonic functions $w_i$ for which the inequality fails
at each of the first $i$ radii. By Theorem~\ref{thm:main}
a subsequence converges in $C^1_{\mathrm{loc}}(B_1)$ to a
function $w_\infty$ with $Dw_\infty(0)=0$. Viscosity stability
in \eqref{eq:p-expanded-intro} gives $\Delta_\infty w_\infty=0$.
At every fixed dyadic radius $r=2^{-j}$, $j\ge1$, we obtain
$\sup_{B_r}|Dw_\infty|\ge r^a$. This contradicts
$\sup_{B_r}|Dw_\infty|=O(r^b)$ as $r\downarrow0$. For a radius $r$ supplied by the claim, the function
$w(r\,\cdot)/r^{1+a}$ satisfies the same normalization.
Iteration gives radii $s_0=1$, $2^{-J}s_k\le s_{k+1}\le s_k/2$
such that $\sup_{B_{s_k}}|Dw|\le s_k^a$. For
$s_{k+1}<\rho\le s_k$ it follows that
$\sup_{B_\rho}|Dw|\le 2^{Ja}\rho^a$.

Now let $M=\|Du\|_{\mathrm L^\infty(B_R(z))}$. If $M=0$,
\eqref{eq:uniform-critical-decay} is immediate. Otherwise,
apply the preceding estimate at radius $\rho/R$ to
\[
 w(x)=\frac{u(z+Rx)-u(z)}{RM},\qquad x\in B_1.
\]
Since $Dw(x)=Du(z+Rx)/M$, this proves
\eqref{eq:uniform-critical-decay} with $C=2^{Ja}$. In particular,
$a_p\ge a$ for all $p\ge p_*$. Recalling that
$\tau(n,1;1/p)=(1-1/p)a_p$ and letting $a\uparrow a_\infty$,
we obtain the asserted lower bound for the lower limit.

Finally, if $v$ is $p$-harmonic in a planar domain $D$, then
$u(x)=v(x_1,x_2)$ is $p$-harmonic in $D\times\R^{n-2}$ and has
the same gradient decay at corresponding critical points. Thus the planar formula \cite[(1.10)]{BDN2026} gives
\[
 \tau(n,1;\theta)\le\tau(2,1;\theta)
 =\frac{1+\sqrt{1+12\theta(1-\theta)}}6.
\]
Letting $\theta\downarrow0$ proves the upper bound.
\end{proof}

\begin{rem} In the plane, Xu's result \cite{Xu2026} and Aronsson's example
give $a_\infty=1/3$. Thus \eqref{eq:uniform-critical-decay}
holds for every $0<a<1/3$ and all sufficiently large $p$,
with $C$ and $p_*$ depending only on $a$. This estimate at
critical points leaves open the question of a uniform
$C^{0,1/3}$ estimate for $Du$ at arbitrary pairs of points.
\end{rem}

\section{Concluding remarks and recent developments}
\label{sec:recent-developments}

In this section, we discuss some recent results concerning
two closely related aspects of the regularity of $p$-harmonic
functions. The first concerns the passage from qualitative
H\"older continuity of the gradient to quantitative interior
estimates for a fixed $p$. The second concerns the extent to
which both the H\"older exponent and the constant in these
estimates can be chosen independently of $p$.

\subsection{Qualitative and quantitative regularity}

Sobral, Teixeira and Urbano \cite[Theorem~1.1]{SobralTeixeiraUrbano2026}
show that, for fixed $p>2$, qualitative local $C^{1,\gamma}$
regularity of all $p$-harmonic functions implies quantitative
$C^{1,\beta}$ estimates for every $0<\beta<\gamma$. The constant
depends on $n,p,\gamma,\beta$. For the planar infinity Laplacian,
their Theorem~1.3 uses Xu's qualitative $C^{1,1/3}$ regularity
theorem \cite{Xu2026} to obtain a uniform interior $C^{1,\beta}$
estimate for each $0<\beta<1/3$.
The distinction between qualitative regularity and a uniform norm
bound is directly relevant to the passage from
Lemma~\ref{lem:qualitative-flatness} to
Proposition~\ref{prop:power-decay} in the present paper. The fixed-$p$ result does not
by itself give a common estimate for a family with $p\to\infty$. We note that Manfredi, Sobral, Teixeira and Urbano
\cite{ManfrediSobralTeixeiraUrbano2026} obtain higher-order planar
estimates in the range $1<p<2$, and corresponding estimates for
nonlinear fluxes in the dual range. Their constants depend on the
exponent. Finally, Oh \cite[Theorem~1.1]{Oh2026} treats finite exponents close to $2$.
For each $n\ge3$ the gradient estimate is uniform for
$2<p<2+\delta_n$, with the sharp planar exponent $\gamma(p)$ of
Iwaniec and Manfredi \cite{IwaniecManfredi}. Theorem~\ref{thm:main}
gives one positive exponent on the full range $2\le p<\infty$.
It leaves open the determination of the best common exponent.

\subsection{A recent large-exponent estimate}
\label{subsec:recent-large-p}

Ma, Wang and Zhu \cite{MaWangZhu2026} prove, for $n\ge3$, growth
rigidity for entire $p$-harmonic functions of growth order at most
$1+B/(p-1)$, with $B>0$ fixed and $p$ sufficiently large depending
on $n$ and $B$. Their Theorem~1.2 gives $C^{1,1/(p-1)}$
regularity for the inhomogeneous equation with a bounded
right-hand side. Their Corollary~8.2 gives estimates with
exponent $B/(p-1)$ for the homogeneous equation. The constants
depend on $p$.

Their Proposition~6.5 is particularly relevant to anisotropic
flatness. Write $z=(z',z_n)$, let $D'$ denote the gradient in
the first $n-1$ variables and use the subscript $n$ for
differentiation in the last variable. Put
$S_\epsilon(z',z_n)=(\sqrt\epsilon\,z',z_n)$ and fix $M\ge n$.
If $u$ is $p$-harmonic in $S_{1/(p-1)}B_2$ and
\begin{equation}\label{eq:mwz-flatness}
 V(z)=(p-1)\bigl(u(S_{1/(p-1)}z)-z_n\bigr),
 \qquad \|V\|_{\mathrm L^\infty(B_2)}\le M,
\end{equation}
then, for $p\ge p_2(n,M)$,
\begin{equation}\label{eq:mwz-gradient}
 |V_n(0)|\le(p-1)^{1/2},\qquad
 |D'V(0)|\le(p-1)^{1/4},\qquad
 u_n(0)\ge1-(p-1)^{-1/2}.
\end{equation}
Here both the flatness threshold and the transverse scale depend
on $p$. To compare this with the present argument, differentiating the
definition in \eqref{eq:mwz-flatness} yields
\[
 D'u(0)=(p-1)^{-1/2}D'V(0),\qquad
 u_n(0)-1=(p-1)^{-1}V_n(0).
\]
Consequently \eqref{eq:mwz-gradient} also gives
\[
 |D'u(0)|\le(p-1)^{-1/4},\qquad
 |u_n(0)-1|\le(p-1)^{-1/2}.
\]
This controls a gradient defect under the specific normalization
\eqref{eq:mwz-flatness}. It does not give a common H\"older modulus
at every smaller scale. In particular, one cannot set
$B=\alpha(p-1)$ in the cited growth theorem while retaining its
conclusion for all sufficiently large $p$. The threshold itself
depends on $B$. In the other direction, for fixed $B$ and
$B/(p-1)<\alpha$, the corresponding growth conclusion follows from
Corollary~\ref{cor:growth}. The proof of
Proposition~\ref{prop:power-decay} is what enables us to make this
comparison with a fixed positive exponent.

\subsection{The effect of a bounded right-hand side}

It is natural to consider the extent to which
Theorem~\ref{thm:main} can be extended to equations with a
bounded right-hand side. As we shall see, even a constant
right-hand side in the $p$-Laplace equation can prevent the
existence of a H\"older exponent for the gradient which is
uniform in $p$. Kitamura's proof manuscript and formalization
\cite[Statement~3, Definition~1.1 and Theorem~1.2]{Kitamura2026}
include an extension to $|\Delta_\infty u|\le M$ in the viscosity
sense. For $n\ge2$ and the unnormalized operator used here, the
recorded estimate has the scaling
\begin{equation}\label{eq:kitamura-forcing}
 \|Du\|_{\mathrm L^\infty(B_{R/2})}
 +R^\eta[Du]_{C^{0,\eta}(B_{R/2})}
 \le C_n\left(\frac{\osc_{B_R}u}{R}+(RM)^{1/3}\right),
\end{equation}
with a dimensional exponent $\eta>0$. We do not use this extension
in the proof. A bounded right-hand side for the divergence-form
$p$-Laplacian does not automatically give a bounded right-hand side
for the polynomial form \eqref{eq:p-expanded-intro} uniformly near
critical points. Indeed, at a noncritical point of a smooth solution, for $p>2$,
\[
 \Delta_pu=f
 \quad\Longrightarrow\quad
 \Delta_\infty u+\frac{|Du|^2}{p-2}\Delta u
 =\frac{f}{p-2}|Du|^{4-p}.
\]
For the divergence-form equation $\Delta_pu=f$, Lee and Oh
\cite[Theorems~1.1 and~1.3]{LeeOh2026} have established the
sharp interior H\"older exponent for $Du$ in every dimension
$n\ge2$ and for every $p>2$. If
$f\in\mathrm L^q_{\mathrm{loc}}(\Omega)$, $n<q\le\infty$,
their estimate gives
\[
 Du\in C^{0,\beta_{p,q}}_{\mathrm{loc}}(\Omega),
 \qquad
 \beta_{p,q}=\frac{1-n/q}{p-1},
\]
with a constant depending on $n$, $p$ and $q$. For bounded
right-hand sides, a computer-assisted proof of the same
result has also been proposed in the recent Hexagon
preprint \cite[Theorem~1]{BDFDKMN26}.

An important ingredient in both works is an improvement
of the H\"older exponent beyond $1/(p-1)$ for solutions
of the homogeneous equation. In particular, in
\cite[Theorem~2, (1.5)--(1.6)]{BDFDKMN26} the authors
obtain, for $p$-harmonic functions, the estimate
\[
 r^{\sigma_p}[Du]_{C^{0,\sigma_p}(B_r)}
 \le C(n,p)
 \left(\fint_{B_{2r}}|Du|^p\dd x\right)^{1/p},
\]
where
\[
 \sigma_p=
 \frac{1+c_0\min\{p-2,1\}}{p-1},
 \qquad c_0=2^{-30}.
\]
Thus, for $p\ge3$, the relative improvement over the
exponent $1/(p-1)$ is independent of both $n$ and $p$,
in the sense that
\[
 (p-1)\sigma_p-1=c_0.
\]
Nevertheless, $\sigma_p\to0$ as $p\to\infty$. The
exponent obtained in the proof of
\cite[Theorem~1.2]{LeeOh2026} is likewise of order $1/p$
as $p\to\infty$, see \cite[Section~7]{LeeOh2026}.
In both works the constants in the gradient estimates
are allowed to depend on $p$.

Theorem~\ref{thm:main} addresses a different aspect of
the regularity of the homogeneous equation. It gives
a fixed positive H\"older exponent and a corresponding
estimate with a constant depending only on the dimension,
uniformly for $2\le p<\infty$. For the inhomogeneous
equation with bounded right-hand sides, however, the
sharp exponent is $\beta_{p,\infty}=1/(p-1)$, which
tends to zero as $p\to\infty$.

There is a direct obstruction to extending
Theorem~\ref{thm:main} to all bounded right-hand sides $f$.
For $p>2$ consider
\[
 u_p(x)=2^{-1/(p-1)}\frac{p-1}{p}|x_1|^{p/(p-1)}.
\]
These functions satisfy the normalization
$\|Du_p\|_{\mathrm L^\infty(B_2)}=1$ and are uniformly bounded
in $B_2$. Their flux is particularly simple,
\[
 |Du_p|^{p-2}Du_p=\frac{x_1}{2}e_1 .
\]
Thus $\Delta_pu_p=1/2$ weakly in the whole ball, including across
the plane $\{x_1=0\}$. On the other hand,
\[
 |Du_p(te_1)-Du_p(0)|=(|t|/2)^{1/(p-1)} .
\]
For any fixed $a>0$, the gradient fails to be $a$-H\"older at
zero once $p>1+1/a$. In this example the flux has a common
Lipschitz bound, and it is the passage from the flux to the
gradient at its zero set that loses the exponent.

The distinction between the regularity of the gradient
and that of the flux also arises in the recent work of
De Filippis, Kuusi and Mingione \cite{DFKM2026} on
nonlinear Calder\'on--Zygmund theory. In particular,
they prove in \cite[Theorem~2]{DFKM2026} that if
$p>2$, $2<\gamma<\infty$, and
$u\in W^{1,p}_{\mathrm{loc}}(\Omega)$ is a weak solution
of
\[
 -\Delta_pu=\mu\quad\text{in }\Omega,
 \qquad
 \mu\in\mathrm L^\gamma_{\mathrm{loc}}(\Omega),
\]
then
\[
 |Du|^{p-2}Du\in
 W^{1,\gamma}_{\mathrm{loc}}(\Omega;\R^n).
\]
An important ingredient in their argument is the
quantitative gradient estimate for solutions of the
homogeneous equation stated in \cite[(1.12)]{DFKM2026}.
For the $p$-Laplace equation they verify this hypothesis
by appealing to \cite[Theorem~2, (1.6)]{BDFDKMN26}.

We observe that Theorem~\ref{thm:main} gives an
alternative verification of this hypothesis for all
sufficiently large $p$, with a constant independent
of $p$. Indeed, let $h\in W^{1,p}(B_R)$ be $p$-harmonic
in $B_R$. For $p\ge2n$, Morrey's inequality, applied
with the fixed exponent $2n$, and H\"older's inequality
give
\[
 \osc_{B_R}h
 \le C_nR
 \left(\fint_{B_R}|Dh|^{2n}\dd x\right)^{1/(2n)}
 \le C_nR
 \left(\fint_{B_R}|Dh|^p\dd x\right)^{1/p}.
\]
Applying \eqref{eq:oscillation-holder} on balls of
radius $R/8$ centered in $B_{3R/4}$, and using the
gradient bound for pairs of points at distance at
least $R/8$, we obtain
\[
 \|Dh\|_{\mathrm L^\infty(B_{3R/4})}
 +R^\alpha[Dh]_{C^{0,\alpha}(B_{3R/4})}
 \le C_n
 \left(\fint_{B_R}|Dh|^p\dd x\right)^{1/p}.
\]
In particular, choosing
\[
 p\ge\widehat p
 :=\max\bigl\{2n,1+1/\alpha\bigr\},
\]
we have $1/(p-1)\le\alpha$, and hence
\[
 \|Dh\|_{\mathrm L^\infty(B_{3R/4})}
 +R^{1/(p-1)}
 [Dh]_{C^{0,1/(p-1)}(B_{3R/4})}
 \le C_n
 \left(\fint_{B_R}|Dh|^p\dd x\right)^{1/p}.
\]
Thus, for $p\ge\widehat p$, the constant $c_H$ in the
homogeneous gradient estimate \cite[(1.12)]{DFKM2026}
with $s=0$ can be chosen to depend only on $n$.

This uniformity in $p$ does not, however, extend to the
estimate for the derivative of the flux established in
\cite[Theorem~2]{DFKM2026}. In fact, for fixed $n\ge2$
and $2<\gamma<\infty$, the constant in that estimate
must grow at least as fast as $\sqrt p$ as $p\to\infty$.
To see this, write $F=|Du|^{p-2}Du$ and
$\mu=-\diver F$. At radius one the estimate reads
\[
 \left(\fint_{B_1}|DF|^\gamma\dd x\right)^{1/\gamma}
 \le C(n,p,\gamma)
 \left[
 \fint_{B_2}|F|\dd x+
 \left(\fint_{B_2}|\mu|^\gamma\dd x\right)^{1/\gamma}
 \right].
\]
For $p\ge4$, consider the smooth function
\[
 u_p(x)=x_1+\frac1p\sin(\sqrt p\,x_2),\qquad x\in B_3.
\]
Putting $t=\sqrt p\,x_2$ and
$g_p(t)=(1+p^{-1}\cos^2t)^{(p-2)/2}$, we obtain
\[
 F_p=|Du_p|^{p-2}Du_p
 =g_p(t)\bigl(e_1+p^{-1/2}\cos t\,e_2\bigr),
 \qquad
 \mu_p=-\diver F_p=-\frac{\mathrm d}{\mathrm dt}\bigl(g_p(t)\cos t\bigr).
\]
The first component of $F_p$ depends only on $x_2$ and hence
does not contribute to the divergence. Since
\[
 g_p'(t)=-\left(1-\frac2p\right)
 \left(1+\frac{\cos^2t}{p}\right)^{(p-4)/2}\sin t\cos t,
\]
we have $|F_p|\le e^{1/2}$ and $|\mu_p|\le 2e^{1/2}$.
On the other hand,
\[
 |\partial_{x_2}(F_p)_1|=\sqrt p\,|g_p'(t)|
 \ge \frac{\sqrt p}{2}|\sin t\cos t|.
\]
Fix $a=1/(2\sqrt n)$ and let $Q=(-a,a)^n\Subset B_1$.
Since $\sin^2t\cos^2t=(1-\cos(4t))/8$, we have
\[
 \fint_Q \sin^2(\sqrt p\,x_2)\cos^2(\sqrt p\,x_2)\dd x
 =\frac18\left(1-\frac{\sin(4a\sqrt p)}{4a\sqrt p}\right)
 \longrightarrow\frac18.
\]
Hence, as $\gamma>2$, for all sufficiently large $p$ we obtain
\[
 \left(\fint_{B_1}|DF_p|^\gamma\dd x\right)^{1/\gamma}
 \ge \left(\frac1{|B_1|}\int_Q
       |\partial_{x_2}(F_p)_1|^2\dd x\right)^{1/2}
 \ge c_n\sqrt p.
\]
Both terms in brackets on the right-hand side of the flux
estimate remain bounded independently of $p$. Consequently,
$C(n,p,\gamma)\ge c_n\sqrt p$ for all sufficiently large $p$.

\subsection{Boundary Harnack inequalities}
\label{subsec:boundary-problem}

The author's interest in estimates uniform in $p$ dates back to
joint work with John L.~Lewis on the boundary Harnack inequality.
In the plane we obtained such an inequality for infinity-harmonic
functions in bounded domains whose boundary is a quasicircle.
The idea was to prove a comparison estimate for $p$-harmonic
functions, uniform for all sufficiently large $p$, and then
let $p\to\infty$ \cite[Theorems~1 and~2]{LN08}. In dimensions $n\ge3$ it would be of interest to obtain uniform
versions of the boundary comparison and H\"older estimates in
\cite{LN07,LN10} for the quotient of two positive $p$-harmonic
functions vanishing on the same portion of a Lipschitz boundary.
On a flat boundary, odd reflection allows us to apply the interior
estimates of this paper. This suggests considering first $C^1$
domains and then Reifenberg flat domains. We intend to return
to this problem in a separate paper.

\medskip
\noindent
{\bf Conflict of interest.}
The author states that there is no conflict of interest.

\medskip
\noindent
{\bf Data availability.}
Data sharing is not applicable to this article as no datasets
were generated or analysed during the current study.

\medskip
\noindent
\textbf{Declaration on the use of generative AI.}
As recalled in Subsection~\ref{subsec:boundary-problem}, the
author's interest in estimates uniform in $p$ dates back to
his joint work with John L.~Lewis on boundary Harnack
inequalities. The author began working on the present paper shortly after
the release of \cite{InfinityInput}. Initially, the author
used ChatGPT (OpenAI) to explore and work through the arguments in
\cite{InfinityInput} and to gain a deeper understanding of
the main ideas underlying the proof. Subsequently, the author
used ChatGPT to assist in developing the argument for finite
$p$ and in preparing the manuscript. This included working
out the rescaling calculations, examining the choice of
scales, and drafting and revising parts of the proofs and
exposition. ChatGPT was also used to search the literature
and to prepare the figures. The author takes full
responsibility for the mathematical arguments, the accuracy
of the references, and the final text.

\raggedbottom

%\clearpage
%\section*{Logical structure of the proofs}

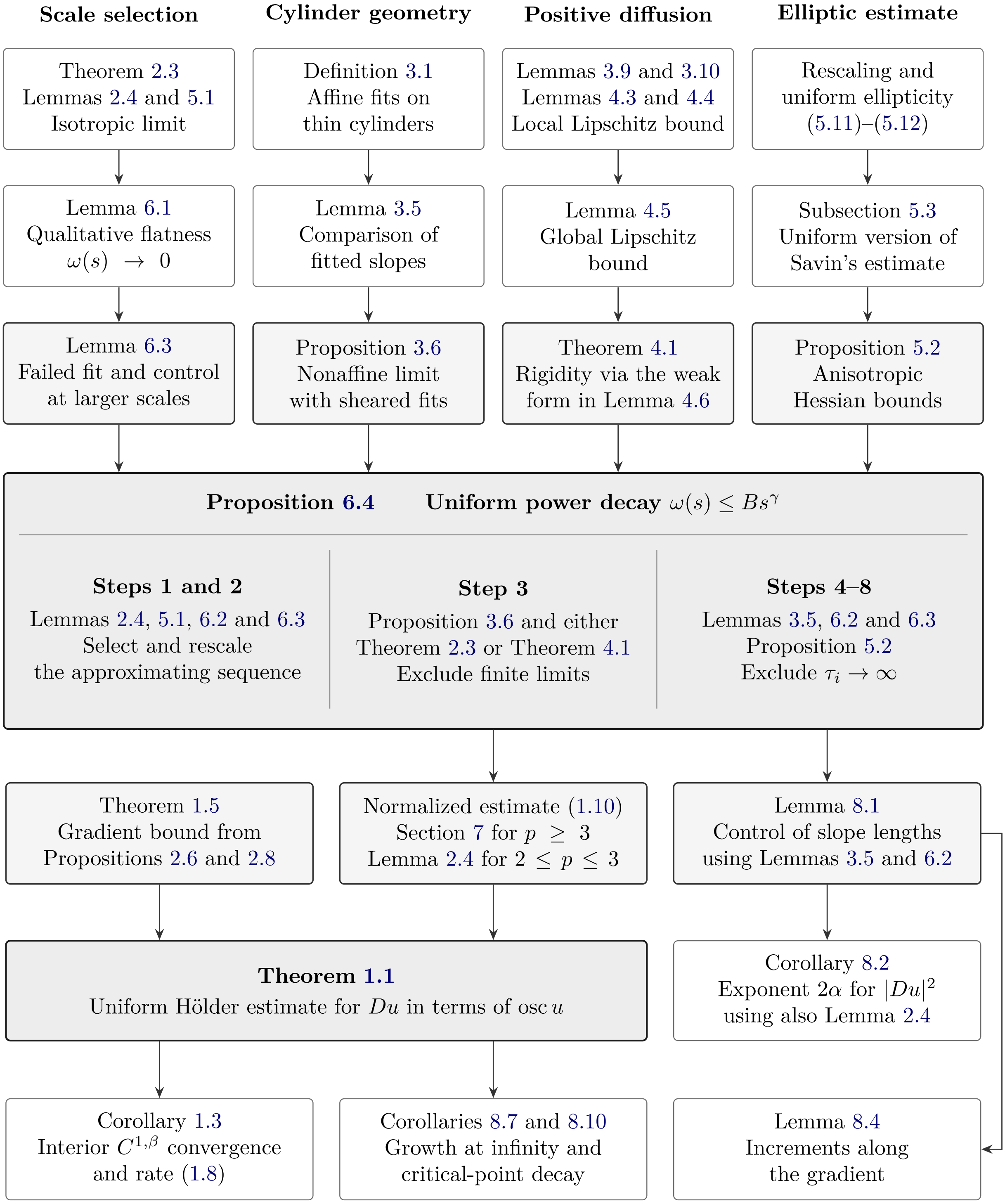
\begin{figure}[p]
\centering
\begin{tikzpicture}[
  x=1cm,y=1.105cm,font=\small,
  every node/.style={align=center},
  dep/.style={draw=black!57,line width=.45pt,rounded corners=2pt,
     inner xsep=2pt,inner ysep=3pt,outer sep=.3pt,
     text width=3.56cm,minimum height=1.62cm},
  result/.style={dep,draw=black!80,fill=black!4,line width=.65pt},
  title/.style={font=\small\bfseries,inner sep=0pt},
  arr/.style={-{Stealth[length=1.8mm,width=1.45mm]},
      draw=black!80,line width=.52pt},
  guide/.style={draw=black!50,line width=.4pt},
  major/.style={result,fill=black!7,draw=black!90,line width=.8pt}]
% The columns group the ingredients by their role in the proof.
\node[title] at (-6,0) {Scale selection};
\node[title] at (-2,0) {Cylinder geometry};
\node[title] at (2,0) {Positive diffusion};
\node[title] at (6,0) {Elliptic estimate};
\node[dep] (pre) at (-6,-1.23)
  {Theorem~\ref{thm:zero-liouville}\\
   Lemmas~\ref{lem:compact-p} and~\ref{lem:exact-lift}\\
   Isotropic limit};
\node[dep] (qual) at (-6,-3.22)
  {Lemma~\ref{lem:qualitative-flatness}\\
   Qualitative flatness\\
   $\omega(s)\to0$};
\node[result] (select) at (-6,-5.21)
  {Lemma~\ref{lem:power-selection}\\
   Failed fit and control\\
   at larger scales};
\draw[arr] (pre) -- (qual);
\draw[arr] (qual) -- (select);
\node[dep] (cyl) at (-2,-1.23)
  {Definition~\ref{cylfit}\\
   Affine fits on\\
   thin cylinders};
\node[dep] (compare) at (-2,-3.22)
  {Lemma~\ref{lem:cylinder-comparison}\\
   Comparison of\\
   fitted slopes};
\draw[arr] (cyl) -- (compare);
\node[result] (compact) at (-2,-5.21)
  {Proposition~\ref{prop:cylinder-compactness}\\
   Nonaffine limit\\
   with sheared fits};
\draw[arr] (compare) -- (compact);
\node[dep] (regular) at (2,-1.23)
  {Lemmas~\ref{lem:fit-frame} and~\ref{lem:fit-modulus}\\
   Lemmas~\ref{lem:tr-invariance} and~\ref{lem:tr-local-lipschitz}\\
   Local Lipschitz bound};
\node[dep] (global) at (2,-3.22)
  {Lemma~\ref{lem:tr-global-lipschitz}\\
   Global Lipschitz\\
   bound};
\draw[arr] (regular) -- (global);
\node[result] (rigid) at (2,-5.21)
  {Theorem~\ref{thm:transition-liouville}\\
   Rigidity via the weak\\
   form in Lemma~\ref{lem:tr-weak-structure}};
\draw[arr] (global) -- (rigid);
\node[dep] (small) at (6,-1.23)
  {Rescaling and\\
   uniform ellipticity\\
   \eqref{eq:stopping-normalized-equation}--\eqref{eq:stopping-uniform-ellipticity}};
\node[dep] (savin) at (6,-3.22)
  {Subsection~\ref{subsec:uniform-stopping-claim}\\
   Uniform version of\\
   Savin's estimate};
\node[result] (stop) at (6,-5.21)
  {Proposition~\ref{prop:uniform-stopping}\\
   Anisotropic\\
   Hessian bounds};
\draw[arr] (small) -- (savin);
\draw[arr] (savin) -- (stop);
% Core argument. Repeated references indicate distinct uses.
\node[major,text width=15.55cm,minimum height=4.10cm] (power) at (0,-8.51) {};
\node[title] at (0,-7.10)
  {Proposition~\ref{prop:power-decay}\qquad Uniform power decay
    \(\omega(s)\le Bs^\gamma\)};
\draw[guide] (-7.6,-7.55) -- (7.6,-7.55);
\draw[guide] (-2.62,-7.77) -- (-2.62,-10.07);
\draw[guide] (2.62,-7.77) -- (2.62,-10.07);
\node at (-5.22,-8.94)
  {\textbf{Steps 1 and 2}\\[3pt]
   Lemmas~\ref{lem:compact-p}, \ref{lem:exact-lift}, \ref{lem:lift-fit-slopes} and~\ref{lem:power-selection}\\
   Select and rescale\\
   the approximating sequence};
\node at (0,-8.94)
  {\textbf{Step 3}\\[3pt]
   Proposition~\ref{prop:cylinder-compactness} and either\\
   Theorem~\ref{thm:zero-liouville} or Theorem~\ref{thm:transition-liouville}\\
   Exclude finite limits};
\node at (5.22,-8.94)
  {\textbf{Steps 4--8}\\[3pt]
   Lemmas~\ref{lem:cylinder-comparison}, \ref{lem:lift-fit-slopes} and~\ref{lem:power-selection}\\
   Proposition~\ref{prop:uniform-stopping}\\
   Exclude $\tau_i\to\infty$};
\foreach \src in {select,compact,rigid,stop}
  \draw[arr] (\src.south) -- (\src.south |- power.north);

% The normalized and unnormalized estimates have different inputs.
\node[result,text width=4.78cm] (bound) at (-5.35,-11.88)
  {Theorem~\ref{thm:uniform-gradient-bounds}\\
   Gradient bound from\\
   Propositions~\ref{prop:uniform-harnack} and~\ref{prop:uniform-bernstein}};
\node[result,text width=4.78cm] (norm) at (0,-11.88)
  {Normalized estimate \eqref{eq:main-estimate}\\
   Section~\ref{sec:completion} for $p\ge3$\\
   Lemma~\ref{lem:compact-p} for $2\le p\le3$};
\node[result,text width=4.78cm] (length) at (5.35,-11.88)
  {Lemma~\ref{lem:length-tail}\\
   Control of slope lengths\\
   using Lemmas~\ref{lem:cylinder-comparison} and~\ref{lem:lift-fit-slopes}};
\draw[arr] (power.south) -- (norm.north);
\draw[arr] (power.south -| length.north) -- (length.north);
\node[major,text width=10.13cm,minimum height=1.6cm] (main) at (-2.675,-14.16)
  {\textbf{Theorem~\ref{thm:main}}\\[2pt]
   Uniform H\"older estimate for $Du$ in terms of $\osc u$};
\draw[arr] (bound.south) -- (bound.south |- main.north);
\draw[arr] (norm.south) -- (norm.south |- main.north);
\node[dep,text width=4.78cm,minimum height=1.6cm] (squared) at (5.35,-14.16)
  {Corollary~\ref{cor:gradient-square}\\
   Exponent $2\alpha$ for $|Du|^2$\\
   using also Lemma~\ref{lem:compact-p}};
\draw[arr] (length.south) -- (squared.north);
\node[dep,text width=4.78cm] (approx) at (-5.35,-16.46)
  {Corollary~\ref{cor:dirichlet-approximation}\\
   Interior $C^{1,\beta}$ convergence\\
   and rate \eqref{eq:rate}};
\node[dep,text width=4.78cm] (growth) at (0,-16.46)
  {Corollaries~\ref{cor:growth} and~\ref{cor:critical-decay}\\
   Growth at infinity and\\
   critical-point decay};
\node[dep,text width=4.78cm] (direction) at (5.35,-16.46)
  {Lemma~\ref{lem:directional}\\
   Increments along\\
   the gradient};
\draw[arr] (main.south -| approx.north) -- (approx.north);
\draw[arr] (main.south -| growth.north) -- (growth.north);
\draw[arr] (length.east) -- (8.15,-11.88) |- (direction.east);
\end{tikzpicture}
\caption{Principal dependencies in the proof of Theorem~\ref{thm:main}
and its consequences. Arrows point from an ingredient to an
argument that uses it. Theorem~\ref{thm:zero-liouville}
is used both to establish qualitative flatness and to exclude
the zero-diffusion limit. The estimate for $|Du|^2$ uses the
sharper comparison of slope lengths in Lemma~\ref{lem:cylinder-comparison}.}
\label{fig:proof-dependencies}
\end{figure}

\end{document}